\pdfoutput=1
\documentclass[11pt]{article}
\usepackage[T1]{fontenc}
\usepackage{graphicx} 
\usepackage{diagbox}
\usepackage{authblk}
\makeatletter
\renewcommand\AB@authnote[1]{\textsuperscript{#1}\hspace{5pt}}

\makeatother
\PassOptionsToPackage{hyperfootnotes=false}{hyperref}
\usepackage{hyperref}
\usepackage{algorithm}
\usepackage{algpseudocode}
\usepackage{enumitem,aliascnt}
\usepackage{notation-2}
\usepackage{arxiv-2}
\usepackage{amssymb}
\usepackage{mathrsfs}
\usepackage{float}
\newcommand{\reff}{\mathrm{ref}}
\usepackage{setspace}
\usetikzlibrary{arrows.meta}
\usepackage{lmodern}

\renewcommand{\tilde}[1]{\widetilde{#1}}

\renewcommand{\hat}[1]{\widehat{#1}}

\floatstyle{ruled}
\restylefloat{algorithm}
\crefname{algorithm}{Algorithm}{Algorithms}
\Crefname{algorithm}{Algorithm}{Algorithms}

\title{\normalfont A Polynomial Linearly-Convergent Ellipsoid Search Algorithm for Riemannian Optimization on Locally Symmetric Manifolds}
\DeclareRobustCommand{\paperAuthors}{%
    \normalfont\large
    \setstretch{1}
    \begin{tabular}{@{}c@{\hspace{7em}}c@{}}
        Haichen Hu & David Simchi-Levi \\
        MIT & MIT \\
        \texttt{huhc@mit.edu} & \texttt{dslevi@mit.edu}
    \end{tabular}%
}

\author{\paperAuthors}
\date{}
\date{}
\begin{document}
\maketitle
\singlespacing

\begin{abstract}
We study geodesically convex optimization on locally symmetric
Riemannian manifolds. Let $f$ be an $M$-Lipschitz
geodesically convex function defined on a geodesically convex
ball of radius $r$ in a complete, locally symmetric Riemannian
manifold of dimension $d\ge2$ with sectional curvatures bounded
in $[-K,K]$. For any $\varepsilon\in(0,1)$, we develop a
deterministic first-order algorithm that finds a point $x$
satisfying $f(x)-f^*\le\varepsilon Mr$ using
$O(\operatorname{poly}(d,1+r\sqrt K)\log(2/\varepsilon))$
subgradient queries and
$O(d^4\log(2d))$ arithmetic operations
between consecutive queries, where each evaluation of the
exponential or logarithm map counts as one operation.
We construct the next ellipsoid from the logarithms of points
partway along the trial geodesics. Local symmetry controls the
distortion caused by the change of base point.
To the best of our knowledge, this is the first algorithm
that meets both requirements of the open problem
\citep{criscitiello2023open} uniformly over locally symmetric
manifolds, without requiring any curvature information beyond
the prescribed bound $[-K,K]$.
\end{abstract}

\section{Introduction}

Optimization plays a central role in modern society, from
vehicle routing \citep{dantzig1959truck,clarke1964scheduling,hu2022unsplittable} in operations research to portfolio selection in finance
\citep{markowitz1952portfolio,demiguel2009optimal},
the reconstruction of magnetic resonance images
\citep{lustig2007sparse}, and large language
models \citep{touvron2023llama,zhao2024galore}.

First-order methods are among the most widely studied algorithms
in optimization. Researchers have developed techniques
to accelerate gradient descent for convex objectives
\citep{nesterov1983method,beck2009fast},
reduce the variance of stochastic gradients
\citep{johnson2013accelerating,defazio2014saga}, choose
preconditioners adaptively from past gradients
\citep{duchi2011adaptive,kingma2015adam,gupta2018shampoo,hu2026preconditioner},
and find local minimax points
\citep{jin2020local,chae2023first,chae2024twotimescale,hu2026beyond}.
On Riemannian manifolds, researchers have studied how curvature
affects convergence rates \citep{zhang2016first,criscitiello2023curvature}
and when acceleration is possible
\citep{martinez2023global,kim2022accelerated,criscitiello2022negative}.
Work on Riemannian online optimization addresses regret bounds
for online algorithms \citep{fukushima2026complexity,ao2025riemannian}.
In this paper, we study first-order methods
for geodesically convex optimization on Riemannian manifolds.

The classical ellipsoid method provides a benchmark.
For Lipschitz convex minimization over a Euclidean ball, the
number of queries grows only logarithmically with the inverse
accuracy, and each new query point takes $O(d^2)$ arithmetic
operations to compute \citep{nesterov2004introductory}.  \citet{criscitiello2023open} posed the open problem of extending these to manifold optimization. 

Specifically, let $(\cM,g)$ be a complete $d$-dimensional Riemannian manifold with
curvatures in $[-K,K]$, and let
$\overline B(x_{\reff},r)$ be geodesically convex. $f:\overline B(x_{\reff},r)\to\mathbb R$ is
geodesically convex and $M$-Lipschitz. Set $\zeta_{r\sqrt{K}}=\frac{r\sqrt{K}}{\tanh r\sqrt{K}}$. \citet{criscitiello2023open} asked for a deterministic first-order algorithm that uses at most
$O(\text{poly}(\zeta_{r\sqrt{K}},d)\log(\frac1\varepsilon))$ subgradient oracle queries to find a point with target accuracy $\varepsilon$, and requires
only $O(poly(\zeta_{r\sqrt{K}},d))$ arithmetic operations per query.

The ellipsoid methods discussed below rely on constant
sectional curvature. Using the geodesic maps studied by
\citet{martinez2023global}, \citet{criscitiello2023open}
provided a partial answer for hyperbolic space and the hemisphere,
with $O(d^2\zeta_{r\sqrt K}\log^2(2/\varepsilon))$ oracle queries
and $O(d^2)$ arithmetic operations per query.
Under the stronger assumption of horospherical convexity,
\citet{criscitiello2025horospherically} achieved a logarithmic
dependence on $1/\varepsilon$ in hyperbolic space by combining
horoball localization with the Euclidean ellipsoid method.
More recently, \citet{zhang2026oneshot} resolved 
the open problem on hyperbolic space of curvature $-K$, using a single Klein
chart to achieve $O(d^2(r\sqrt K+\log(2/\varepsilon)))$ oracle
queries and $O(d^2)$ arithmetic operations per query.

Nevertheless, \citet{criscitiello2023open} and
\citet{zhang2026oneshot} rely on coordinates in which
geodesic segments become straight line segments.
By Beltrami's theorem, a connected Riemannian manifold
admits such coordinates around every point only if it
has constant sectional curvature \citep{matveev2006geometric}.
Moreover, \citet{criscitiello2025horospherically} study
horospherically convex optimization on Hadamard manifolds but they establish
the logarithmic query bound for their ellipsoid method
only in hyperbolic space.
However, the class of Riemannian manifolds with bounded
sectional curvature is considerably broader.
In particular, sectional curvature may vary from point to
point and can even take both positive and negative values
on different tangent planes at the same point.
These limitations raise a natural question.

\begin{quote}
\emph{Can we design a deterministic first-order algorithm
for geodesically convex optimization that meets both requirements
of \citet{criscitiello2023open} without imposing any additional
restrictions on the sectional curvature beyond the prescribed
bound $[-K,K]$?}
\end{quote}

\subsection{Our Contributions}

In this paper, we design a
deterministic first-order algorithm that resolves both parts
of the open problem posed by \citet{criscitiello2023open} for all locally symmetric manifolds.
Local symmetry is a common geometric property in Riemannian
optimization, shared by Grassmann manifolds
\citep{bendokat2024grassmann} and positive-definite matrices
with the affine-invariant metric \citep{criscitiello2023accelerated}.
Our algorithm requires no curvature information beyond the
bound $[-K,K]$ and applies uniformly to manifolds with positive,
negative, zero, or mixed curvature. The idea is to maintain
an ellipsoid enclosing the logarithmic coordinates of a local
sublevel set. Since parallel transport preserves the curvature
tensor on locally symmetric manifolds \citep{pennec2018pole},
we can control the distortion of logarithmic coordinates and
construct an enclosing ellipsoid at the next iterate directly
from points along the trial geodesics, without computing
parallel transport.
Theorems~\ref{main:query-complexity} and
\ref{main:operation-complexity} prove a query complexity of
$O\!\left(\operatorname{poly}(d,\zeta_{r\sqrt K})
\log(\frac2\varepsilon)\right)$ and an arithmetic complexity of
$O(d^4\log(2d))$
between consecutive queries. For fixed $d\ge2$, our query complexity is optimal in its
dependence on $\zeta_{r\sqrt K}$ up to logarithmic factors,
as shown by comparison with the lower bound established by
\citet{criscitiello2023curvature} for hyperbolic space.
\section{Related Work}

\textbf{First-order methods for Riemannian optimization.}
Previous work established curvature-dependent convergence
rates for Riemannian subgradient methods
\citep{zhang2016first,ferreira2019iteration}.
For smooth geodesically convex optimization, researchers
have investigated both the possibility of acceleration
\citep{zhang2018estimate,ahn2020nesterov,
martinez2023global,kim2022accelerated}
and its limitations under negative curvature
\citep{hamilton2021nogo,criscitiello2022negative,
criscitiello2023curvature}.
Recently, \citet{wu2026matching} and \citet{criscitiello2026tight}
independently established the optimal dimension-independent
query complexity of $\Theta(\zeta_{r\sqrt K}/\varepsilon^2)$
for deterministic first-order methods for Lipschitz
geodesically convex optimization in hyperbolic space.

\textbf{Cutting-plane methods for Riemannian optimization.}
\citet{rusciano2019riemannian} obtained a logarithmic
dependence on the inverse accuracy using Riemannian
centerpoints under an interiority assumption on the minimizer.
However, computing these centerpoints remains
a challenge.
Subsequent approaches exploited supporting horoballs
under horospherical convexity assumptions
\citep{lewis2024horoballs,criscitiello2025horospherically}
and geodesic maps on spaces of constant curvature
\citep{criscitiello2023open,zhang2026oneshot}.
We pursue the tangent-space ellipsoid approach suggested
by \citet{criscitiello2023open} and exploit local symmetry
to control the distortion of ellipsoids.

\textbf{Interior-point methods for Riemannian optimization.}
\citet{hirai2023interior} extended interior-point methods to
geodesically convex optimization and established a logarithmic
dependence on $1/\varepsilon$ for several optimization problems.
More recently, \citet{criscitiello2026barriers} showed that
the efficiency of interior-point methods is limited by the negative curvature structure.
These methods rely on second-order information and
problem-specific barrier constructions, whereas our algorithm
requires only a first-order oracle. \citet{allenzhu2018operator} established linear convergence
for operator scaling, but their method requires second-order
information and does not apply to general nonsmooth
geodesically convex functions.
\section {Problem setup and Preliminaries}\label{main:setup}
In this section, we describe some background in Riemannian Geometry and our problem setup. Specifically, we first describe our optimization problem and then provide some basic background on Riemannian Geometry.

\subsection{Optimization Problem}

Let $\cM$ be a complete connected $d$-dimensional
Riemannian manifold.
Given $x_{\reff}\in\cM$ and $r>0$, we write the feasible set of our optimization problem as $\overline B(x_{\reff},r)
=
\{x\in\cM:d_g(x_{\reff},x)\le r\}$.

We assume that $\overline B(x_{\reff},r)$ is
\emph{geodesically convex}.
This means that every two points in the ball admit a
unique minimizing geodesic in $\cM$, and the entire
geodesic lies in the ball.
In particular, $\log_x(y)$ is well-defined for all
$x,y\in\overline B(x_{\reff},r)$.

Let
$f:\overline B(x_{\reff},r)\to\mathbb R$
satisfy the following conditions.

1) \emph{Geodesic convexity.}
$\forall x,y\in\overline B(x_{\reff},r),\forall t\in[0,1]$,
$f\bigl(\exp_x(t\log_x(y))\bigr)\le(1-t)f(x)+tf(y)$.

2) \emph{Lipschitz continuity.}  $\exists\ \text{known}\  M>0$ such that
$|f(x)-f(y)|\le M d_g(x,y)$ for all $x,y\in\overline B(x_{\reff},r)$.

We consider the optimization problem $f^*
=
\min_{x\in\overline B(x_{\reff},r)}f(x)$.
The ball is compact by the Hopf–Rinow theorem,
and the Lipschitz continuity of $f$ ensures that the
minimum is attained. For every $x\in\overline B(x_{\reff},r)$,
we assume that we can evaluate $f(x)$ and obtain a
\emph{subgradient} $\beta\in T_x\cM$ satisfying
\begin{equation}\label{main:subgradient}
f(y)\ge f(x)+\langle\beta,\log_x(y)\rangle_x,
\ 
y\in\overline B(x_{\reff},r).
\end{equation}
We denote by $\partial f(x)$ the set of all $\beta\in T_x\cM$
satisfying \eqref{main:subgradient}.
We count the joint evaluation of $f(x)$ and one
$\beta\in\partial f(x)$ as a single \emph{first-order oracle query}.

In the open problem of \citet{criscitiello2023open},
the sectional curvatures of $\cM$ are assumed to lie
in $[-K,K]$ for a known $K\ge0$.
In this paper, we further assume that $(\cM,g)$ is locally
symmetric.
\begin{definition}
\label{def:locally-symmetric}
A Riemannian manifold $(\cM,g)$ is said to be
\emph{locally symmetric} if, for every $x\in\cM$, there
exists $\rho_x>0$ such that the following two conditions hold.

1) The restriction $\exp_x|_{V_x}:V_x\to U_x$ is a
diffeomorphism, where
\[
V_x=\{v\in T_x\cM:\|v\|_x<\rho_x\},\
U_x=B_g(x,\rho_x).
\]

2) The \emph{geodesic symmetry} at $x$, defined by $s_x:U_x\to U_x,\
s_x(y):=\exp_x(-\log_x(y))$, is an isometry. Specifically, $d_g\bigl(s_x(y),s_x(z)\bigr)=d_g(y,z),\
\forall y,z\in U_x$.
\end{definition}
Thus, reflection through $x$ along geodesics preserves
distances locally.

\begin{example}
\label{ex:locally-symmetric}
Locally symmetric manifolds include the following spaces
commonly encountered in Riemannian optimization
\citep{helgason1978differential,boumal2023introduction}.
\begin{enumerate}[label=\textup{(\roman*)},leftmargin=*]
\item \textbf{Constant curvature manifolds.}
Euclidean spaces, flat tori, hyperbolic spaces, and round
spheres are locally symmetric.

\item \textbf{Nonconstant curvature manifolds.}
Grassmann manifolds with their canonical
metrics, rotation and unitary groups with bi-invariant
metrics, and manifolds of symmetric or Hermitian
positive-definite matrices with the affine-invariant metric
are locally symmetric
\citep{bendokat2024grassmann,criscitiello2023accelerated}.
In particular, the complex projective plane $\mathbb{CP}^2$ is locally symmetric with
positive but nonconstant curvature \citep{weingart2017moments}.

\item \textbf{Mixed sectional curvature.}
Riemannian products of locally symmetric manifolds are
also locally symmetric. Such products arise naturally
in mixed-curvature graph embeddings
\citep{gu2019learning}, Riemannian clustering
\citep{yuan2025riemannian}, and geometric median
estimation \citep{park2026geometric}.
For example, consider $\mathbb S^2\times\mathbb H^2$
equipped with the product metric, where the two factors
have constant sectional curvatures $1$ and $-1$,
respectively. At every point, the sectional curvature
equals $1$ on the tangent plane of the first factor,
$-1$ on that of the second factor, and $0$ on any plane
spanned by one tangent vector from each factor.
\end{enumerate}

Other examples include real and complex projective spaces
with their canonical metrics and oblique manifolds,
which are Riemannian products of round spheres.
\end{example}
Following \citet{criscitiello2023open}, we set $\zeta_0=1$ and
$\zeta_{r\sqrt K}=r\sqrt K/\tanh(r\sqrt K)$ for $K>0$.
Given $\varepsilon\in(0,1)$, our goal is to design
a deterministic first-order algorithm that finds
$x\in\overline B(x_{\reff},r)$ satisfying $f(x)-f^*\le\varepsilon Mr$ using at most $O\left(
\operatorname{poly}(d,\zeta_{r\sqrt K})
\log(2/\varepsilon)
\right)$ first-order oracle queries.
Between any two consecutive first-order oracle queries, the algorithm
should use at most $\operatorname{poly}(d,\zeta_{r\sqrt K})$
arithmetic operations.

\subsection{Preliminaries in Riemannian Geometry}

A $d$-dimensional smooth manifold $\cM$ is a Hausdorff,
second-countable topological space equipped with coordinate charts
$\varphi_\alpha:U_\alpha\to V_\alpha$ indexed by $\alpha\in\mathcal I$.
The open sets $U_\alpha$ cover $\cM$, and each chart is a
homeomorphism onto an open set $V_\alpha\subseteq\mathbb R^d$.
The transition maps
$\varphi_\beta\circ\varphi_\alpha^{-1}$ are
$C^\infty$ wherever they are defined.
Thus, a point on $\cM$ can be described locally by $d$ real
coordinates, and different coordinate descriptions are smoothly
compatible. 

A \emph{smooth curve} on $\cM$ is a continuous map
$\gamma:I\to\cM$, where $I\subseteq\mathbb R$ is an open interval,
whose coordinate representation $\varphi_\alpha\circ\gamma$
is $C^\infty$ on $\gamma^{-1}(U_\alpha)$ for every chart.
The parameter $t\in I$ describes movement along the curve,
and $\gamma(t)$ is the corresponding point on the manifold.

The \emph{tangent space} $T_x\cM$ describes the possible
instantaneous velocities at a point $x\in\cM$.
To define it precisely, consider smooth curves
$\eta:(-\delta,\delta)\to\cM$ satisfying $\eta(0)=x$,
where $\delta>0$ may depend on the curve.
Two such curves $\eta_1,\eta_2$ are equivalent if $\left.\frac{d}{ds}(\varphi\circ\eta_1)(s)\right|_{s=0}
=
\left.\frac{d}{ds}(\varphi\circ\eta_2)(s)\right|_{s=0}$ for a coordinate chart $\varphi$ containing $x$.
By the chain rule, this condition is independent of the chart.
A \emph{tangent vector} at $x$ is an equivalence class
$[\eta]$ of such curves, and $T_x\cM$ is the set of these
equivalence classes.
In any chart around $x$, the map $[\eta]\longmapsto
\left.\frac{d}{ds}(\varphi\circ\eta)(s)\right|_{s=0}$ identifies $T_x\cM$ with $\mathbb R^d$.
Addition and scalar multiplication of the coordinate
representatives give $T_x\cM$ a $d$-dimensional vector
space structure that is independent of the chosen chart.

For a smooth curve $\gamma:I\to\cM$ and $t\in I$,
choose $\delta>0$ such that
$(t-\delta,t+\delta)\subseteq I$.
Define the shifted curve $\gamma_t:(-\delta,\delta)\to\cM,
\ 
\gamma_t(s)=\gamma(t+s)$. The \emph{velocity vector} of $\gamma$ at time $t$ is
\[
\dot\gamma(t):=[\gamma_t]\in T_{\gamma(t)}\cM.
\]
This equivalence class is independent of the choice
of sufficiently small $\delta$.
In a coordinate chart
$\varphi=(\varphi^1,\ldots,\varphi^d)$ around $\gamma(t)$,
the vector $\dot\gamma(t)$ is represented by
\[
\begin{aligned}
\left.\frac{d}{ds}
(\varphi\circ\gamma_t)(s)\right|_{s=0}
&=
\frac{d}{dt}(\varphi\circ\gamma)(t)=
\left(
\frac{d}{dt}\varphi^1(\gamma(t)),
\ldots,
\frac{d}{dt}\varphi^d(\gamma(t))
\right).
\end{aligned}
\]
Thus, $\dot\gamma(t)$ describes the instantaneous velocity
of the curve, and its coordinate representation is the
ordinary derivative of the coordinate curve.

A \emph{Riemannian metric} $g$ assigns an inner product
$g_x=\langle\cdot,\cdot\rangle_x$ to each tangent space
$T_x\cM$, with smooth dependence on $x$.
More precisely, the metric coefficients in every smooth
coordinate chart are smooth functions.
The pair $(\cM,g)$ is called a \emph{Riemannian manifold}.
The metric determines the norm $\|v\|_x=\sqrt{\langle v,v\rangle_x},
\ v\in T_x\cM$, and hence the lengths and angles of tangent vectors.

The metric also defines the length of a continuous,
piecewise smooth curve $\gamma:[a,b]\to\cM$ through $L_g(\gamma)
=
\int_a^b\|\dot\gamma(t)\|_{\gamma(t)}\,dt$,
where the integral is evaluated over the smooth pieces.
Here, piecewise smooth means that the domain admits
a finite partition on each subinterval of which the curve
is smooth.
On a connected Riemannian manifold, the
\emph{Riemannian distance} between $x$ and $y$ is
\[
d_g(x,y)
=
\inf\cbr{
L_g(\gamma)\mid
\gamma:[0,1]\to\cM,\ 
\gamma(0)=x,\ \gamma(1)=y
},
\]
where the infimum is over continuous, piecewise smooth
curves joining $x$ to $y$.
Thus, $d_g(x,y)$ measures the shortest travel distance along
the manifold.
We assume that the metric space $(\cM,d_g)$ is complete.
For $x\in\cM$ and $r>0$, we denote the open and closed balls by
\[
B_g(x,r)=\{y\in\cM:d_g(x,y)<r\},\
\overline B(x,r)=\overline B_g(x,r)=\{y\in\cM:d_g(x,y)\le r\}.
\]

A \emph{geodesic} is a smooth curve $\gamma:I\to\cM$
with constant speed whose sufficiently short subsegments
minimize length between their endpoints.
Precisely, for every $t_0\in I$, there is an open interval
$J\subseteq I$ containing $t_0$ such that $L_g\bigl(\gamma|_{[s,t]}\bigr)
=
d_g(\gamma(s),\gamma(t))
\ 
\text{for all }s<t\text{ in }J$.

Geodesics therefore describe locally shortest motion
at constant speed.
A geodesic joining $x$ to $y$ is called
\emph{minimizing} if its entire length equals $d_g(x,y)$.
For example, nonconstant geodesics on the unit sphere
follow great circles at constant speed.

Since $(\cM,d_g)$ is complete, for every $x\in\cM$ and
$v\in T_x\cM$, there exists a unique geodesic
\[
\gamma_v:\mathbb R\to\cM,
\ \gamma_v(0)=x,
\ \dot\gamma_v(0)=v.
\]

The \emph{exponential map} at $x$ is defined by $\exp_x(v)=\gamma_v(1)$.
Equivalently, we have $\gamma_v(t)=\exp_x(tv)$.

For each $x\in\cM$, choose $\rho_x>0$ such that
$\exp_x|_{V_x}:V_x\to U_x$ is a diffeomorphism, where
$V_x=\{v\in T_x\cM:\|v\|_x<\rho_x\}$ and $U_x=B_g(x,\rho_x)$.
The \emph{logarithmic map} at $x$ is $\log_x:U_x\to V_x,
\ 
\log_x=(\exp_x|_{V_x})^{-1}$. For $y\in U_x$, we have $\exp_x(\log_x(y))=y,
\ 
\|\log_x(y)\|_x=d_g(x,y)$.

More generally, whenever there exists a unique
$v\in T_x\cM$ satisfying $\exp_x(v)=y,
\ 
\|v\|_x=d_g(x,y)$, we define $\log_x(y)=v$. In Euclidean space with its standard metric, $\exp_x(v)=x+v,
\ 
\log_x(y)=y-x$.

For a smooth map $F$, we write $(dF)_x$ for its differential at $x$.
For any smooth curve $c$ with $c(0)=x$ and $\dot c(0)=v$,
$(dF)_x v=\left.\frac{d}{dt}F(c(t))\right|_{t=0}$.
In particular, for $y\in U_x$ and $v=\log_x(y)$, we have
$(d\exp_x)_v:T_x\cM\to T_y\cM$ and
$(d\log_x)_y:T_y\cM\to T_x\cM$,
where we identify $T_v(T_x\cM)$ with $T_x\cM$.

We write $P_{x\to y}:T_x\cM\to T_y\cM$ for parallel transport
along the specified geodesic from $x$ to $y$. Unless a path is
specified, we use the unique minimizing geodesic. Let $m$ be its
midpoint, so
$m=\exp_x\bigl(\log_x(y)/2\bigr)$. Suppose that the segment lies
in a normal neighborhood of $m$ on which the geodesic reflection
$z\mapsto\exp_m(-\log_m(z))$ is a local isometry. For $v\in T_x\cM$
and sufficiently small $h>0$, we define the parallel transport as $z=\exp_x(-hv),\ 
P_{x\to y}v
:=\frac{1}{h}\log_y\!\left(\exp_m(-\log_m(z))\right)$.

By \citet{pennec2018pole}, $P_{x\to y}v$ is
independent of $h$ for all sufficiently small $h$ and gives the
parallel transport of $v$ along the segment from $x$ to $y$.

\section{Algorithm: Ellipsoid Search in Successive Tangent Spaces}\label{main:method}

In this section, we present our algorithm,
\emph{Ellipsoid Search in Successive Tangent Spaces}.
The main idea is to maintain an ellipsoid enclosing the
logarithmic coordinates of a local sublevel set in the
tangent space at the current iterate and progressively
reduce its volume through a sequence of cuts.

The algorithm consists of two nested loops.
We index the outer iterations by $k=0,1,\ldots$.
At the start of outer iteration $k$, we have a queried
feasible point $x_k$ and a lower bound $\underline f^k$
on the global minimum $f^*$.
The inner loop keeps $x_k$ fixed and searches in
$T_{x_k}\cM$ by constructing trial vectors around the
ellipsoid center. Each unsuccessful trial leads to a cut
that reduces the volume of the ellipsoid while preserving
the logarithmic coordinates of the local sublevel set.

When all trial points pass the test, we use
the ellipsoid center to construct the next iterate
$x_{k+1}$. The inner loop also returns a lower bound on
the minimum over a neighborhood of $x_k$, which the outer
loop uses to update the global lower bound by geodesic
convexity.

The key challenge is to continue the ellipsoid search
in the new tangent space $T_{x_{k+1}}\cM$.
On locally symmetric manifolds, parallel transport preserves
the curvature tensor. We exploit this property to control
the distortion of logarithmic coordinates under a change
of base point and construct the next ellipsoid directly
from points along the trial geodesics. The values of all the hyperparameters are specified in
Section~\ref{main:theory}.

Since $\underline{f}^k \le f^* \le f(x_k)$, we have $0 \le f(x_k)-f^* \le f(x_k)-\underline{f}^k$. If $f(x_k)-\underline{f}^k \le \varepsilon Mr$, we stop and return
$(x_k,\underline f^k)$. In this case, $f(x_k)\le f^*+\varepsilon Mr$.
Otherwise, we start the inner search at $x_k$.

To initialize the outer loop, we set $x_0=x_{\reff}$ and query
$f(x_0)$. By the Lipschitz continuity of $f$, we initialize
$\underline f^0:=f(x_0)-Mr\le f^*\le f(x_0)$. 

For any feasible $x$, let
$D(x)=\{y\in\overline B(x_{\reff},r):d_g(x,y)\le R_0\}$. For any $\tau\in\mathbb R$, define the local sublevel set
\[
L_x(\tau)=\{y\in D(x):f(y)\le\tau\}.
\]
At outer iteration $k$, let $m_k=\min_{y\in D(x_k)}f(y)$.
We use a threshold $\tau_k>f(x_k)$ and search for points in
$\mathcal L_k:=L_{x_k}(\tau_k)$. Throughout the inner iterations
$j=0,1,\ldots$, we keep $x_k$, $\underline f^k$, and $\tau_k$
fixed. Each cut changes the ellipsoid enclosing the same set
of logarithmic coordinates at $x_k$.

We represent tangent vectors in a fixed orthonormal basis at each
point. In particular, if $e_{k,1},\ldots,e_{k,d}$ is the basis at
$x_k$, then the column representing $\log_{x_k}(y)$ is
$\bigl(\langle\log_{x_k}(y),e_{k,i}\rangle_{x_k}\bigr)_{i=1}^d$.
Conversely, a column $u=(u_i)_{i=1}^d$ in the argument of
$\exp_{x_k}$ represents the tangent vector $\sum_{i=1}^d u_i e_{k,i}$.

We also maintain a center $a_{k,j}\in\mathbb R^d$ and an invertible
matrix $A_{k,j}\in\mathbb R^{d\times d}$ such that
\[
\log_{x_k}\mathcal L_k:=\{\log_{x_k}(y):y\in \mathcal L_k\}
\subseteq
E_{k,j}
:=
\{a_{k,j}+A_{k,j}u:u\in\mathbb R^d,\ \|u\|_2\le 1\}.
\]
Equivalently, $E_{k,j}=a_{k,j}+A_{k,j}B_2$, where
$B_2=\{u\in\mathbb R^d:\|u\|_2\le1\}$ is the closed Euclidean unit ball.
We write $\operatorname{vol}$ for $d$-dimensional Euclidean volume.

At $(k,j)=(0,0)$, we initialize the threshold and ellipsoid by setting
\[
\tau_0=f(x_0)+MR_0/4,\ a_{0,0}=0,\ A_{0,0}=2R_0I_d.
\]
By Lipschitz continuity and $R_0<r$, we have
$\overline B(x_0,R_0/4)\subseteq\mathcal L_0$.
Thus $x_0$ is an interior point of the initial target set.
Every point in $\mathcal L_0$ is within distance $R_0$ of $x_0$,
so its logarithmic coordinates lie in $E_{0,0}$.
We also store $A_{0,0}^{-1}=I_d/(2R_0)$ for use in the cuts below.

At inner iteration $(k,j)$, given $a_{k,j}$ and $A_{k,j}$,
we form two sequences of trial vectors, $\{u_{k,j,i}^+\}_{i=1}^d$ and
$\{u_{k,j,i}^-\}_{i=1}^d$, by setting
\[
u_{k,j,i}^{\pm}
=
a_{k,j}\pm\frac{A_{k,j}e_i}{8d},
\ i=1,\ldots,d,
\]
where $e_i$ is the $i$th standard coordinate vector in
$\mathbb R^d$. For each $i$, the two trial vectors lie on opposite
sides of $a_{k,j}$ along the $i$th column of $A_{k,j}$.

\textbf{We first check the lengths of the trial vectors.}
A trial vector $u_{k,j,i}^{\pm}$ passes the \emph{length check}
if and only if $\|u_{k,j,i}^{\pm}\|_2\le 2R_0$.
Every $y\in\mathcal L_k$ belongs to $D(x_k)$, so
$\|\log_{x_k}(y)\|_2=d_g(x_k,y)\le R_0$. In particular, a trial
vector of length greater than $2R_0$ lies outside $\log_{x_k}\mathcal L_k$.
We perform the length check on the $2d$ trial vectors in the order
$u_{k,j,1}^+,u_{k,j,1}^-,\ldots,u_{k,j,d}^+,u_{k,j,d}^-$.
If a trial vector fails the length check, we cut the ellipsoid
before forming any trial points. Let $(i,s)$, with $s\in\{+,-\}$,
denote the index and sign of the first such vector.
We use the half-space
\[
H_{k,j}
=
\{q\in\mathbb R^d:
(u_{k,j,i}^{s})^\top(q-u_{k,j,i}^{s})\le 0\}.
\]
Indeed, if $q=\log_{x_k}(y)$ for $y\in\mathcal L_k$, then
\[
(u_{k,j,i}^{s})^\top(q-u_{k,j,i}^{s})
\le\|u_{k,j,i}^{s}\|_2(R_0-\|u_{k,j,i}^{s}\|_2)<0.
\]
We can therefore discard the portion of $E_{k,j}$ outside $H_{k,j}$
without querying $f$. To form the next trial vectors, we enclose
$E_{k,j}\cap H_{k,j}$ in an ellipsoid of smaller volume.

Specifically, for the selected pair $(i,s)$, we define
\[
v_{k,j}
=
\frac{A_{k,j}^{\top}u_{k,j,i}^{s}}
{\|A_{k,j}^{\top}u_{k,j,i}^{s}\|_2},
\ 
\alpha_{k,j}
=
-\frac{(u_{k,j,i}^{s})^\top(u_{k,j,i}^{s}-a_{k,j})}
{\|A_{k,j}^{\top}u_{k,j,i}^{s}\|_2}.
\]

For $d\ge2$, we update the state by setting
\[
\begin{aligned}
a_{k,j+1}
&=a_{k,j}-\frac{1+d\alpha_{k,j}}{d+1}A_{k,j}v_{k,j},\\
A_{k,j+1}
&=\sqrt{\frac{d^2(1-\alpha_{k,j}^2)}{d^2-1}}\,
A_{k,j}
\left[
I_d-
\left(
1-\sqrt{\frac{(d-1)(1-\alpha_{k,j})}
              {(d+1)(1+\alpha_{k,j})}}
\right)v_{k,j}v_{k,j}^{\top}
\right].
\end{aligned}
\]
The next lemma bounds the volume of the updated ellipsoid.
\begin{lemma}\label{lem:length-cut-ellipsoid}
For $d\ge2$, the ellipsoid update after a failed length check satisfies
\[
E_{k,j}\cap H_{k,j}\subseteq E_{k,j+1},
\ 
\operatorname{vol}(E_{k,j+1})
\le e^{-1/(10d)}\operatorname{vol}(E_{k,j}).
\]
\end{lemma}
Thus $E_{k,j+1}$ still contains the tangent coordinates of every
point in $\mathcal L_k$. We use the updated ellipsoid to
form the trial vectors for inner iteration $j+1$.

\textbf{If all $2d$ trial vectors pass the length check,
we form the trial points}
\[
y_{k,j,i}^{\pm}
=
\exp_{x_k}\bigl(\lambda u_{k,j,i}^{\pm}\bigr),
\ i=1,\ldots,d.
\]
The length check also controls the distance to $x_k$ at every
point used in the bisection below. For $0\le\rho\le\lambda$ and
$y=\exp_{x_k}(\rho u_{k,j,i}^{\pm})$, the length of the geodesic
from $x_k$ to $y$ bounds their distance. Thus
\[
d_g(x_k,y)\le\rho\|u_{k,j,i}^{\pm}\|_2\le2\lambda R_0<R_0,
\]
where $\lambda<1/2$ by Theorem~\ref{main:query-complexity}.
It remains to check the feasible ball and the objective value
to determine whether $y\in\mathcal L_k$.

We first check whether $d_g(x_{\reff},y)\le r$.
If this check fails, the \emph{membership test} returns the
outward radial unit vector
$\beta=-\log_y(x_{\reff})/d_g(y,x_{\reff})\in T_y\cM$
without querying $f$.
Otherwise, we query the first-order oracle at $y$
to obtain $f(y)$ and a subgradient $\beta\in\partial f(y)$.
The point passes the membership test if $f(y)\le\tau_k$.
If $f(y)>\tau_k$, the test returns $\beta$ as the separating vector.

We perform the membership test on the trial points in the order
$y_{k,j,1}^+,y_{k,j,1}^-,\ldots,y_{k,j,d}^+,y_{k,j,d}^-$,
stopping at the first failed membership test.

\textbf{Suppose that $y_{k,j,i}^{c}$ is the first trial point
to fail the membership test,} where $c\in\{+,-\}$.
The separating vector $\beta$ returned by the membership test lies in
$T_{y_{k,j,i}^{c}}\mathcal M$, whereas we need a cut in
$T_{x_k}\mathcal M$. Before constructing this cut, we bisect
along the curve $\rho\mapsto
\exp_{x_k}\bigl(\rho u_{k,j,i}^{c}\bigr)$ to find a point that fails the membership test and lies close
to the boundary of $\mathcal L_k$.

We initialize $(\rho_-,\rho_+,\nu_{k,j})=(0,\lambda,\beta)$,
where $\beta$ is the separating vector at $y_{k,j,i}^{c}$.
At each bisection step, we set $\rho=(\rho_-+\rho_+)/2$ and
perform the membership test at
$y=\exp_{x_k}(\rho u_{k,j,i}^{c})$.
If $y$ passes the membership test, we set $\rho_-=\rho$.
Otherwise, we set $(\rho_+,\nu_{k,j})=(\rho,\beta)$,
where $\beta$ is the separating vector returned by the
membership test at $y$. We stop the bisection when
$\rho_+-\rho_-\le\chi\rho_-$, where $\chi$ is given in
Theorem~\ref{main:query-complexity}.

Every point tested during bisection lies within distance $R_0$
of $x_k$. Thus a tested point passes exactly when it belongs to
\[
\mathcal L_k=L_{x_k}(\tau_k)=\{y\in D(x_k):f(y)\le\tau_k\}.
\]
We have an ellipsoid $E_{k,j}=a_{k,j}+A_{k,j}B_2$ that
contains the logarithmic coordinates
$\log_{x_k}(y)$ of every point in $\mathcal L_k$.
We use the separating vector $\nu_{k,j}$ to cut off a portion
of $E_{k,j}$ that contains no such coordinates. We then enclose
the remaining portion in a smaller ellipsoid.

At the end of the bisection, the point
$y_{k,j}^{\mathrm{fail}}=\exp_{x_k}\bigl(\rho_+u_{k,j,i}^{c}\bigr)$
fails the membership test. Since $d_g(x_k,y_{k,j}^{\mathrm{fail}})<R_0$,
the separating vector at the upper endpoint is
\[
\nu_{k,j}=
\begin{cases}
-\dfrac{\log_{y_{k,j}^{\mathrm{fail}}}(x_{\reff})}
        {d_g(y_{k,j}^{\mathrm{fail}},x_{\reff})},
& d_g(x_{\reff},y_{k,j}^{\mathrm{fail}})>r,\\[8pt]
\beta,
& y_{k,j}^{\mathrm{fail}}\in D(x_k),
\end{cases}
\]
where in the second case $f(y_{k,j}^{\mathrm{fail}})>\tau_k$ and
$\beta\in\partial f(y_{k,j}^{\mathrm{fail}})$ is the subgradient
returned when the upper endpoint was last updated or initialized.

The vector $\nu_{k,j}$ lies in the tangent space at
$y_{k,j}^{\mathrm{fail}}$, while the cut is made in the
coordinates at $x_k$. To compute the normal of the cutting hyperplane in the
coordinates at $x_k$, we take a short step from
$y_{k,j}^{\mathrm{fail}}$ in the unit tangent direction
$\nu_{k,j}/\|\nu_{k,j}\|_{y_{k,j}^{\mathrm{fail}}}$.
We choose the step length
\[
\delta_{k,j}
=
\frac{R_0}{1024d\|A_{k,j}\|_F\|A_{k,j}^{-1}\|_F},
\]
where $\|A\|_F=(\sum_{p,q}A_{pq}^2)^{1/2}$ denotes the Frobenius norm.
We divide the change in logarithmic coordinates by the step length
to obtain the normal vector
\begin{equation}\label{main:cut-normal}
\widetilde n_{k,j}
=
\frac{
\log_{x_k}\left(
\exp_{y_{k,j}^{\mathrm{fail}}}\!\left(
\delta_{k,j}
\frac{\nu_{k,j}}{\|\nu_{k,j}\|_{y_{k,j}^{\mathrm{fail}}}}
\right)\right)
-\rho_+u_{k,j,i}^{c}
}{\delta_{k,j}}.
\end{equation}
The cutting hyperplane has normal $\widetilde n_{k,j}$. We retain
the half-space
\begin{equation}\label{main:failed-test-cut}
H_{k,j}
=
\left\{q\in\mathbb R^d:
\widetilde n_{k,j}^{\top}(q-u_{k,j,i}^{c})
\le
\frac{\|A_{k,j}^{\top}\widetilde n_{k,j}\|_2}{8d}
\right\}.
\end{equation}
The original trial vector $u_{k,j,i}^{c}$ determines the position
of the cut. The right-hand side accounts for the error in using
$\widetilde n_{k,j}$ to construct a linear cut at $x_k$
from the failed membership test at $y_{k,j}^{\mathrm{fail}}$. The following lemma shows that the error allowance in
\eqref{main:failed-test-cut} is sufficient to retain the logarithmic
coordinates of every point in the target set.

\begin{lemma}\label{lem:failed-test-cut-validity}
Suppose that all $2d$ trial vectors pass the length check and that
$y_{k,j,i}^{c}$ is the first trial point to fail the membership test.
With the parameter choices specified in
Theorem~\ref{main:query-complexity}, we have
\[
\{\log_{x_k}(y):y\in \mathcal L_k\}
\subseteq H_{k,j}.
\]
\end{lemma}

To enclose $E_{k,j}\cap H_{k,j}$, write $q=a_{k,j}+A_{k,j}w$
with $w\in B_2$. In these coordinates, the inequality defining
$H_{k,j}$ becomes
$v_{k,j}^{\top}w\le-\alpha_{k,j}$, where
\[
\begin{aligned}
v_{k,j}
&=
\frac{A_{k,j}^{\top}\widetilde n_{k,j}}
     {\|A_{k,j}^{\top}\widetilde n_{k,j}\|_2},\ \alpha_{k,j}
=
-\frac{\widetilde n_{k,j}^{\top}(u_{k,j,i}^{c}-a_{k,j})}
       {\|A_{k,j}^{\top}\widetilde n_{k,j}\|_2}
-\frac{1}{8d}.
\end{aligned}
\]
Since $u_{k,j,i}^{c}-a_{k,j}=\pm A_{k,j}e_i/(8d)$, we have
$\alpha_{k,j}\in[-1/(4d),0]$. We update the state by setting
\[
\begin{aligned}
a_{k,j+1}&=
a_{k,j}-\frac{1+d\alpha_{k,j}}{d+1}
A_{k,j}v_{k,j},\\
A_{k,j+1}&
=
\sqrt{\frac{d^2(1-\alpha_{k,j}^2)}{d^2-1}}\,
A_{k,j}
\left[
I_d-
\left(
1-\sqrt{\frac{(d-1)(1-\alpha_{k,j})}
              {(d+1)(1+\alpha_{k,j})}}
\right)v_{k,j}v_{k,j}^{\top}
\right].
\end{aligned}
\]
\begin{lemma}\label{lem:failed-test-ellipsoid}
For $d\ge 2$, the ellipsoid update after a failed membership test produces
$E_{k,j+1}=a_{k,j+1}+A_{k,j+1}B_2$ satisfying
\[
E_{k,j}\cap H_{k,j}\subseteq E_{k,j+1},\
\operatorname{vol}(E_{k,j+1})
\le e^{-1/(10d)}\operatorname{vol}(E_{k,j}).
\]
\end{lemma}
After either cut, a subsequent failed membership test may require
$A_{k,j+1}^{-1}$ to compute $\delta_{k,j+1}$.
We maintain this inverse using the same direction $v_{k,j}$.
With
\[
r_1=\frac{d(1-\alpha_{k,j})}{d+1},\
r_2=d\sqrt{\frac{1-\alpha_{k,j}^2}{d^2-1}},
\]
the shape update scales the direction $v_{k,j}$ by $r_1$ and
its orthogonal complement by $r_2$ before multiplication by $A_{k,j}$.
Applying $A_{k,j}^{-1}$ first and then the reciprocal scalings,
we update the stored inverse by
\begin{equation}\label{main:inverse-update}
A_{k,j+1}^{-1}
=\frac{1}{r_2}A_{k,j}^{-1}
+\left(\frac{1}{r_1}-\frac{1}{r_2}\right)
v_{k,j}\bigl(v_{k,j}^{\top}A_{k,j}^{-1}\bigr).
\end{equation}
We use $E_{k,j+1}$ to form the trial vectors at inner
iteration $j+1$.

\textbf{Suppose that all $2d$ trial points pass the membership test.}

The inner loop ends at this iteration $j$. Each of the $2d$
trial points lies in $\mathcal L_k$. Consider the points at fraction $\sigma$ along
the minimizing geodesics from $x_k$ to these trial points, namely
\[
z_{k,j,i}^{\pm}=\exp_{x_k}(\lambda\sigma u_{k,j,i}^{\pm}),\
i=1,\ldots,d.
\]
For each $i$, the average of the two tangent vectors
$\lambda\sigma u_{k,j,i}^{+}$ and $\lambda\sigma u_{k,j,i}^{-}$
is $\lambda\sigma a_{k,j}$. We use this common average to set
\[
x_{k+1}=\exp_{x_k}(\lambda\sigma a_{k,j}).
\]
The next lemma justifies querying $x_{k+1}$ and relates the
resulting objective value to the local minimum $m_k$.
Write
\[
C_0=\frac{32d^{3/2}}{\lambda\sigma},\
B=1+3C_0,\ t_0=\frac{R_0}{2r}.
\]

\begin{lemma}\label{lem:passing-trial-points}
Suppose that all $2d$ trial vectors pass the length check and that
$y_{k,j,i}^{\pm}\in\mathcal L_k$ for every $i=1,\ldots,d$.
With the parameters of Theorem~\ref{main:query-complexity},
we have $x_{k+1}\in\operatorname{int}_{\mathcal M}\mathcal L_k$.
For $\Delta_k:=\tau_k-f(x_{k+1})$, we have
\[
0<\tau_k-m_k\le(1+C_0)\Delta_k\le B\Delta_k.
\]
\end{lemma}

We query the first-order oracle at $x_{k+1}$, even if this point
has been queried before. By Lemma~\ref{lem:passing-trial-points},
$\Delta_k>0$ and $\tau_k-B\Delta_k\le m_k$. We update the
threshold and compute the local lower bound by setting
\[
\tau_{k+1}=\frac{\tau_k+f(x_{k+1})}{2},\
\mathrm{LB}_k=\tau_k-B\Delta_k.
\]
Since $\mathrm{LB}_k\le m_k\le (1-t_0)f(x_k)+t_0 f^*$,
we update the global lower bound by setting
\[
\underline f^{k+1}
=
\max\left\{
\underline f^k,\,
\frac{\mathrm{LB}_k-(1-t_0)f(x_k)}{t_0}
\right\}.
\]
If the global stopping condition
$f(x_{k+1})-\underline f^{k+1}\le\varepsilon Mr$ holds, we
return $(x_{k+1},\underline f^{k+1})$.

\textbf{Otherwise, we initialize the ellipsoid for outer iteration $k+1$.}
We use $x_{k+1}$ as the base point. To express the directions
of the new ellipsoid in the fixed basis at $x_{k+1}$, we form
the matrix
\[
Z_k=\begin{bmatrix}
\log_{x_{k+1}}(z_{k,j,1}^{+}) &
\cdots &
\log_{x_{k+1}}(z_{k,j,d}^{+})
\end{bmatrix}.
\]
Only the $d$ points $z_{k,j,i}^{+}$ are needed for this computation.
Constructing $Z_k$ requires no additional oracle queries.
In Euclidean space, using the same basis at both points, we would have
\[
\log_{x_{k+1}}(z_{k,j,i}^{+})
=\lambda\sigma(u_{k,j,i}^{+}-a_{k,j})
=\frac{\lambda\sigma}{8d}A_{k,j}e_i.
\]
We therefore rescale $Z_k$ by $8d/(\lambda\sigma)$ and enlarge
the resulting ellipsoid by a factor of $8$ to account for the
change of coordinates and the change of target set. Specifically,
we set
\[
a_{k+1,0}=0,\ A_{k+1,0}=\frac{64d}{\lambda\sigma}Z_k.
\]
The next lemma shows that the new ellipsoid encloses the
logarithmic coordinates of $\mathcal L_{k+1}$. It also bounds
the size of this ellipsoid relative to the convex hull of those
coordinates, which will control the number of cuts in the next round.

\begin{lemma}\label{lem:outer-ellipsoid-initialization}
Suppose that all $2d$ trial points pass the membership test and
that Algorithm~\ref{main:algorithm} proceeds to outer iteration $k+1$.
With the parameters of Theorem~\ref{main:query-complexity},
$x_{k+1}\in\operatorname{int}_{\mathcal M}\mathcal L_{k+1}$
and $A_{k+1,0}$ is invertible. For $\beta_*:=1/(8C_0)$, we have
\[
\beta_*A_{k+1,0}B_2
\subseteq\operatorname{conv}(\log_{x_{k+1}}\mathcal L_{k+1})
\subseteq E_{k+1,0}=A_{k+1,0}B_2.
\]
\end{lemma}
We compute $A_{k+1,0}^{-1}$ once at initialization and use
\eqref{main:inverse-update} after each subsequent cut.

\begin{figure}[htbp]
\centering
\begin{tikzpicture}[
  font=\footnotesize,
  les box/.style={draw=black!62, rounded corners=2pt, align=center,
    inner xsep=4pt, inner ysep=4pt},
  les main/.style={les box, text width=7.2cm},
  les check/.style={les main, fill=blue!5},
  les update/.style={les box, text width=5.6cm, fill=black!4},
  les label/.style={font=\scriptsize, fill=white, inner sep=1pt},
  les flow/.style={-{Stealth[length=1.8mm]}, semithick},
  les join/.style={semithick}
]
\node[les main] (start) at (0,0)
  {\textbf{Inner iteration $(k,j)$}\\
   Form $u_{k,j,i}^{\pm}=a_{k,j}\pm A_{k,j}e_i/(8d)$.};

\node[les update,anchor=north] (lengthcut) at (7.65,-0.9)
  {\textbf{Length cut}\\
   Take the first $u$ with $\|u\|_2>2R_0$.\\
   $H_{k,j}=\{q\in\mathbb R^d:u^\top(q-u)\le0\}$.\\[2pt]
   $v_{k,j}=\frac{A_{k,j}^{\top}u}{\|A_{k,j}^{\top}u\|_2},\ 
   \alpha_{k,j}=-\frac{u^\top(u-a_{k,j})}{\|A_{k,j}^{\top}u\|_2}$.};

\node[les update,anchor=north] (raycut) at ([yshift=-9mm]lengthcut.south)
  {\textbf{Cut after a failed membership test}\\
   Bisect along $u=u_{k,j,i}^c$.\\
   Use \eqref{main:cut-normal} for $\widetilde n_{k,j}$ and \eqref{main:failed-test-cut} for $H_{k,j}$.\\[2pt]
   $v_{k,j}=\frac{A_{k,j}^{\top}\widetilde n_{k,j}}
                   {\|A_{k,j}^{\top}\widetilde n_{k,j}\|_2}$,\\[2pt]
   $\alpha_{k,j}=-\frac{\widetilde n_{k,j}^\top(u-a_{k,j})}
                          {\|A_{k,j}^{\top}\widetilde n_{k,j}\|_2}
                 -\frac{1}{8d}$.};

\node[les update,anchor=north] (cutupdate) at ([yshift=-10mm]raycut.south)
  {\textbf{Ellipsoid update for both cuts}\\[2pt]
   $a_{k,j+1}=a_{k,j}-\frac{1+d\alpha_{k,j}}{d+1}A_{k,j}v_{k,j}$\\[3pt]
   $A_{k,j+1}=\sqrt{\frac{d^2(1-\alpha_{k,j}^2)}{d^2-1}}\,A_{k,j}$\\[2pt]
   ${}\cdot\left[I_d-\left(
       1-\sqrt{\frac{(d-1)(1-\alpha_{k,j})}{(d+1)(1+\alpha_{k,j})}}
       \right)v_{k,j}v_{k,j}^{\top}\right]$\\[2pt]
   Update $A_{k,j+1}^{-1}$ by \eqref{main:inverse-update}.};

\node[les check] (length) at (start.center |- lengthcut.center)
  {\textbf{Length check}\\
   Do all trial vectors satisfy $\|u_{k,j,i}^{\pm}\|_2\le2R_0$?};

\node[les main] (tests) at (start.center |- raycut.center)
  {\textbf{Membership test} for $y_{k,j,i}^{\pm}=\exp_{x_k}(\lambda u_{k,j,i}^{\pm})$\\
   Check each $y$ in order. Stop at the first failure.\\[3pt]
   \begingroup
   \renewcommand{\arraystretch}{1.12}
   \begin{tabular}{@{}l@{\hspace{10pt}}l@{}}
   \textit{Check} & \textit{On failure}\\
   1.\ $d_g(x_{\reff},y)\le r$ & $\beta=-\log_y(x_{\reff})/d_g(y,x_{\reff})$\\
   \multicolumn{2}{@{}l@{}}{If check 1 passes, obtain $f(y)$ and $\beta\in\partial f(y)$.}\\
   2.\ $f(y)\le\tau_k$ & Use the returned $\beta$.\\
   \end{tabular}
   \endgroup};

\node[les check] (outer) at (start.center |- cutupdate.center)
  {\textbf{End the inner loop}\\
   Query $f$ at $x_{k+1}=\exp_{x_k}(\lambda\sigma a_{k,j})$.\\
   $\Delta_k=\tau_k-f(x_{k+1})$,\ $\mathrm{LB}_k=\tau_k-B\Delta_k$\\[2pt]
   $\tau_{k+1}=(\tau_k+f(x_{k+1}))/2$\\[2pt]
   $\underline f^{k+1}=\max\left\{\underline f^k,
      \dfrac{\mathrm{LB}_k-(1-t_0)f(x_k)}{t_0}\right\}$.};

\node[les check,anchor=north] (stop) at ([yshift=-10mm]outer.south)
  {\textbf{Global stopping condition}\\
   Is $f(x_{k+1})-\underline f^{k+1}\le\varepsilon Mr$?};

\node[les main,anchor=north] (done) at ([yshift=-10mm]stop.south)
  {Return $(x_{k+1},\underline f^{k+1})$.};

\node[les update,anchor=north] (reset) at ([yshift=-10mm]cutupdate.south)
  {\textbf{Start iteration $(k+1,0)$}\\
   $z_{k,j,i}^{+}=\exp_{x_k}(\lambda\sigma u_{k,j,i}^{+})$\\
   $Z_k e_i=\log_{x_{k+1}}(z_{k,j,i}^{+})$,\ $i\in[d]$\\[2pt]
   $a_{k+1,0}=0$,\ $A_{k+1,0}=\dfrac{64d}{\lambda\sigma}Z_k$\\[2pt]
   Compute $A_{k+1,0}^{-1}$.};

\draw[les flow] (start) -- (length);
\draw[les flow] (length) -- node[les label,right] {Yes} (tests);
\draw[les flow] (length) -- node[les label,above] {No} (lengthcut);
\draw[les flow] (tests) -- node[les label,right] {All $2d$ pass} (outer);
\draw[les flow] (tests) -- node[les label,above,align=center] {First\\failure} (raycut);
\draw[les flow] (outer) -- (stop);
\draw[les flow] (stop) -- node[les label,right] {Yes} (done);
\draw[les flow] (stop.east) -- node[les label,above] {No} (stop.east -| reset.west);

\coordinate (cut-merge) at ([yshift=5mm]cutupdate.north);
\coordinate (length-rail) at ([xshift=6mm]lengthcut.east);
\draw[les join] (lengthcut.east) -- (length-rail) |- (cut-merge);
\draw[les join] (raycut.south) -- (cut-merge);
\draw[les flow] (cut-merge) -- (cutupdate.north);

\coordinate (return-rail) at ([xshift=12mm]cutupdate.east);
\coordinate (innerloop) at (return-rail |- start.east);
\draw[les join] (cutupdate.east) -| (innerloop);
\draw[les flow] (innerloop) --
  node[les label,above,pos=.47] {$j\gets j+1$} (start.east);
\end{tikzpicture}
\caption{Local ellipsoid search at inner iteration $(k,j)$ for $d\ge2$.}
\label{fig:local-ellipsoid-flow}
\end{figure}
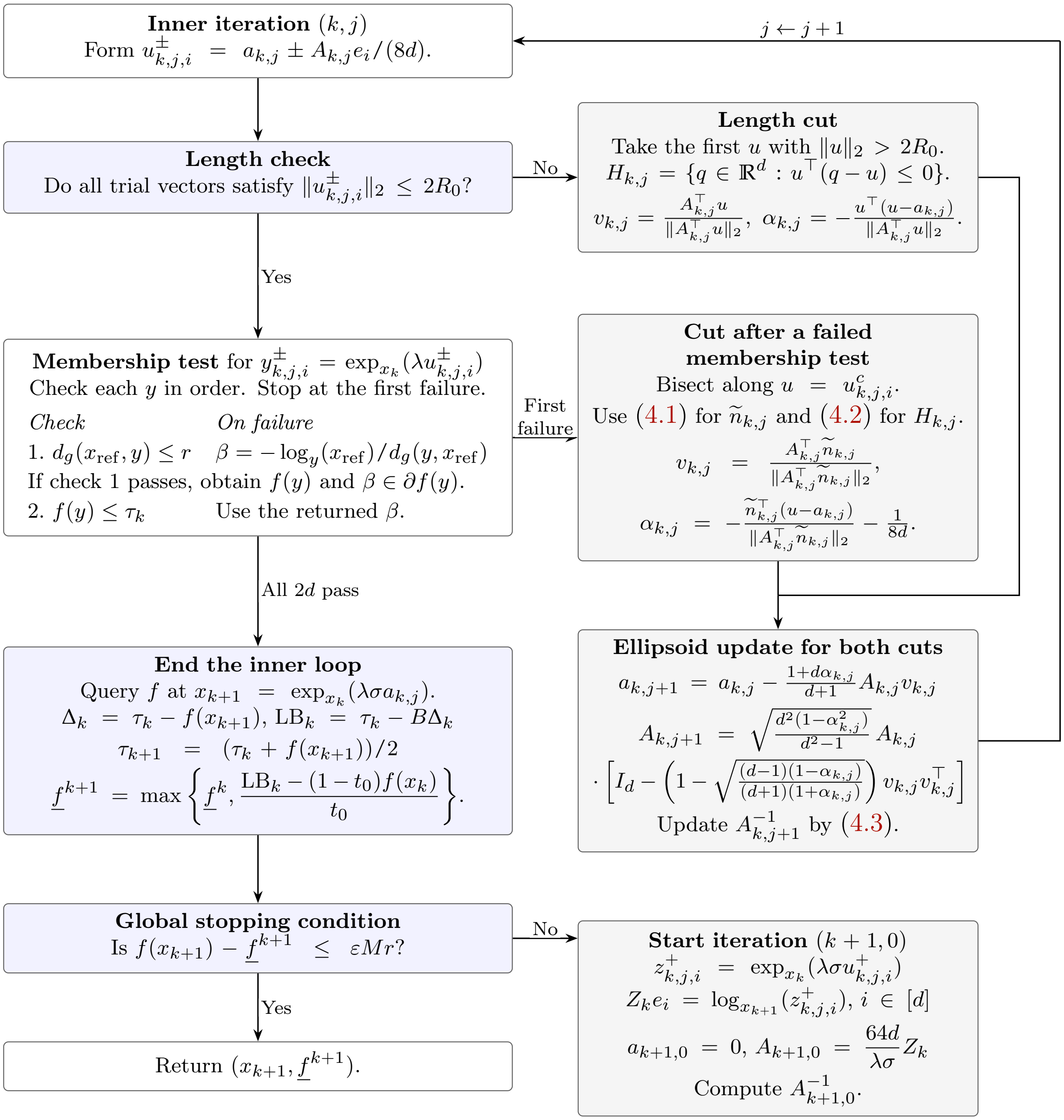

Figure~\ref{fig:local-ellipsoid-flow} illustrates the complete process at inner iteration $(k,j)$.

Finally, Algorithm~\ref{main:algorithm} gives the pseudocode for the full method.
We write $[d]=\{1,\ldots,d\}$ and order the pairs in $\min_{\mathrm{lex}}$
as $(1,+),(1,-),\ldots,(d,+),(d,-)$.
Each condition of the form $y\in \mathcal L_k$ or
$y\notin \mathcal L_k$ uses the result of the membership
test just performed at $y$.

\begin{algorithm}[!htbp]
\caption{Ellipsoid Search in Successive Tangent Spaces}
\label{main:algorithm}
\footnotesize
\linespread{0.95}\selectfont
\algtext*{EndIf}
\algtext*{EndFor}
\algtext*{EndWhile}
\begin{algorithmic}[1]
\setlength{\itemsep}{-0.36pt}
\Require $d\ge2$, $x_{\reff}$, $r,M>0$, $\varepsilon\in(0,1)$,
and $R_0,\lambda,\sigma,\chi$ as in Theorem~\ref{main:query-complexity}.
\Ensure $(x_k,\underline f^k)$ with $x_k$ queried, $\underline f^k\le f^*$, and $f(x_k)-\underline f^k\le\varepsilon Mr$.

\State $k\gets0$,\ $x_0\gets x_{\reff}$. Query $f(x_0)$.
  $\underline f^0\gets f(x_0)-Mr$.
\State $\tau_0\gets f(x_0)+MR_0/4$,\ $a_{0,0}\gets0$,\ $A_{0,0}\gets2R_0I_d$,\ $A_{0,0}^{-1}\gets I_d/(2R_0)$.
\State $t_0\gets R_0/(2r)$,\ $C_0\gets32d^{3/2}/(\lambda\sigma)$,\ $B\gets1+3C_0$.

\While{$f(x_k)-\underline f^k>\varepsilon Mr$}
  \State $j\gets0$.
  \State\label{line:les-trial-vectors}
    $u_{k,j,i}^{\pm}\gets a_{k,j}\pm A_{k,j}e_i/(8d)$,\ $i=1,\ldots,d$.
  \If{$\exists(i,s)\in\{1,\ldots,d\}\times\{+,-\}
        \text{ s.t. } \|u_{k,j,i}^{s}\|_2>2R_0$}\Comment{Length check}
    \State $(i,s)\gets\min_{\mathrm{lex}}
      \{(i,s)\in\{1,\ldots,d\}\times\{+,-\}:\|u_{k,j,i}^{s}\|_2>2R_0\}$.
    \State $v_{k,j}\gets
      \dfrac{A_{k,j}^{\top}u_{k,j,i}^{s}}
            {\|A_{k,j}^{\top}u_{k,j,i}^{s}\|_2}$,\ 
      $\alpha_{k,j}\gets
      -\dfrac{(u_{k,j,i}^{s})^\top(u_{k,j,i}^{s}-a_{k,j})}
             {\|A_{k,j}^{\top}u_{k,j,i}^{s}\|_2}$.
  \Else
    \State $y_{k,j,i}^{\pm}
      \gets\exp_{x_k}(\lambda u_{k,j,i}^{\pm})$,\ $i=1,\ldots,d$.
    \For{$(i,c)=(1,+),(1,-),\ldots,(d,+),(d,-)$}
      \State $y\gets y_{k,j,i}^{c}$.
      \If{$d_g(x_{\reff},y)>r$}\label{line:les-first-check}\Comment{Membership test (lines~\ref{line:les-first-check}--\ref{line:les-second-check})}
        \State $\beta\gets-\log_y(x_{\reff})/d_g(y,x_{\reff})$.
          \textbf{break} and go to line~\ref{line:les-failed-trial}.
      \Else
        \State\label{line:les-second-check}
          Query $f(y)$ and obtain $\beta\in\partial f(y)$.
          If $f(y)>\tau_k$, \textbf{break} and go to
          line~\ref{line:les-failed-trial}.
      \EndIf
    \EndFor

    \If{$y\notin \mathcal L_k$}\label{line:les-failed-trial}
      \State $\rho_-\gets0$,\ $\rho_+\gets\lambda$,\ $\nu_{k,j}\gets\beta$.
      \While{$\rho_+-\rho_->\chi\rho_-$}
        \State $\rho\gets(\rho_-+\rho_+)/2$,\ 
          $y\gets\exp_{x_k}(\rho u_{k,j,i}^{c})$.
          Run the membership test at $y$
          (lines~\ref{line:les-first-check}--\ref{line:les-second-check}, no jumps).
        \State \textbf{if} $y\in \mathcal L_k$ \textbf{then}
          $\rho_-\gets\rho$ \textbf{else}
          $(\rho_+,\nu_{k,j})\gets(\rho,\beta)$.
      \EndWhile
      \State $y_{k,j}^{\mathrm{fail}}
        \gets\exp_{x_k}(\rho_+u_{k,j,i}^{c})$.
        $\delta_{k,j}\gets R_0/(1024d\|A_{k,j}\|_F\|A_{k,j}^{-1}\|_F)$.
        Compute $\widetilde n_{k,j}$ by \eqref{main:cut-normal}.
      \State $v_{k,j}\gets
        \dfrac{A_{k,j}^{\top}\widetilde n_{k,j}}
              {\|A_{k,j}^{\top}\widetilde n_{k,j}\|_2}$,\ 
        $\alpha_{k,j}\gets
        -\dfrac{\widetilde n_{k,j}^{\top}(u_{k,j,i}^{c}-a_{k,j})}
               {\|A_{k,j}^{\top}\widetilde n_{k,j}\|_2}
        -\dfrac{1}{8d}$.
    \Else
      \State $x_{k+1}\gets\exp_{x_k}(\lambda\sigma a_{k,j})$. Query $f(x_{k+1})$.
      \State $\Delta_k\gets\tau_k-f(x_{k+1})$,\ $\mathrm{LB}_k\gets\tau_k-B\Delta_k$.
        \textbf{go to} line~\ref{line:les-global-bound}.
    \EndIf
  \EndIf

  \State $a_{k,j+1}\gets
    a_{k,j}-\dfrac{1+d\alpha_{k,j}}{d+1}A_{k,j}v_{k,j}$.
  \State $A_{k,j+1}\gets
    \sqrt{\dfrac{d^2(1-\alpha_{k,j}^2)}{d^2-1}}\,
    A_{k,j}\!
    \left[I_d-\left(1-
      \sqrt{\dfrac{(d-1)(1-\alpha_{k,j})}
                  {(d+1)(1+\alpha_{k,j})}}\right)
      v_{k,j}v_{k,j}^{\top}\right]$.
  \State Compute $A_{k,j+1}^{-1}$ by \eqref{main:inverse-update}.
  \State $j\gets j+1$. \textbf{go to} line~\ref{line:les-trial-vectors}.

  \State\label{line:les-global-bound}
    $\underline f^{k+1}\gets
    \max\!\left\{\underline f^k,
    \frac{\mathrm{LB}_k-(1-t_0)f(x_k)}{t_0}\right\}$.
  \State $\tau_{k+1}\gets(\tau_k+f(x_{k+1}))/2$.
  \If{$f(x_{k+1})-\underline f^{k+1}>\varepsilon Mr$}
    \For{$i=1,\ldots,d$}
      \State $z_{k,j,i}^{+}\gets\exp_{x_k}(\lambda\sigma u_{k,j,i}^{+})$,\ $Z_k e_i\gets\log_{x_{k+1}}(z_{k,j,i}^{+})$.
    \EndFor
    \State $a_{k+1,0}\gets0$,\ $A_{k+1,0}\gets64dZ_k/(\lambda\sigma)$.
    \State Compute $A_{k+1,0}^{-1}$ by Gaussian elimination with pivoting.
  \EndIf
  \State $k\gets k+1$.
\EndWhile
\State \Return $(x_k,\underline f^k)$.
\end{algorithmic}
\end{algorithm}

\section{Theoretical Guarantees}\label{main:theory}

In this section, we provide the theoretical guarantees for
Algorithm~\ref{main:algorithm}. Specifically, we show that the
algorithm uses
$O\!\left(\operatorname{poly}(d,\zeta_{r\sqrt K})
\log(2/\varepsilon)\right)$ first-order oracle queries and that
the worst-case number of arithmetic operations between consecutive queries
is $O(d^4\log(2d))$,
independently of $\varepsilon$ and $r\sqrt K$. Together, these bounds resolve
parts~(a) and~(b) of the open question posed by
\citet{criscitiello2023open} for locally symmetric manifolds
in the $\exp$/$\log$ computation model specified below.

We first state the convergence guarantee of Algorithm \ref{main:algorithm}, which answers part (a) of the open problem.

\begin{theorem}\label{main:query-complexity}
Suppose that the assumptions of Section~\ref{main:setup} hold with
$d\ge2$. In particular, $\cM$ is locally symmetric with sectional
curvatures in $[-K,K]$ for a known $K\ge0$, and
$f:\overline B(x_{\reff},r)\to\mathbb R$ is geodesically convex
and $M$-Lipschitz continuous. For any $\varepsilon\in(0,1)$, set
$L=\lceil\log_2(4d)\rceil$. We apply Algorithm~\ref{main:algorithm} with
\[
R_0=\frac{r}{\max\{128,1024r\sqrt K\}},\
\lambda=\frac{1}{1024d^{10}L^{14}},\
\sigma=\frac{1}{1024d^{29/4}L^{10}},\
\chi=\frac{1}{1024d^2L^2}.
\]
The algorithm returns a queried point $x_k\in\overline B(x_{\reff},r)$ and a lower bound $\underline f^k$ satisfying
\[
\underline f^k\le f^*,\
f(x_k)-\underline f^k\le\varepsilon Mr.
\]
Therefore, we have $f(x_k)-f^*\le \varepsilon Mr$.
Moreover, the first-order oracle call complexity is at most
\[
O\left(
(1+r\sqrt K)d^{87/4}\log^{25}(2d)
\log\frac{2}{\varepsilon}
\right).
\]
\end{theorem}
Since $\tanh s\le\min\{s,1\}$ for $s>0$ and $\zeta_0=1$,
the definition in Section~\ref{main:setup} implies
$1+r\sqrt K\le2\max\{1,r\sqrt K\}\le2\zeta_{r\sqrt K}$.
Thus the query bound is
$O\bigl(\operatorname{poly}(d,\zeta_{r\sqrt K})\log(2/\varepsilon)\bigr)$.
This answers part~(a) of the open question in \citet{criscitiello2023open}.

We now address part~(b) of the open problem, which asks whether the next
query point can be computed using only a polynomial number
of arithmetic operations in $d$ and $\zeta_{r\sqrt K}$.

Recall that Algorithm~\ref{main:algorithm} may perform
multiple ellipsoid updates without querying the first-order
oracle. For example, whenever a trial vector fails the
length check, the algorithm updates the ellipsoid and
proceeds to the next inner iteration without evaluating $f$.
Therefore, we need to bound the total number of arithmetic
operations between any two consecutive oracle queries.

We use exact real arithmetic and represent tangent vectors
in a fixed orthonormal basis at each point.
Following \citet{kim2022accelerated}, we assume access to
the exponential and logarithm maps.
In our computation model, each scalar addition, subtraction,
multiplication, division, comparison, and square root counts
as one arithmetic operation, as does each evaluation of
$\exp$ or $\log$.

\begin{theorem}\label{main:operation-complexity}
Under the assumptions and parameter choices of
Theorem~\ref{main:query-complexity}, the number of
arithmetic operations performed by Algorithm~\ref{main:algorithm}
between any two consecutive first-order oracle queries is
at most $O\left(d^4\log(2d)\right)$.
\end{theorem}

In particular, the arithmetic complexity per query is
polynomial in $d$ and independent of both $\varepsilon$ and $r\sqrt K$.
This answers part~(b) of the open problem in
\citet{criscitiello2023open} under the stated computation model.
Combining these two theorems, we solve the open problem \citep{criscitiello2023open} for locally symmetric Riemannian manifolds.

\subsection*{Proof Sketch of Theorems~\ref{main:query-complexity} and~\ref{main:operation-complexity}}

Two contractions control the complexity. The first bounds the
number of cuts per outer iteration. The second bounds the number
of outer iterations. For $\Phi_k:=\tau_k-\underline f^k$, we show
\[
\frac{\operatorname{vol}(E_{k,j+1})}{\operatorname{vol}(E_{k,j})}
\le e^{-1/(10d)}\ \text{at each cut},\ 
\Phi_{k+1}\le\left(1-\frac{t_0}{2B}\right)\Phi_k.
\]

\emph{Step I. Bounding the number of cuts.}
The target $\mathcal L_k$ stays fixed throughout the inner loop.
A length cut retains $\log_{x_k}\mathcal L_k\subseteq R_0B_2$.
After a failed membership test, Lemma~\ref{lem:failed-test-cut-validity}
shows that the allowance in \eqref{main:failed-test-cut} covers
the linearization and finite difference errors.

Thus every $E_{k,j}$ contains the same convex hull.
Using $\overline B(x_0,R_0/4)\subseteq\mathcal L_0$ at initialization
and Lemma~\ref{lem:outer-ellipsoid-initialization} thereafter, we have
\[
\beta_*E_{k,0}\subseteq\operatorname{conv}(\log_{x_k}\mathcal L_k)
\subseteq E_{k,j},\ \beta_*=\frac1{8C_0}.
\]
By Lemmas~\ref{lem:length-cut-ellipsoid} and~\ref{lem:failed-test-ellipsoid},
\[
\beta_*^d\le
\frac{\operatorname{vol}(E_{k,j})}{\operatorname{vol}(E_{k,0})}
\le e^{-j/(10d)}
\ \Longrightarrow\ 
j\le10d^2\log(8C_0)=O(d^2\log(2d)).
\]

\emph{Step II. Keeping $\beta_*$ independent of the axis lengths.}
To control errors even along the shortest axis, we use the norm
with unit ball
\[
K_{x_k}:=\operatorname{conv}(\log_{x_k}\mathcal L_k
\cup(-\log_{x_k}\mathcal L_k))
\subseteq E_{k,j}-E_{k,j}=2A_{k,j}B_2,
\]
where the inclusion uses $0\in\log_{x_k}\mathcal L_k$.
Local symmetry makes the curvature tensor parallel. We bound
its norm by $C_d=O(d^3L^3)$ through the cubic coefficients of
geodesic midpoint maps in logarithmic coordinates.

When all trial points pass the membership test,
$\log_{x_k}(z_{k,j,i}^{\pm})$ lie in $\sigma K_{x_k}$ and are
symmetric about $\log_{x_k}(x_{k+1})$.
Let $Q$ represent parallel transport from $x_{k+1}$ to $x_k$.
The Jacobi equation bounds the deviation from translation by
$O(C_d\sigma^3)$ in the $K_{x_k}$-norm. In ellipsoid coordinates, we have
\[
\left\|A_{k,j}^{-1}Q\log_{x_{k+1}}(z_{k,j,i}^{\pm})
\mp\frac{\lambda\sigma}{8d}e_i\right\|_2\le\frac1{C_0}.
\]
In every unit direction, the maximum projection is at least
$\lambda\sigma/(8d^{3/2})-1/C_0=3/C_0$.
For the full target the change in each logarithm is at most
$3C_d\sigma$ in the $K_{x_k}$-norm. Hence
\[
\frac3{C_0}B_2
\subseteq\operatorname{conv}(A_{k,j}^{-1}Q\log_{x_{k+1}}\mathcal L_k)
\subseteq2(1+3C_d\sigma)B_2\subseteq3B_2.
\]

Taking midpoints with $x_{k+1}$ maps each target into the other
by geodesic convexity, the threshold update and
$d_g(x_k,x_{k+1})\le R_0/2$. Since midpoints halve logarithms, we get
\[
\frac3{2C_0}B_2
\subseteq\operatorname{conv}(A_{k,j}^{-1}Q\log_{x_{k+1}}\mathcal L_{k+1})
\subseteq6B_2.
\]
For $A_{k+1,0}=64dZ_k/(\lambda\sigma)$, the $d$ column errors
for the positive signs yield
\[
\|A_{k,j}^{-1}QA_{k+1,0}-8I_d\|_2
\le\frac{64d\sqrt d}{\lambda\sigma C_0}=2.
\]
Thus $6B_2\subseteq A_{k,j}^{-1}QE_{k+1,0}\subseteq10B_2$.
Since $10\beta_*\le3/(2C_0)$, both inclusions in Step I hold at $k+1$.

\emph{Step III. Bounding the cost per outer iteration.}
Bisection requires the stronger inclusion
\[
\rho_*E_{k,0}\subseteq\log_{x_k}\mathcal L_k,\ 
\rho_*=\frac{\beta_*^2}{24C_d}.
\]
Along such a displacement up to a first boundary point, each
transported logarithm changes by a vector in $(\beta_*/8)E_{k,0}$.
By Step I the new logarithms would still surround zero in every
direction, contradicting a supporting hyperplane at that point.

Since $0,u_{k,j,i}^{c}\in E_{k,j}$ and each shape update stretches
by at most $e^{1/d^2}$, the failing endpoint satisfies
\[
\rho_*<\rho_+\|A_{k,0}^{-1}u_{k,j,i}^{c}\|_2
\le2\rho_+e^{j/d^2}\le2\rho_+\beta_*^{-10}.
\]
Thus $\rho_+^{-1}$ and $\chi^{-1}$ are polynomially bounded in $d$,
so bisection takes $O(\log(2d))$ tests. Each test costs $O(d)$
operations and at most one query. Each rank-one update costs $O(d^2)$.
Including the final query and the next initialization, we obtain
\[
\begin{aligned}
\text{Queries per outer iteration}
&\le1+O(d^2\log(2d))(2d+O(\log(2d)))=O(d^3\log(2d)),\\
\text{Operations per outer iteration}
&\le O(d^2\log(2d))O(d^2)+O(d^3)=O(d^4\log(2d)).
\end{aligned}
\]
\emph{Step IV. Bounding the total number of queries.} Recall that $\Delta_k=\tau_k-f(x_{k+1})$ and
$B=1+3C_0$, where $C_0=32d^{3/2}/(\lambda\sigma)$. 
The point at fraction $t_0=R_0/(2r)$ along the geodesic from $x_k$
to a global minimizer lies in $D(x_k)$. By
Lemma~\ref{lem:passing-trial-points} and geodesic convexity,
\[
\tau_k-B\Delta_k\le m_k\le(1-t_0)f(x_k)+t_0f^*.
\]
Thus the lower bound update preserves $\underline f^{k+1}\le f^*$
and implies $t_0(\tau_k-\underline f^{k+1})\le B\Delta_k$
since $f(x_k)<\tau_k$. Using $\tau_k-\tau_{k+1}=\Delta_k/2$, we obtain
\[
t_0\Phi_k
\le B\Delta_k+t_0(\underline f^{k+1}-\underline f^k)
\le2B(\Phi_k-\Phi_{k+1}).
\]
Hence $f(x_k)-\underline f^k<\Phi_k\le2Mr e^{-kt_0/(2B)}$.
By Step III and the parameter choices in
Theorem~\ref{main:query-complexity},
\[
\begin{aligned}
\text{Total queries}
&\le1+
\underbrace{O\left(\frac B{t_0}\log\frac2\varepsilon\right)}
_{\text{Outer iterations}}
\underbrace{O(d^3\log(2d))}_{\text{Queries per outer iteration}}=O\left((1+r\sqrt K)d^{87/4}\log^{25}(2d)
\log\frac2\varepsilon\right).
\end{aligned}
\]
This proves Theorem~\ref{main:query-complexity}.

\emph{Step V. Bounding the work between consecutive oracle queries.}
Let $W_\ell$ denote the number of arithmetic operations between
queries $\ell$ and $\ell+1$, and let $W(k)$ denote the cost of
outer iteration $k$, including the initialization of the next
ellipsoid if the algorithm continues.

Every completed outer iteration queries $x_{k+1}$.
Hence no complete outer iteration can lie strictly between
two consecutive queries. Apart from the $O(d^2)$ initialization
after the query at $x_0$, the intervening work belongs to at
most two successive outer iterations. By Step III,
\[
W_\ell\le O(d^2)+2\max_k W(k)
\le O(d^2)+2\cdot O(d^4\log(2d))
=O(d^4\log(2d)).
\]
This bound holds for every $\ell$, proving
Theorem~\ref{main:operation-complexity}. The complete proofs of both theorems are given in the
Online Companion.
 
\section{Discussion}

In this paper, we develop a deterministic first-order algorithm
for geodesically convex optimization on locally symmetric
Riemannian manifolds, resolving both parts of the open problem
posed by \citet{criscitiello2023open}  for manifolds with this structure.
Several directions remain open for future research.
First, the most natural direction is to remove the local
symmetry assumption and fully resolve the original open problem
for general Riemannian manifolds with bounded sectional curvature.
Second, it would be interesting to improve the dependence on
the dimension $d$ in both complexity bounds.
In particular, achieving a nearly quadratic dependence
on $d$ for both complexities, as in hyperbolic space
\citep{zhang2026oneshot}, would be a very interesting direction.
We leave the investigation for future work.

\bibliographystyle{plainnat}
\bibliography{refs}

\appendix

\section{Supporting Lemmas}\label{app:tools}
In this section, we collect the supporting lemmas used in
the analysis of Algorithm~\ref{main:algorithm}. These results
fall into two categories.

The first category consists of the results established in
this paper. \textbf{Specifically, Lemmas~\ref{lem:curvature-products}
and~\ref{lem:curvature-tensor},
Lemma~\ref{lem:distance-hessian}\textup{(ii)}, and
Lemmas~\ref{lem:local-log-rebase}-\ref{lem:extended-ray-taylor}}
establish geometric properties used in our analysis of
locally symmetric Riemannian manifolds.
We also establish an auxiliary polynomial inequality in \textbf{Lemma~\ref{lem:even-polynomial}}.
The proofs of these results are provided in
Appendix~\ref{app:lemma-proofs}.

The second category consists of existing results from the
literature, including Lemma~\ref{lem:distance-hessian}\textup{(i)}.
We state these results in our notation and provide the
corresponding references.

Before presenting the lemmas, we summarize the notation
for subgradients and derivatives on Riemannian manifolds
in Table~\ref{tab:notation}.
\begin{table}[htbp]
\centering
\small
\caption{Notation for subgradients and derivatives on $(\mathcal M,g)$.}
\label{tab:notation}
\begin{tabular}{@{}>{\raggedright\arraybackslash}p{0.24\linewidth}@{\hspace{0.03\linewidth}}>{\raggedright\arraybackslash}p{0.73\linewidth}@{}}
\toprule
\textbf{Notation} & \textbf{Definition} \\
\midrule
$\partial f(x)$
& The set of all $\beta\in T_x\mathcal M$ such that
$f(y)\ge f(x)+\langle\beta,\log_x(y)\rangle_x$ for every feasible $y$. \\
\addlinespace
$\operatorname{grad}F(x)$
& The unique vector in $T_x\mathcal M$ satisfying
$\langle\operatorname{grad}F(x),v\rangle_x=(dF)_x v$
for every $v\in T_x\mathcal M$, where $F$ is a smooth real-valued function. \\
\addlinespace
$\operatorname{Hess}F(x)$
& The linear operator on $T_x\mathcal M$ defined by
$\operatorname{Hess}F(x)[v]=\nabla_v\operatorname{grad}F$. \\
\addlinespace
$\nabla_XY$
& The covariant derivative of the vector field $Y$ along $X$
with respect to the Levi--Civita connection of $g$. \\
\addlinespace
$\nabla_t^2J$
& The second covariant derivative $\nabla_t(\nabla_t J)$ of a vector
field $J$ along a curve parametrized by $t$. \\
\addlinespace
$\partial_s c_s(t)$
& The velocity of $s\mapsto c_s(t)$ at fixed $t$. For a variation
of geodesics, $J(t)=\left.\partial_s c_s(t)\right|_{s=0}$ is the Jacobi field. \\
\addlinespace
$(d\exp_x)_v$, $(d\log_x)_y$
& The differentials of $\exp_x$ at $v$ and $\log_x$ at $y$.
On a normal neighborhood of $x$, with $v=\log_x(y)$, these are
inverse linear maps between $T_x\mathcal M$ and $T_y\mathcal M$. \\
\addlinespace
$J'(t)$, $J''(t)$
& The first and second ordinary derivatives of the components of
$J(t)$ in a parallel orthonormal frame along the geodesic. \\
\bottomrule
\end{tabular}
\end{table}

Let $\nabla$ denote the Levi-Civita connection of $g$.
As in Table~\ref{tab:notation}, we use $\operatorname{grad}F$ and
$\operatorname{Hess}F$ for the gradient and Hessian of a smooth
real-valued function $F$. A subscript $z$ on either operator
indicates differentiation in $z$ with the other variables fixed.
For smooth vector fields $X,Y,Z$ on $\mathcal M$, we define
the \emph{Riemann curvature tensor} $\mathcal R$ by
\[
\mathcal R(X,Y)Z
=\nabla_X\nabla_Y Z-\nabla_Y\nabla_X Z-\nabla_{[X,Y]}Z,
\]
where the Lie bracket acts on a smooth function $F$ by
$[X,Y]F=X(YF)-Y(XF)$.
For each $z\in\mathcal M$, we denote by $\mathcal R_z$
the value of $\mathcal R$ at $z$, which is a trilinear map
$\mathcal R_z:(T_z\mathcal M)^3\to T_z\mathcal M$
satisfying $\mathcal R_z(X_z,Y_z)Z_z
=\bigl(\mathcal R(X,Y)Z\bigr)_z$. Along a curve, $\nabla_t$ denotes covariant differentiation
with respect to $t$.

\begin{lemma}[Jacobi Equation \citep{lee2018introduction}]\label{lem:jacobi-equation}
Let $c_s:I\to\mathcal M$ be a smooth family of geodesics for
$s$ near zero, where $I$ is an open interval containing zero.
The variation field along $c=c_0$ is
$J(t):=\left.\partial_s c_s(t)\right|_{s=0}\in T_{c(t)}\mathcal M$.
\begin{enumerate}[label=\textup{(\roman*)},leftmargin=*]
\item For every $t\in I$, $(\nabla_t^2J)(t)+\mathcal R_{c(t)}(J(t),\dot c(t))\dot c(t)=0$.

\item The manifold is locally symmetric if and only if
\[
(\nabla_v\mathcal R)_z(a,b)u=0,\
z\in\mathcal M,\ v,a,b,u\in T_z\mathcal M.
\]
In this case, set $z=c(0)$, $a=\dot c(0)$ and
$T_a w:=\mathcal R_z(w,a)a$ for $w\in T_z\mathcal M$.
For parallel transport $P_{z\to c(t)}$ along $c(t)=\exp_z(ta)$,
\[
\mathcal R_{c(t)}(P_{z\to c(t)}w,\dot c(t))\dot c(t)
=P_{z\to c(t)}T_a w,\ w\in T_z\mathcal M,\ t\in I.
\]
Choose an orthonormal basis $\{e_i(0)\}_{i=1}^d$ of $T_z\mathcal M$.
Set $e_i(t)=P_{z\to c(t)}e_i(0)$ and write $J(t)=\sum_{i=1}^d J_i(t)e_i(t)$.
Since $(\nabla_t e_i)(t)=0$, the components satisfy
\[
J_i''(t)+\sum_{j=1}^d (T_a)_{ij}J_j(t)=0,\ i\in[d],\ t\in I,
\]
where $(T_a)_{ij}=\langle T_a e_j(0),e_i(0)\rangle_z$ for $i,j\in[d]$.
\end{enumerate}
\end{lemma}

In Lemmas~\ref{lem:curvature-products}--\ref{lem:local-log-rebase},
let $(\mathcal M,g)$ be a complete $d$-dimensional locally
symmetric Riemannian manifold with $d\ge2$ and sectional
curvatures in $[-K,K]$. Let $\mathcal L\subseteq\mathcal M$
be a compact geodesically convex set with nonempty interior
and diameter at most $2R$, where $R>0$ and $R\sqrt K\le1/1024$. Set $L=\lceil\log_2(4d)\rceil$ and
\[
C_d=
\begin{cases}
1,&d=2,\\
432d^3L^3,&d\ge3.
\end{cases}
\]

For $z\in\mathcal L$, set $\log_z\mathcal L:=\{\log_z(y):y\in\mathcal L\},\
K_z:=\operatorname{conv}\bigl(\log_z\mathcal L\cup(-\log_z\mathcal L)\bigr)
\subseteq T_z\mathcal M$.

For $y\in\mathcal L$, the minimizing segment from $z$ to $y$
is unique and has length at most $2R$. Since $2R\sqrt K<\pi$,
Lemma~\ref{lem:distance-comparison} implies that
$(d\exp_z)_{\log_z(y)}$ is invertible. By Lemma~\ref{lem:cut-radius},
$\log_z$ is a local diffeomorphism near $y$.

Since $\log_z$ is continuous and open near every such $y$,
the image of the compact set $\mathcal L$ is compact, and
the image of its nonempty interior contains an open ball.
Averaging this ball with its negative produces an open ball
about zero in $K_z$. Also $\|\log_z(y)\|_z\le2R$,
so convexity of the Riemannian norm implies
$K_z\subseteq\{v\in T_z\mathcal M:\|v\|_z\le2R\}$.
The compact symmetric convex body $K_z$ induces a norm
$\|\cdot\|_{K_z}:T_z\mathcal M\to[0,\infty)$ defined by
\[
\|v\|_{K_z}:=\inf\{t>0:v\in tK_z\},
\ v\in T_z\mathcal M,
\]
where $tK_z:=\{tw:w\in K_z\}$. In particular, $K_z=\{v\in T_z\mathcal M:\|v\|_{K_z}\le1\}$.

For a linear operator $D:T_z\mathcal M\to T_z\mathcal M$,
we define its induced operator norm by
\[
\|D\|_{K_z}
:=\sup_{v\in T_z\mathcal M,\ v\ne0}
\frac{\|Dv\|_{K_z}}{\|v\|_{K_z}}
=\sup_{v\in K_z}\|Dv\|_{K_z}.
\]
Similarly, for the Riemann curvature tensor
$\mathcal R_z:(T_z\mathcal M)^3\to T_z\mathcal M$,
we define its induced norm by
\[
\|\mathcal R_z\|_{K_z}
:=\sup_{a,b,c\in K_z}
\|\mathcal R_z(a,b)c\|_{K_z}.
\]
Normalizing each nonzero argument in this supremum, we obtain
\begin{equation}\label{app:trilinear-bound}
\|\mathcal R_z(a,b)c\|_{K_z}
\le\|\mathcal R_z\|_{K_z}
\|a\|_{K_z}\|b\|_{K_z}\|c\|_{K_z},\
a,b,c\in T_z\mathcal M.
\end{equation}
When any argument vanishes, both sides are zero by trilinearity.
For matrices in orthonormal coordinates we use
$\|A\|_2=\sup_{\|v\|_2\le1}\|Av\|_2$.

\begin{lemma}\label{lem:curvature-products}
Fix $z\in\mathcal L$ and $0<\ell\le2R$.
Let $j\ge d-1$ be an integer. For $i=1,\ldots,j$,
let $v_i,w_i\in K_z$ satisfy
\[
\max\{\|v_i\|_z,\|w_i\|_z\}\le\ell,
\]
and define the linear operator $D_i:T_z\mathcal M\to T_z\mathcal M$
by $D_i v=\mathcal R_z(v_i,v)w_i$. Then
\[
\|D_j\cdots D_1\|_{K_z}
\le\sqrt d\,
\left(32\sqrt d\max\{1,\|\mathcal R_z\|_{K_z}\}\right)^{d-1}
(4K\ell^2)^{j-d+1},
\]
with the convention $0^0=1$.
\end{lemma}

To bound the curvature tensor in this norm, we use geodesic
interpolation. For $v,w\in\log_z\mathcal L$, let
$y_v=\exp_z(v)$ and $y_w=\exp_z(w)$. In the tangent space at $z$,
the segment from $y_v$ to $y_w$ has coordinates
\begin{equation}\label{app:interpolation-definition}
\mu_t(v,w):=\log_z\!\left(\exp_{y_v}(t\log_{y_v}(y_w))\right),\
0\le t\le1.
\end{equation}
The same formula defines $\mu_t$ for nearby tangent vectors
and for $t>1$ wherever the minimizing logarithms are smooth.
This extension lets us differentiate at boundary points of
$\log_z\mathcal L$. For a function analytic near $s=0$, write $[s^m]$
for the coefficient of $s^m$ in its Taylor series at zero.

Set $G=d-1$ and $\kappa_z=\max\{1,\|\mathcal R_z\|_{K_z}\}$.
The following odd degree will be used for both the interpolation
and the Hessian estimates. For $\alpha\ge1$, set
\begin{equation}\label{app:degree-gauge}
N(\alpha):=2\left(G+\left\lceil
\frac{G\log_2(8192\sqrt d\,\alpha)+\tfrac12\log_2d+3}{8}
\right\rceil\right)+1,\ N:=N(C_d).
\end{equation}

\begin{lemma}\label{lem:curvature-tensor}
For every $z\in\mathcal L$,
\begin{equation}\label{app:curvature-gauge}
\kappa_z\le\min\{C_d,16N^3\},\
9\le N\le3dL,\ N\le2.4dL\ \text{if }d\ge5.
\end{equation}
In particular, $\|\mathcal R_z\|_{K_z}\le C_d$.
For $v,w\in\log_z\mathcal L$ and $0\le t\le1$, the Taylor
series of $s\mapsto\mu_t(sv,sw)$ at zero agrees with this map
on $[0,1]$, contains only odd powers, and satisfies
\begin{equation}\label{app:interpolation-tail}
\|[s^{N+2+2i}]\mu_t(sv,sw)\|_{K_z}\le2^{-7-8i},\
i=0,1,\ldots.
\end{equation}
\end{lemma}

For $\xi<\pi^2$, set
\[
\psi(\xi)=
\begin{cases}
\sqrt{\xi}\cot\sqrt{\xi},&0<\xi<\pi^2,\\
1,&\xi=0,\\
\sqrt{-\xi}\coth\sqrt{-\xi},&\xi<0.
\end{cases}
\]
For a self-adjoint operator $T$ with eigenvalues less than
$\pi^2$, define $\psi(T)$ on each eigenspace by
$\psi(T)v=\psi(\xi)v$ whenever $Tv=\xi v$.

\begin{lemma}\label{lem:distance-hessian}
For $a\in T_z\mathcal M$, recall that $T_a:T_z\mathcal M\to T_z\mathcal M$
is defined by $T_a w=\mathcal R_z(w,a)a$.
\begin{enumerate}[label=\textup{(\roman*)},leftmargin=*]
\item \citep{ferreira2013newton}
Let $z,y\in\mathcal M$ be such that the minimizing logarithm
is smooth near $(z,y)$ and $d_g(z,y)\sqrt K<\pi$.
For $a=\log_z(y)$, we have
\begin{equation}\label{app:endpoint-jacobi}
\operatorname{Hess}_z\!\left(\tfrac12 d_g(z,y)^2\right)[w]
=-\nabla_w\log_z(y)=\psi(T_a)w,\ w\in T_z\mathcal M.
\end{equation}
Here $T_a=d_g(z,y)^2T_{a/\|a\|_z}$ for $z\ne y$,
and $\psi(T_0)=I$ for $z=y$.
\item For $z,y\in\mathcal L$, we have
\[
\left\|\operatorname{Hess}_z\!\left(\tfrac12d_g(z,y)^2\right)
\right\|_{K_z}\le2C_d.
\]
More precisely, for $a\in\log_z\mathcal L$ and $0\le t\le1$,
\begin{equation}\label{app:jacobi-gauge}
\begin{aligned}
\|\psi(T_a)\|_{K_z}&\le\min\{11N^3,2C_d\},\ \|\psi(t^2T_a)-t\psi(T_a)\|_{K_z}&\le2.05N^2.
\end{aligned}
\end{equation}
\end{enumerate}
\end{lemma}

\begin{lemma}\label{lem:local-log-rebase}
For $x\in\mathcal M$, we denote the injectivity radius at $x$
by $\operatorname{inj}_{\mathcal M}(x)$. Specifically,
\[
\operatorname{inj}_{\mathcal M}(x)
=\sup\left\{
\rho>0:
\left.\exp_x\right|_{B_{T_x\mathcal M}(0,\rho)}
\text{ is a diffeomorphism onto }B_g(x,\rho)
\right\},
\]
where
$B_{T_x\mathcal M}(0,\rho)
=\{v\in T_x\mathcal M:\|v\|_x<\rho\}$
and
$B_g(x,\rho)=\{y\in\mathcal M:d_g(x,y)<\rho\}$.

Fix $x\in\mathcal L$. Then the following statements hold.

\begin{enumerate}[label=\textup{(\roman*)},leftmargin=*]
\item Suppose that $2R<\operatorname{inj}_{\mathcal M}(x)$
and $0<h\le1/(28\sqrt{C_d})$.
Let $u,v\in T_x\mathcal M$ satisfy
\[
\max\{\|u\|_{K_x},\|v\|_{K_x}\}\le\frac{7h}{4},\
\min\{\|u\|_{K_x},\|v\|_{K_x}\}\le h.
\]
Then
\begin{equation}\label{app:local-log-rebase}
\left\|
P_{\exp_x(u)\to x}
\log_{\exp_x(u)}\bigl(\exp_x(v)\bigr)
-(v-u)
\right\|_{K_x}
\le\frac{147}{64}C_dh^3.
\end{equation}

\item Let $x'\in\mathcal L$ and $u=\log_x(x')$.
If $\|u\|_{K_x}\le1/(20C_d)$, then for every $y\in\mathcal L$,
\[
\left\|
P_{x'\to x}\log_{x'}(y)-\log_x(y)
\right\|_{K_x}
\le3C_d\|u\|_{K_x}.
\]
In particular,
\begin{equation}\label{app:target-log-rebase}
\left\|
P_{x'\to x}\log_{x'}(y)
-\bigl(\log_x(y)-u\bigr)
\right\|_{K_x}
\le(1+3C_d)\|u\|_{K_x}.
\end{equation}
Moreover, the unit balls $K_x$ and $K_{x'}$ satisfy
\begin{equation}\label{app:rebase-unit-balls}
(1-3C_d\|u\|_{K_x})K_x
\subseteq P_{x'\to x}K_{x'}
\subseteq(1+3C_d\|u\|_{K_x})K_x.
\end{equation}
\end{enumerate}
\end{lemma}

\begin{lemma}\label{lem:log-convex-hull}
Let $\mathcal L$ be a nonempty compact geodesically convex subset
of a geodesically convex normal neighborhood $U$ in a Riemannian
manifold $(\mathcal M,g)$. Suppose that $z\mapsto d_g(z,y)^2/2$
is smooth and strictly geodesically convex on $U$ for every
$y\in\mathcal L$. For $x\in U$ and $y_1,\ldots,y_N\in\mathcal L$,
we have
\[
\begin{aligned}
0\in\operatorname{conv}\{\log_x(y_1),\ldots,\log_x(y_N)\}
&\ \Longrightarrow\ x\in\mathcal L,\\
0\in\operatorname{int}_{T_x\mathcal M}\operatorname{conv}
\{\log_x(y_1),\ldots,\log_x(y_N)\}
&\ \Longrightarrow\ x\in\operatorname{int}_{\mathcal M}\mathcal L.
\end{aligned}
\]
\end{lemma}

\begin{lemma}\label{lem:inner-ellipsoid}
Let $(\mathcal M,g)$, $\mathcal L$, $R$ and $C_d$ be as in
Lemma~\ref{lem:local-log-rebase}. Suppose that $\mathcal L$
and $U$ satisfy the hypotheses of Lemma~\ref{lem:log-convex-hull}.
Fix $x\in\operatorname{int}_{\mathcal M}\mathcal L$ with
$2R<\operatorname{inj}_{\mathcal M}(x)$.
In orthonormal coordinates at $x$, let $A\in\mathbb R^{d\times d}$
be invertible and $0<\beta\le1$. If
\[
\beta AB_2\subseteq\operatorname{conv}(\log_x\mathcal L)
\subseteq AB_2,
\]
then $\frac{\beta^2}{24C_d}AB_2\subseteq\log_x\mathcal L$.
\end{lemma}

\begin{lemma}\label{lem:ball-separation}
Under the assumptions of Section~\ref{main:setup}, let $d\ge2$,
$R_0>0$, $128R_0\le r$, and $R_0\sqrt K\le1/1024$.
Then the following statements hold.

\begin{enumerate}[label=\textup{(\roman*)},leftmargin=*]
\item For every $p\in\mathcal M$ satisfying
$d_g(x_{\reff},p)\le r+2R_0$, we have $\operatorname{inj}_{\mathcal M}(p)\ge4R_0$.

\item Let $x\in\overline B(x_{\reff},r)$, $z\in D(x)$,
$y\in\mathcal M$ such that $d_g(x,y)<2R_0$.
\begin{itemize}
    \item If $d_g(x,y)>R_0$, then $\langle
-\frac{\log_y(x)}{d_g(y,x)},\log_y(z)
\rangle_y<0$.
\item If $d_g(x,y)\le R_0$ and $d_g(x_{\reff},y)>r$, then $\langle
-\frac{\log_y(x_{\reff})}{d_g(y,x_{\reff})},\log_y(z)
\rangle_y<0$.
\end{itemize}
In both cases, the logarithmic maps appearing in the
inequalities are uniquely defined.
\end{enumerate}
\end{lemma}

\begin{lemma}\label{lem:extended-ray-taylor}
Let $\mathcal L\subseteq\overline B(x_{\reff},r)$ be a compact
geodesically convex set with nonempty interior and diameter
at most $2R_0$. Suppose that $d\ge2$ and the assumptions of
Section~\ref{main:setup} hold. Let $R_0$, $\lambda$, and $\chi$
be specified as in Theorem~\ref{main:query-complexity}.

For each $z\in\mathcal L$ and $n\in T_z\mathcal M$, the support
function of $K_z$ satisfies
\[
h_z(n):=\sup_{v\in K_z}|\langle n,v\rangle_z|
=\max_{w\in\mathcal L}|\langle n,\log_z(w)\rangle_z|.
\]
The equality holds because a linear functional attains the
same supremum on a set and its convex hull, and $K_z$ is symmetric.
Let $b,p\in\mathcal L$ satisfy $d_g(b,p)\le2\lambda R_0$.
For $1\le s\le1+\chi$, set $y=\exp_b\bigl(s\log_b(p)\bigr)$.
For $\xi\in T_y\mathcal M$, define $F(w)=\langle\xi,\log_y(w)\rangle_y$
where the minimizing logarithm is smooth, and set $n=\operatorname{grad}F(b)$.
Then, for every $q\in\log_b\mathcal L$ and
$0\le t\le\lambda$, we have
\[
\left|
F\bigl(\exp_b(tq)\bigr)-F(b)-t\langle n,q\rangle_b
\right|
\le\frac{t}{20d}h_b(n).
\]
\end{lemma}

In Lemmas~\ref{lem:markov-inequality}--\ref{lem:chebyshev-extension},
$V$ is a finite-dimensional real normed space and $n\ge1$ is an integer.
The scalar bounds extend to a polynomial $p:\mathbb R\to V$
by taking the supremum over linear functionals $\ell$ with
$\|\ell\|_*:=\sup_{\|v\|\le1}|\ell(v)|\le1$. For every integer $k\ge0$,
\[
\|p^{(k)}(x)\|=\sup_{\|\ell\|_*\le1}|(\ell\circ p)^{(k)}(x)|,\
\|[s^k]p(s)\|=\sup_{\|\ell\|_*\le1}|[s^k](\ell\circ p)(s)|.
\]

\begin{lemma}[Markov's Inequality \citep{borwein1995polynomials}]\label{lem:markov-inequality}
For a polynomial $p:\mathbb R\to V$ of degree at most $n$ and $a<b$,
\[
\max_{x\in[a,b]}\|p'(x)\|
\le\frac{2n^2}{b-a}\max_{x\in[a,b]}\|p(x)\|.
\]
\end{lemma}

\begin{lemma}[Markov's Coefficient Inequality \citep{osipov2008extremal}]\label{lem:markov-cubic}
Let $n\ge3$ be odd. For every polynomial $p:\mathbb R\to V$
of degree at most $n$,
\[
\|[s^3]p(s)\|
\le\frac{n(n^2-1)}6\max_{|s|\le1}\|p(s)\|.
\]
The factor is the absolute cubic coefficient of the Chebyshev
polynomial of degree $n$, as seen by expanding
$(-1)^{(n-1)/2}\sin(n\arcsin s)$ at zero.
\end{lemma}

\begin{lemma}[Chebyshev's Extremal Inequality \citep{borwein1995polynomials}]\label{lem:chebyshev-extension}
For a polynomial $p:\mathbb R\to V$ of degree at most $n$ and $\chi\ge0$,
\[
\max_{0\le s\le1+\chi}\|p(s)\|
\le\cosh\!\bigl(n\operatorname{arcosh}(1+2\chi)\bigr)
\max_{0\le s\le1}\|p(s)\|.
\]
\end{lemma}

\begin{lemma}\label{lem:midpoint-cubic}
\citep{guigui2022numerical} Fix $z\in\mathcal M$ and
$v,w\in T_z\mathcal M$. For $s$ near zero, let $m(s)$ be the
midpoint of the minimizing segment from $\exp_z(sv)$ to $\exp_z(sw)$.
With the curvature convention of this appendix,
\[
\log_z(m(s))
=\tfrac{s}{2}(v+w)+\tfrac{s^3}{12}\mathcal R_z(v,w)(w-v)+O(s^4)
\ \text{as }s\to0.
\]
\end{lemma}

\begin{lemma}[John's Theorem \citep{ball1997elementary}]\label{lem:john-ellipsoid}
Let $C\subseteq\mathbb R^d$ be compact and convex with nonempty
interior and $C=-C$. Its maximum-volume inscribed ellipsoid is $JB_2$ for a
symmetric positive definite matrix $J$ satisfying
\[
JB_2\subseteq C\subseteq\sqrt d\,JB_2.
\]
\end{lemma}

\begin{lemma}\label{lem:support-inclusion}
\citep{schneider2014convex} For nonempty compact convex sets $C,D$ in a finite-dimensional
real inner product space $V$, let
$h_C(\theta):=\max_{v\in C}\langle\theta,v\rangle$. Then
\[
C\subseteq D\ \Longleftrightarrow\
h_C(\theta)\le h_D(\theta)\ \text{for all }\theta\in V.
\]
In particular, for $v_1,\ldots,v_m\in V$ with $m\ge1$,
\[
0\in\operatorname{int}_V\operatorname{conv}\{v_1,\ldots,v_m\}
\ \Longleftrightarrow\
\max_{1\le i\le m}\langle\theta,v_i\rangle>0
\ \text{for all }0\ne\theta\in V.
\]
\end{lemma}

For a Riemannian covering $\varpi:\widetilde{\mathcal M}\to\mathcal M$,
a \emph{lift} of $p$ is any $\widetilde p$ with
$\varpi(\widetilde p)=p$. The covering map is a local isometry,
and a path lifts uniquely once its initial lift is fixed.
In particular, geodesics lift and project to geodesics of the
same length \citep{lee2018introduction}.

\begin{lemma}\label{lem:symmetric-model}
\citep{helgason1978differential} The Riemannian universal cover of a
complete connected locally symmetric manifold is a simply connected
symmetric space. It splits isometrically as a product of a Euclidean
space and irreducible symmetric spaces of compact or noncompact type.
The noncompact factors have nonpositive curvature and infinite
injectivity radius.

Near $z\in\mathcal M$, identify the manifold with a neighborhood
of a lift of $z$, also denoted by $z$. The metric and exponential
map are real analytic in the induced charts.
Let $\mathsf G$ be the isometry group of the cover, $I$ its identity,
$\mathfrak g=T_I\mathsf G$ its Lie algebra, and $r_p$ the geodesic
symmetry with $r_p(\exp_p(u))=\exp_p(-u)$.
\begin{enumerate}[label=\textup{(\roman*)},leftmargin=*]
\item The map $u\mapsto\left.\frac{d}{dt}
(r_{\exp_z(tu/2)}r_z)\right|_{t=0}$ identifies $T_z\mathcal M$
with a linear subspace of $\mathfrak g$. In this identification, $e^{tu}:=\exp_{\mathsf G}(tu)=r_{\exp_z(tu/2)}r_z,\
e^{tu}(z)=\exp_z(tu)$.

\item For the Lie bracket $[\cdot,\cdot]$ on $\mathfrak g$, $\mathcal R_z(b,c)a=-[[b,c],a]=[a,[b,c]],\
a,b,c\in T_z\mathcal M$.
\end{enumerate}
\end{lemma}

\begin{lemma}\label{lem:reflection-product}
\citep{bertram2000geometry} In the symmetric space of Lemma~\ref{lem:symmetric-model}, set $\mathcal C_z(p):=r_pr_z$.
For $p$ near $z$ and $u\in T_z\mathcal M$ small enough that
$\exp_z(u)$ and $e^u(p)$ lie in the same model neighborhood,
\[
\mathcal C_z(\exp_z(u))=e^{2u},\
\mathcal C_z(e^u(p))=e^u\mathcal C_z(p)e^u.
\]
\end{lemma}

\begin{lemma}[Baker--Campbell--Hausdorff Formula \citep{kirillov2008introduction}]\label{lem:bch}
Let $\mathfrak g$ be the Lie algebra of a finite-dimensional real Lie
group $\mathsf G$. $e^X=\exp_{\mathsf G}(X)$ and
$\log_{\mathsf G}$ is its local inverse at the identity.
For $X,Y\in\mathfrak g$ sufficiently close to zero, the series
$\log_{\mathsf G}(e^Xe^Y)=\sum_{m\ge1}P_m(X,Y)$ converges.
Each $P_m$ is a homogeneous Lie polynomial of degree $m$
with coefficients independent of $\mathsf G$.
\end{lemma}

\begin{lemma}\label{lem:bch-associative}
\citep{casas2009efficient} For noncommuting variables $X,Y$,
expanding the brackets in the Baker--Campbell--Hausdorff series
by $[X,Y]=XY-YX$ produces the same coefficient for each ordered
product as the formal series for $\log(e^Xe^Y)$, where
\[
e^X=\sum_{j\ge0}\frac{X^j}{j!},\
\log(I+X)=\sum_{j\ge1}\frac{(-1)^{j+1}}j X^j.
\]
\end{lemma}

\begin{lemma}[Dynkin--Specht--Wever Identity \citep{lakos2024dynkin}]\label{lem:dynkin-specht-wever}
Let $P$ be a homogeneous Lie polynomial of degree $m\ge1$.
Write $P=\sum_W c_W W$ after expanding $[X,Y]=XY-YX$,
where $W=a_m\cdots a_1$ is an ordered product of $m$ variables.
Define $D(a_1)=a_1$ and $D(a_j\cdots a_1)=[a_j,D(a_{j-1}\cdots a_1)]$
for $2\le j\le m$. Then $P=\frac1m\sum_W c_W D(W)$.
\end{lemma}

\begin{lemma}\label{lem:cotangent-scalar}
\citep{roy2026elementary} For $u\in\mathbb C\setminus\pi\mathbb Z$,
\[
\cot u=\frac1u+2u\sum_{m\ge1}\frac1{u^2-\pi^2m^2}.
\]
In particular, $\sum_{m\ge1}1/(\pi^2m^2)=1/6$.
\end{lemma}

For the next two lemmas, recall that $\psi:(-\infty,\pi^2)\to\mathbb R$
is defined by
\[
\psi(\xi):=
\begin{cases}
\sqrt{\xi}\cot\sqrt{\xi}, & 0<\xi<\pi^2,\\
1, & \xi=0,\\
\sqrt{-\xi}\coth\sqrt{-\xi}, & \xi<0.
\end{cases}
\]

\begin{lemma}\label{lem:cotangent-operator}
\citep{boito2022reciprocal} Let $V$ be a finite-dimensional real
inner product space, let $I$ be the identity on $V$, and let
$T:V\to V$ be self-adjoint with all eigenvalues in $(-\pi^2,\pi^2)$.
Define $\psi(T)$ by $\psi(T)v=\psi(\xi)v$ for every eigenvector
$v$ of $T$ with eigenvalue $\xi$. Then
\begin{equation}\label{app:cotangent-series}
\psi(T)=I-2\sum_{m=1}^{\infty}
\left[\left(I-\frac{T}{\pi^2m^2}\right)^{-1}-I\right].
\end{equation}
For any norm $\|\cdot\|_V$ on $V$, the series in
\eqref{app:cotangent-series} converges absolutely in the
induced operator norm
\[
\|S\|:=\sup_{\|v\|_V\le1}\|Sv\|_V,\ S:V\to V\ \text{linear}.
\]
\end{lemma}

\begin{lemma}\label{lem:cotangent-bound}
\citep{chen2004inequalities} For every $s\in[0,\pi^2)$,
\begin{equation}\label{app:cot-small}
0\le 1-\psi(s)\le\frac{s}{3(1-s/\pi^2)}.
\end{equation}
\end{lemma}

The M\"obius function $\mu:\mathbb Z_{>0}\to\{-1,0,1\}$ is defined by
\begin{equation}\label{app:mobius-function}
\mu(i):=
\begin{cases}
1, & \text{if } i=1,\\
0, & \text{if } p^2\mid i \text{ for some prime }p,\\
(-1)^j, & \text{if } i=p_1\cdots p_j \text{ for } j\ge1
\text{ distinct primes }p_1,\ldots,p_j.
\end{cases}
\end{equation}

\begin{lemma}[M\"obius Inversion \citep{loxton1980inversion}]
\label{lem:mobius-multiples}
Let $\mu$ be the M\"obius function defined in
\eqref{app:mobius-function}.
Let $(a_m)_{m\ge1}$ be a sequence in a finite-dimensional real
normed space $(V,\|\cdot\|)$ such that
$\|a_m\|\le C/m^2$ for some $C>0$ and all integers $m\ge1$.
For each integer $m\ge1$, set $b_m:=\sum_{j=1}^{\infty}a_{mj}$.
Then
\[
a_m=\sum_{i=1}^{\infty}\mu(i)b_{mi},\ m\ge1.
\]
Both series converge absolutely.
\end{lemma}

\begin{lemma}[Gram's Inequality \citep{balazard2012remarques}]
\label{lem:gram-inequality}
Let $\mu$ be the M\"obius function defined in
\eqref{app:mobius-function}.
For every integer $h\ge1$,
\[
\left|\sum_{i=1}^h\frac{\mu(i)}{i}\right|\le1.
\]
\end{lemma}

\begin{lemma}\label{lem:curvature-symmetries}
\citep{lee2018introduction} For $z\in\mathcal M$ and $a,b,c,u\in T_z\mathcal M$,
\[
\begin{aligned}
\mathcal R_z(a,b)c&=-\mathcal R_z(b,a)c,\\
\langle\mathcal R_z(a,b)c,u\rangle_z
&=-\langle\mathcal R_z(a,b)u,c\rangle_z
=\langle\mathcal R_z(c,u)a,b\rangle_z,\\
0&=\mathcal R_z(a,b)c+\mathcal R_z(b,c)a+\mathcal R_z(c,a)b.
\end{aligned}
\]
In particular, the operator $T_a:u\mapsto\mathcal R_z(u,a)a$ is self-adjoint.
\end{lemma}

\begin{lemma}\label{lem:surface-curvature}
\citep{lee2018introduction} If $\dim\mathcal M=2$ and $k_z$ is the Gaussian curvature at $z$,
then for all $a,b,c\in T_z\mathcal M$,
\[
\mathcal R_z(a,b)c=k_z(\langle b,c\rangle_z a-\langle a,c\rangle_z b).
\]
\end{lemma}

\begin{lemma}[Rauch Comparison Theorem \citep{cheeger2008comparison}]\label{lem:distance-comparison}
Let $\mathcal M$ be complete with sectional curvatures in $[-K,k]$,
where $K,k\ge0$. For $p\in\mathcal M$ and $v,w\in T_p\mathcal M$,
set $r=\|v\|_p$. If $r\sqrt k<\pi$, then we have
\[
\frac{\sin(r\sqrt k)}{r\sqrt k}\|w\|_p
\le\|(d\exp_p)_v w\|_{\exp_p(v)}
\le\frac{\sinh(r\sqrt K)}{r\sqrt K}\|w\|_p.
\]
Both ratios equal one at zero.
\end{lemma}

\begin{lemma}[First Variation Formula \citep{lee2018introduction}]\label{lem:first-variation}
Let $p,q\in\mathcal M$ be joined by a unique minimizing geodesic.
If $d_g(p,\cdot)^2$ is smooth near $q$, then $\operatorname{grad}_q\bigl(d_g(p,q)^2/2\bigr)=-\log_q(p)$.

\end{lemma}

\begin{lemma}[Hessian Comparison Theorem \citep{lee2018introduction}]\label{lem:hessian-comparison}
Let $\mathcal M$ be complete with sectional curvature bounded above by $k$, where $k\ge0$.
For $p\in\mathcal M$ and a unit-speed geodesic $c$, set
$D(s)=d_g(p,c(s))$. If $0<D(s)<\operatorname{inj}_{\mathcal M}(p)$
and $D(s)\sqrt k<\pi$, then
\[
D''(s)\ge\sqrt k\cot(\sqrt kD(s))\bigl(1-D'(s)^2\bigr),
\]
where the coefficient is $1/D(s)$ for $k=0$.
In particular, the Hessian of $d_g(p,\cdot)^2/2$ at $q$ is positive
definite if $d_g(p,q)<\operatorname{inj}_{\mathcal M}(p)$ and
$d_g(p,q)\sqrt k<\pi/2$.
\end{lemma}

\begin{lemma}\label{lem:compact-symmetric-radius}
\citep{klein2009funk} Let $\mathcal S$ be a simply connected
irreducible compact Riemannian symmetric space with maximum
sectional curvature $k>0$. Then
\[
\operatorname{inj}_{\mathcal S}(p)=\frac{\pi}{\sqrt k}
\ \text{for every }p\in\mathcal S,
\]
and the shortest nonconstant closed geodesics have length
$2\pi/\sqrt k$. By homogeneity, such a geodesic passes through
each point of $\mathcal S$.
\end{lemma}

In Lemmas~\ref{lem:cut-radius}--\ref{lem:injectivity-estimate},
$\mathcal M$ is a complete Riemannian manifold. A cut point of $p$
is the last point up to which a geodesic from $p$ minimizes distance.
The conjugate radius at $p$ is
\[
\operatorname{conj}(p):=\inf\{\|v\|_p:v\in T_p\mathcal M,\
(d\exp_p)_v\text{ is singular}\},\ \inf\varnothing=+\infty.
\]

\begin{lemma}\label{lem:cut-radius}
\citep{lee2018introduction} Suppose that the minimizing geodesic from
$p$ to $q$ in $\mathcal M$ is unique and $(d\exp_p)_{\log_p(q)}$
is invertible. Then $q$ is not a cut point of $p$, and the
minimizing logarithm is smooth near $(p,q)$.
Thus a cut point $q$ with $d_g(p,q)<\operatorname{conj}(p)$
admits at least two minimizing segments from $p$.
\end{lemma}

\begin{lemma}[Klingenberg's Lemma \citep{xu2016conjugate}]\label{lem:klingenberg}
If $\operatorname{inj}_{\mathcal M}(p)<\operatorname{conj}(p)$,
two distinct minimizing segments from $p$ to a nearest cut point $q$
form a geodesic loop of length $2\operatorname{inj}_{\mathcal M}(p)$
when the second segment is traversed in reverse. The loop is smooth at $q$.
\end{lemma}

\begin{lemma}\label{lem:injectivity-estimate}
\citep{xu2017local} For any $p,q\in\mathcal M$,
\[
\operatorname{inj}_{\mathcal M}(q)
\ge\min\{\operatorname{inj}_{\mathcal M}(p),\operatorname{conj}(q)\}
-d_g(p,q).
\]
\end{lemma}

\begin{lemma}\label{lem:exp-acceleration}
\citep{criscitiello2023accelerated} Let $\mathcal M$ be complete and locally symmetric with sectional
curvatures in $[-K,K]$. For $p\in\mathcal M$ and $v,w\in T_p\mathcal M$
with $\sqrt K\|v\|_p\le1/4$, set $c(t)=\exp_p(v+tw)$. Then
\[
\begin{aligned}
\tfrac23\|w\|_p&\le\|(d\exp_p)_v w\|_{c(0)}\le\tfrac43\|w\|_p,\ \|(\nabla_t\dot c)(0)\|_{c(0)}
\le\tfrac32 K\|v\|_p\|w\|_p^2.
\end{aligned}
\]
\end{lemma}

\begin{lemma}\label{lem:even-polynomial}
Let $P$ be an even polynomial of degree at most $D$ with
values in a finite-dimensional real normed space, where $D\ge2$
is an integer. If $P(0)=0$ and $\|P(t)-tP(1)\|\le M_0$
for $0\le t\le1$ and some $M_0\ge0$, then
\begin{equation}\label{app:even-gauge}
\|P(1)\|\le4DM_0,\
\|P(t)\|\le3D^2M_0t^2,\ 0\le t\le1.
\end{equation}
\end{lemma}

\begin{lemma}\label{lem:riemannian-curvature-bound}
\citep{criscitiello2023accelerated} If the sectional curvatures
of $\mathcal M$ lie in $[-K,K]$, then for every $z\in\mathcal M$
and $a,b,c\in T_z\mathcal M$,
\[
\|\mathcal R_z(a,b)c\|_z\le 2K\|a\|_z\|b\|_z\|c\|_z.
\]
\end{lemma}

\begin{lemma}\label{lem:magnus-bound}
\citep{lakos2017magnus}
Let $X,Y$ belong to a unital Banach algebra with a
submultiplicative norm. If $2\|X\|+\|Y\|<1$, then the Taylor
series of $\log(e^{sX}e^{sY}e^{sX})$ at $s=0$ converges
absolutely at $s=1$, and
\[
\left\|[s^m]\log(e^{sX}e^{sY}e^{sX})\right\|
\le\frac{(2\|X\|+\|Y\|)^m}{m},\ m\ge1.
\]
Here the logarithm is the branch with value zero at $s=0$.
The bound specializes the Magnus estimate to three successive
unit intervals with values $X,Y,X$. For a permutation of $m$
letters with $j$ descents (positions followed by a smaller entry),
the absolute coefficient is
$1/(m\binom{m-1}{j})\le1/m$. The ordered integral of the
product of the $m$ norms is $(2\|X\|+\|Y\|)^m/m!$, and there
are $m!$ permutations.
\end{lemma}

\begin{lemma}\label{lem:ellipsoid-cap}
\citep{bland1981ellipsoid} Let $d\ge2$ and $E=a+AB_2$, where
$a\in\mathbb R^d$ and $A\in\mathbb R^{d\times d}$ is invertible.
For $\|v\|_2=1$ and $-1/d\le\alpha<1$, set
\[
r_1=\frac{d(1-\alpha)}{d+1},\
r_2=d\sqrt{\frac{1-\alpha^2}{d^2-1}},\
H=\{q:v^\top A^{-1}(q-a)\le-\alpha\}.
\]
The minimum-volume ellipsoid $E'=a'+A'B_2$ containing $E\cap H$
has the representation
\[
a'=a-(1-r_1)Av,\
A'=A\bigl[r_1vv^\top+r_2(I_d-vv^\top)\bigr],\
\frac{\operatorname{vol}(E')}{\operatorname{vol}(E)}=r_1r_2^{d-1}.
\]
\end{lemma}

\begin{lemma}\label{lem:convex-ball-radius}
\citep{xu2017local} Let $\mathcal M$ be complete with sectional
curvatures bounded above by $K\ge0$. For $p\in\mathcal M$,
the open ball $B_g(p,s)$ is geodesically convex whenever
\[
0<s<\tfrac12\operatorname{inj}_{\mathcal M}(p),\
s\sqrt K<\pi/2.
\]
\end{lemma}

\begin{lemma}[Cartan--Hadamard Theorem \citep{lee2018introduction}]\label{lem:cartan-hadamard}
Let $\mathcal M$ be a complete, simply connected Riemannian
manifold with nonpositive sectional curvature. For every
$p\in\mathcal M$, the exponential map
$\exp_p:T_p\mathcal M\to\mathcal M$ is a diffeomorphism.
\end{lemma}

\section{Proofs in Section \ref{main:method}}\label{app:proofs_method}
We prove Lemmas~\ref{lem:length-cut-ellipsoid}--\ref{lem:outer-ellipsoid-initialization}
by induction over the iterations of Algorithm~\ref{main:algorithm}.
The proof is organized as follows.
\[
\begin{gathered}
\text{Verify that \eqref{b:state} holds at initialization $(0,0)$}\\
\Downarrow\\
\text{Assume that \eqref{b:state} holds at iteration $(k,j)$}\\
\Downarrow\\
\text{Prove Lemmas~\ref{lem:length-cut-ellipsoid}--\ref{lem:outer-ellipsoid-initialization}
under these induction hypotheses}\\
\Downarrow\\
\text{Verify that \eqref{b:state} holds at the next iteration.}
\end{gathered}
\]

We first verify the initial state of Algorithm~\ref{main:algorithm}.
Recall that at $(k,j)=(0,0)$, we set
\[
x_0=x_{\reff},\
\tau_0=f(x_0)+MR_0/4,\
a_{0,0}=0,\
A_{0,0}=2R_0I_d.
\]
Clearly, $x_0\in\overline B(x_{\reff},r)$,
$\det A_{0,0}=(2R_0)^d>0$, and
$\tau_0>f(x_0)\ge m_0$.

Since $f$ is $M$-Lipschitz continuous, for every
$y\in\overline B(x_0,R_0/4)$, we have
\[
f(y)\le f(x_0)+Md_g(x_0,y)
\le f(x_0)+MR_0/4=\tau_0.
\]
Since $R_0/4<R_0<r$, we obtain $\overline B(x_0,R_0/4)
\subseteq L_{x_0}(\tau_0)
\subseteq\overline B(x_0,R_0)$.

The first inclusion implies that
$x_0\in\operatorname{int}_{\mathcal M}\mathcal L_0$.
By Lemma~\ref{lem:ball-separation}\textup{(i)},
$\operatorname{inj}_{\mathcal M}(x_0)\ge4R_0$.
Thus $\log_{x_0}\overline B(x_0,R_0/4)=(R_0/4)B_2$.
Since $\beta_*=1/(8C_0)\le1/8$ and $A_{0,0}=2R_0I_d$, we have
\[
\beta_* A_{0,0}B_2\subseteq (R_0/4)B_2
\subseteq\log_{x_0}\mathcal L_0
\subseteq R_0B_2\subseteq E_{0,0}.
\]
The last two inclusions follow from $d_g(x_0,y)\le R_0$ for every
$y\in\mathcal L_0$ and the definition of $E_{0,0}$.
Since $E_{0,0}$ is convex, it also contains
$\operatorname{conv}(\log_{x_0}\mathcal L_0)$.

Having verified the initial state, we now assume that the
following conditions hold at the beginning of inner iteration
$j$ of outer iteration $k$.
\begin{equation}\label{b:state}
\begin{aligned}
&x_k\in\operatorname{int}_{\mathcal M}\mathcal L_k,\
 f(x_k)<\tau_k,\ a_{k,0}=0,\ \det A_{k,0}\ne0,\ \det A_{k,j}\ne0,\\
&\beta_*A_{k,0}B_2
 \subseteq\operatorname{conv}(\log_{x_k}\mathcal L_k)
 \subseteq A_{k,0}B_2,\\
&\operatorname{conv}(\log_{x_k}\mathcal L_k)
 \subseteq E_{k,j}=a_{k,j}+A_{k,j}B_2.
\end{aligned}
\end{equation}
Under these induction hypotheses, we prove
Lemmas~\ref{lem:length-cut-ellipsoid}--\ref{lem:outer-ellipsoid-initialization}
and then verify that each update of Algorithm~\ref{main:algorithm}
preserves the conditions in \eqref{b:state}.

To verify the hypotheses of Lemma~\ref{lem:log-convex-hull}, let
$U=B_g(x_k,3R_0/2)$. For every $p\in U$, we have
$d_g(x_{\reff},p)<r+2R_0$ by \eqref{b:state}.
Since $128R_0\le r$ and $R_0\sqrt K\le1/1024$ by
Theorem~\ref{main:query-complexity}, Lemma~\ref{lem:ball-separation}(i)
implies $\operatorname{inj}_{\mathcal M}(p)\ge4R_0$.
Thus $U$ is a normal neighborhood of $x_k$. It is geodesically
convex by Lemma~\ref{lem:convex-ball-radius}, since
$3R_0/2<\operatorname{inj}_{\mathcal M}(x_k)/2$ and
$(3R_0/2)\sqrt K<\pi/2$.

For $z\in U$ and $w\in D(x_k)\subset U$, the triangle inequality implies
\[
d_g(z,w)<5R_0/2<\operatorname{inj}_{\mathcal M}(w),\
d_g(z,w)\sqrt K<\pi/2.
\]
Hence $d_g(\cdot,w)^2/2$ is smooth on $U$ and has positive
definite Hessian there by Lemma~\ref{lem:hessian-comparison}.
It is therefore strictly geodesically convex on $U$.
Taking $w=x_k$, we see that $\overline B(x_k,R_0)$ is a
geodesically convex sublevel set in $U$. Its intersection with
the feasible ball is $D(x_k)$, so $D(x_k)$ is geodesically convex.
Since the manifold is complete, $D(x_k)$ is compact as a closed
bounded set. By geodesic convexity and continuity of $f$,
$\mathcal L_k$ is a compact geodesically convex subset of $D(x_k)$.
It has diameter at most $2R_0$ by the triangle inequality and
contains $x_k$ in its interior by \eqref{b:state}.

\begin{proof}[Proof of Lemma~\ref{lem:length-cut-ellipsoid}]
We need to prove $E_{k,j}\cap H_{k,j}\subseteq E_{k,j+1}$ and
$\operatorname{vol}(E_{k,j+1})\le e^{-1/(10d)}\operatorname{vol}(E_{k,j})$.
To use the enclosure and volume formula in Lemma~\ref{lem:ellipsoid-cap},
we first write the cut as $v_{k,j}^\top w\le-\alpha_{k,j}$ in
the coordinates $w=A_{k,j}^{-1}(q-a_{k,j})$.

Since $H_{k,j}
=
\left\{
q\in\mathbb R^d:
(u_{k,j,i}^{s})^\top(q-u_{k,j,i}^{s})\le0
\right\}
$ and $A_{k,j}$ is invertible, for any $q\in \RR^d$, we write $q=a_{k,j}+A_{k,j}w$ for some $w$. When $q\in H_{k,j}$, plugging this back to $H_{k,j}$, we get
\[
(u_{k,j,i}^{s})^\top
(a_{k,j}+A_{k,j}w-u_{k,j,i}^{s})
\le0 \Rightarrow 
(u_{k,j,i}^{s})^\top A_{k,j}w
\le
(u_{k,j,i}^{s})^\top
(u_{k,j,i}^{s}-a_{k,j}).
\]
Since $u^s_{k,j,i}$ fails the length check, we have $
\|u_{k,j,i}^{s}\|_2>2R_0>0$ and thus $
\|A_{k,j}^{\top}u_{k,j,i}^{s}\|_2>0$. Therefore, we get
\[
\frac{(A_{k,j}^{\top}u_{k,j,i}^{s})^\top}
{\|A_{k,j}^{\top}u_{k,j,i}^{s}\|_2}w
\le
\frac{(u_{k,j,i}^{s})^\top(u_{k,j,i}^{s}-a_{k,j})}
{\|A_{k,j}^{\top}u_{k,j,i}^{s}\|_2}.
\]
Since we denote $
v_{k,j}
=
\frac{A_{k,j}^{\top}u_{k,j,i}^{s}}
{\|A_{k,j}^{\top}u_{k,j,i}^{s}\|_2}$, $
\alpha_{k,j}
=
-\frac{(u_{k,j,i}^{s})^\top(u_{k,j,i}^{s}-a_{k,j})}
{\|A_{k,j}^{\top}u_{k,j,i}^{s}\|_2}$, this inequality is just $
v_{k,j}^\top w\le-\alpha_{k,j}$. Hence, we have that $H_{k,j}
=
\left\{
q:
v_{k,j}^\top A_{k,j}^{-1}(q-a_{k,j})
\le-\alpha_{k,j}
\right\}$. Moreover, since $u_{k,j,i}^{s}-a_{k,j}
=\pm\frac{A_{k,j}e_i}{8d}$, by Cauchy--Schwarz inequality, we have $
|\alpha_{k,j}|
=
\frac{|(u_{k,j,i}^{s})^\top A_{k,j}e_i|}
{8d\|A_{k,j}^{\top}u_{k,j,i}^{s}\|_2}=\frac{|v_{k,j}^\top e_i|}{8d}\le\frac1{8d}.$

Therefore, we can apply Lemma~\ref{lem:ellipsoid-cap} with
\[
E=E_{k,j},\ a=a_{k,j},\ A=A_{k,j},\
H=H_{k,j},\ v=v_{k,j},\ \alpha=\alpha_{k,j}.
\]
Let $E'=a'+A'B_2$ be the minimum-volume ellipsoid containing
$E_{k,j}\cap H_{k,j}$ specified in Lemma~\ref{lem:ellipsoid-cap}.
We now verify that $a'=a_{k,j+1}$ and $A'=A_{k,j+1}$.

Recall that $r_1=\frac{d(1-\alpha_{k,j})}{d+1},\
r_2=d\sqrt{\frac{1-\alpha_{k,j}^2}{d^2-1}}$. By the definitions of $r_1$ and $r_2$, we have
\[
1-r_1=\frac{1+d\alpha_{k,j}}{d+1},\
\frac{r_1}{r_2}
=\sqrt{\frac{(d-1)(1-\alpha_{k,j})}
{(d+1)(1+\alpha_{k,j})}}.
\]
Substituting these identities into the center and shape
matrix updates in Section~\ref{main:method}, we obtain
\[
\begin{aligned}
a_{k,j+1}
&=a_{k,j}-(1-r_1)A_{k,j}v_{k,j}=a',\\
A_{k,j+1}
&=r_2A_{k,j}
\left[I_d-\left(1-\frac{r_1}{r_2}\right)
v_{k,j}v_{k,j}^{\top}\right]=A_{k,j}\left[
r_1v_{k,j}v_{k,j}^{\top}
+r_2(I_d-v_{k,j}v_{k,j}^{\top})
\right]=A',
\end{aligned}
\]
where the last equality in each expression follows from
the definitions of $a'$ and $A'$ in
Lemma~\ref{lem:ellipsoid-cap}.
Thus $E_{k,j+1}=E'$, and Lemma~\ref{lem:ellipsoid-cap} implies
\begin{equation}\label{b:cut-enclosure}
E_{k,j}\cap H_{k,j}\subseteq E_{k,j+1},\
\frac{\operatorname{vol}(E_{k,j+1})}
{\operatorname{vol}(E_{k,j})}
=r_1r_2^{d-1}.
\end{equation}
Since $|\alpha_{k,j}|\le 1/(8d)$, we have
$r_1-1=-(1+d\alpha_{k,j})/(d+1)\le-7/(8(d+1))$ and
$r_2^2-1=(1-d^2\alpha_{k,j}^2)/(d^2-1)\le1/(d^2-1)$.
Using $\log x\le x-1$ for $x=r_1$ and $x=r_2^2$, we obtain
\[
\begin{aligned}
\log(r_1r_2^{d-1})
&\le r_1-1+\frac{d-1}{2}(r_2^2-1)\le-\frac{7}{8(d+1)}+\frac{d-1}{2(d^2-1)}
=-\frac{3}{8(d+1)}\le-\frac1{10d}.
\end{aligned}
\]
Exponentiating and using \eqref{b:cut-enclosure}, we obtain
$\operatorname{vol}(E_{k,j+1})\le e^{-1/(10d)}\operatorname{vol}(E_{k,j})$.
\end{proof}
\begin{proof}[Proof of Lemma~\ref{lem:failed-test-cut-validity}]
We want to show that $
\{\log_{x_k}(y):y\in \mathcal L_k\}
\subseteq H_{k,j}$. Hence, we prove that for any $
q\in\log_{x_k}\mathcal L_k$, we have $
\widetilde n_{k,j}^{\top}(q-u_{k,j,i}^{c})
\le
\frac{\|A_{k,j}^{\top}\widetilde n_{k,j}\|_2}{8d}$.

Before normalizing $\nu_{k,j}$ in \eqref{main:cut-normal},
we verify that the bisection terminates and that the resulting
vector $\nu_{k,j}$ is nonzero.

Let $\cL=\mathcal L_k$ and
$\Gamma(\rho)=\exp_{x_k}(\rho u_{k,j,i}^c)$ for $0\le\rho\le\lambda$.
By \eqref{b:state}, $\Gamma(0)=x_k\in\operatorname{int}\cL$.
Since $\Gamma$ is continuous, $\Gamma(\rho)$ passes the membership
test for all sufficiently small $\rho>0$.

While $\rho_-=0$, the algorithm performs the membership test at
$\Gamma(\rho_+/2)$. Each failure halves $\rho_+$, so after finitely
many steps $\Gamma(\rho_+/2)$ passes the membership test and
$\rho_-$ becomes positive.
Thereafter, $\rho_-$ never decreases and each step halves
$\rho_+-\rho_-$. The bisection therefore terminates with
\[
p:=\Gamma(\rho_-)\in\mathcal L,\ y_{k,j}^{\mathrm{fail}}
=\Gamma(\rho_+)\notin\mathcal L,\ 0<\rho_-<\rho_+\le\lambda,
\ \frac{\rho_+}{\rho_-}\le1+\chi.
\]
Since $u_{k,j,i}^c$ passes the length check and $\rho_-\le\lambda$,
we have $\|\rho_-u_{k,j,i}^c\|_2\le2\lambda R_0<2R_0$.
By \eqref{b:state}, $x_k\in \mathcal L_k
\subseteq\overline B(x_{\reff},r)$.
Thus, Lemma~\ref{lem:ball-separation}(i) ensures that the
injectivity radius at $x_k$ is at least $4R_0$. Hence,
\[
\log_{x_k}(p)=\log_{x_k}\left(
\exp_{x_k}(\rho_-u_{k,j,i}^{c})
\right)=\rho_-u_{k,j,i}^{c}.
\]
Substituting this identity into the expression for the point
that fails the membership test at $\rho_+$, we obtain
\[
y_{k,j}^{\mathrm{fail}}=\exp_{x_k}(\rho_+u_{k,j,i}^{c})
=\exp_{x_k}\left(\frac{\rho_+}{\rho_-}\log_{x_k}(p)\right).
\]
Since $\rho_+/\rho_-\le1+\chi$, this is the representation
required by Lemma~\ref{lem:extended-ray-taylor}.

Fix any $z\in\mathcal L$. We show that either failure of the
membership test at $y_{k,j}^{\mathrm{fail}}$ implies
\[
\langle\nu_{k,j},\log_{y_{k,j}^{\mathrm{fail}}}(z)
\rangle_{y_{k,j}^{\mathrm{fail}}}<0.
\]
Since $\rho_+\le\lambda<1/2$ and the length check passed,
\[
d_g(x_k,y_{k,j}^{\mathrm{fail}})
\le\rho_+\|u_{k,j,i}^c\|_2\le2\lambda R_0<R_0.
\]
If $d_g(x_{\reff},y_{k,j}^{\mathrm{fail}})>r$, then
$\nu_{k,j}=-\log_{y_{k,j}^{\mathrm{fail}}}(x_{\reff})/
d_g(y_{k,j}^{\mathrm{fail}},x_{\reff})$.
Since $z\in D(x_k)$, the second inequality in
Lemma~\ref{lem:ball-separation}\textup{(ii)} with $x=x_k$ and
$y=y_{k,j}^{\mathrm{fail}}$ proves the strict separation.

If the distance check passes but the objective value check fails,
then $f(y_{k,j}^{\mathrm{fail}})>\tau_k$ and
$\nu_{k,j}\in\partial f(y_{k,j}^{\mathrm{fail}})$.
Since $f(z)\le\tau_k$, the subgradient inequality yields
\[
\begin{aligned}
\langle
\nu_{k,j},\log_{y_{k,j}^{\mathrm{fail}}}(z)\rangle_{y_{k,j}^{\mathrm{fail}}}
\le f(z)-f(y_{k,j}^{\mathrm{fail}})
\le\tau_k-f(y_{k,j}^{\mathrm{fail}})<0.
\end{aligned}
\]

Taking $z=x_k\in\mathcal L$ by \eqref{b:state}, we obtain
\[
\langle\nu_{k,j},\log_{y_{k,j}^{\mathrm{fail}}}(x_k)
\rangle_{y_{k,j}^{\mathrm{fail}}}<0.
\]
Thus $\nu_{k,j}\ne0$. We now identify the derivative
approximated by the finite difference $\widetilde n_{k,j}$.

Recall from \eqref{main:cut-normal} that
\[
\widetilde n_{k,j}
=
\frac{
\log_{x_k}\left(
\exp_{y_{k,j}^{\mathrm{fail}}}\!\left(
\delta_{k,j}
\frac{\nu_{k,j}}{\|\nu_{k,j}\|_{y_{k,j}^{\mathrm{fail}}}}
\right)\right)
-\rho_+u_{k,j,i}^{c}
}{\delta_{k,j}}.
\]
We define $\xi:=
\frac{\nu_{k,j}}{\|\nu_{k,j}\|_{y_{k,j}^{\mathrm{fail}}}},
\ Y(s):=\exp_{y_{k,j}^{\mathrm{fail}}}(s\xi),
\ X(s):=\log_{x_k}(Y(s))$.

We first verify that $X$ is smooth on a neighborhood of
$[0,\delta_{k,j}]$.
Since $A_{k,j}$ is invertible by \eqref{b:state},
\[
1=\|A_{k,j}A_{k,j}^{-1}\|_2
\le\|A_{k,j}\|_F\|A_{k,j}^{-1}\|_F,
\ 0<\delta_{k,j}
=\frac{R_0}{1024d\|A_{k,j}\|_F\|A_{k,j}^{-1}\|_F}
\le\frac{R_0}{1024d}.
\]
The geodesic $Y$ has unit speed since
$\|\xi\|_{y_{k,j}^{\mathrm{fail}}}=1$.
For $0\le s\le\delta_{k,j}$, the triangle inequality and the
length check imply
\[
\begin{aligned}
d_g(x_k,Y(s))\le d_g(x_k,y_{k,j}^{\mathrm{fail}})
   +d_g(y_{k,j}^{\mathrm{fail}},Y(s))\le\rho_+\|u_{k,j,i}^{c}\|_2+s
\le 2\lambda R_0+\delta_{k,j}<R_0/2,
\end{aligned}
\]
where we used $\rho_+\le\lambda\le1/8$ and $d\ge2$.
Since $\operatorname{inj}_{\mathcal M}(x_k)\ge4R_0$,
$X=\log_{x_k}\circ Y$ is smooth on a neighborhood of this
interval. Moreover, $\rho_+\|u_{k,j,i}^{c}\|_2\le2\lambda R_0
<\operatorname{inj}_{\mathcal M}(x_k)$, so
\[
\begin{aligned}
X(0)=\log_{x_k}(y_{k,j}^{\mathrm{fail}})=\log_{x_k}\left(
\exp_{x_k}(\rho_+u_{k,j,i}^{c})
\right)
=\rho_+u_{k,j,i}^{c}.
\end{aligned}
\]
Hence, we have $\widetilde n_{k,j}
=\frac{X(\delta_{k,j})-X(0)}{\delta_{k,j}}$. We define $n:=X'(0)
=\lim_{s\to0}\frac{X(s)-X(0)}{s}$ and decompose
\[
\begin{aligned}
\widetilde n_{k,j}^{\top}(q-u_{k,j,i}^{c})
&=
\underbrace{n^\top(q-u_{k,j,i}^{c})}_{\text{term I}}
+
\underbrace{(\widetilde n_{k,j}-n)^\top
(q-u_{k,j,i}^{c})}_{\text{term II}}.
\end{aligned}
\]

\paragraph{Bounding term I.} For term I, we will apply Lemma \ref{lem:extended-ray-taylor} to prove $n^\top(q-u_{k,j,i}^{c})
\le\frac{\|A_{k,j}^\top n\|_2}{10d}$.

Wherever the minimizing logarithm is smooth, define
\[
F(z):=\langle\xi,\log_{y_{k,j}^{\mathrm{fail}}}(z)
\rangle_{y_{k,j}^{\mathrm{fail}}}.
\]
For every $z\in\mathcal L$, dividing the strict separation
inequality by $\|\nu_{k,j}\|_{y_{k,j}^{\mathrm{fail}}}>0$
shows that $F(z)<0$.

We next prove two equalities: $X'(0)=\text{grad}F(x_k)$ and $F(x_k)=-\rho_+X'(0)^Tu^c_{k,j,i}$.

For the first formula, by Lemma \ref{lem:first-variation}, we know that $\operatorname{grad}_z\frac12d_g(z,y)^2
=-\log_z(y)$.

Thus, we have $X(s)=-\left.
\operatorname{grad}_z
\frac12d_g(z,Y(s))^2
\right|_{z=x_k}$. On the other hand, we compute $\frac{\partial}{\partial s}\frac{1}{2}d_g(z,Y(s))^2|_{s=0}$ and get
\[
\begin{aligned}
\left.
\frac{\partial}{\partial s}
\frac12d_g(z,Y(s))^2
\right|_{s=0}=
-\left\langle
\log_{Y(0)}(z),\dot Y(0)
\right\rangle_{Y(0)}=
-\left\langle
\log_{y_{k,j}^{\mathrm{fail}}}(z),\xi
\right\rangle_{y_{k,j}^{\mathrm{fail}}}=-F(z),
\end{aligned}
\]
where we use $Y(0)=y_{k,j}^{\mathrm{fail}},\ \dot Y(0)=\xi$. Since
$d_g(x_k,Y(0))<R_0/2<\operatorname{inj}_{\mathcal M}(x_k)$,
the minimizing geodesic from $x_k$ to $Y(0)$ is unique and
$(d\exp_{x_k})_{X(0)}$ is invertible.
By Lemma~\ref{lem:cut-radius}, $(z,s)\mapsto\log_z(Y(s))$
is smooth near $(x_k,0)$, so
$d_g(z,Y(s))^2=\|\log_z(Y(s))\|_z^2$ is jointly smooth there.
Since the metric at $z$ is independent of $s$, we can interchange
$\partial_s$ and $\operatorname{grad}_z$ to obtain
\[
\begin{aligned}
X'(0)=
-\left.
\operatorname{grad}_z
\left(
\left.
\frac{\partial}{\partial s}
\frac12d_g(z,Y(s))^2
\right|_{s=0}
\right)
\right|_{z=x_k}=-\operatorname{grad}(-F)(x_k)=\operatorname{grad}F(x_k).
\end{aligned}
\]
For the second equality, notice that we have proved $-F(z)=\left.
\frac{\partial}{\partial s}
\frac12d_g(z,Y(s))^2
\right|_{s=0}$. Taking $z=x_k$, we get $d_g(x_k,Y(s))^2=\|\log_{x_k}(Y(s))\|_2^2=\|X(s)\|_2^2$, and therefore, we get
\begin{align}\label{eq:1}
-F(x_k)=
\left.
\frac{\mathrm d}{\mathrm ds}
\frac12\|X(s)\|_2^2
\right|_{s=0}=X'(0)^\top X(0)=\rho_+n^\top u_{k,j,i}^{c}.
\end{align}
In Lemma~\ref{lem:extended-ray-taylor}, take
$\cL=\mathcal L_k$, $b=x_k$, $p=\Gamma(\rho_-)$,
$s=\rho_+/\rho_-$, $y=y_{k,j}^{\mathrm{fail}}$,
$\xi=\nu_{k,j}/\|\nu_{k,j}\|_{y_{k,j}^{\mathrm{fail}}}$ and $t=\rho_+$.

Recall that we have proved $
1\le\frac{\rho_+}{\rho_-}\le1+\chi
$, $
d_g(x_k,p)
=\rho_-\|u_{k,j,i}^{c}\|_2
\le2\lambda R_0$. Then, by Lemma \ref{lem:extended-ray-taylor}, we obtain
\[
\begin{aligned}
F(\exp_{x_k}(\rho_+q))
\ge
F(x_k)+\rho_+n^\top q-\frac{\rho_+}{20d}h_{x_k}(n).
\end{aligned}
\]
On the other hand, because $
q\in\log_{x_k}\mathcal L$, we may write $q=\log_{x_k}(z)$. Because $x_k,z\in\cL$, $\rho_+\le\lambda<1$, we have $\exp_{x_k}(\rho_+q)\in\mathcal L$. Therefore, we have
\[
\begin{aligned}
0>F(\exp_{x_k}(\rho_+q))\ge F(x_k)+\rho_+n^\top q
-\frac{\rho_+}{20d}h_{x_k}(n)=\rho_+n^\top(q-u_{k,j,i}^{c})
-\frac{\rho_+}{20d}h_{x_k}(n),
\end{aligned}
\]
where the last inequality uses \eqref{eq:1}. Thus, $n^\top(q-u_{k,j,i}^{c})
\le\frac{h_{x_k}(n)}{20d}$.

By the induction hypothesis at the beginning of this section, we have $\log_{x_k}\mathcal L
\subseteq a_{k,j}+A_{k,j}B_2$. Therefore, for any $z\in\cL$, there are $w_1$, $w_2$ such that $$\log_{x_k}(z)=a_{k,j}+A_{k,j}w_1,\ 0=\log_{x_k}(x_k)
=a_{k,j}+A_{k,j}w_2.$$ Taking the difference of these, we have \[
\begin{aligned}
|n^\top\log_{x_k}(z)|=|(A_{k,j}^\top n)^\top(w_1-w_2)|\le\|A_{k,j}^\top n\|_2\|w_1-w_2\|_2\le2\|A_{k,j}^\top n\|_2.
\end{aligned}
\]
Taking the supremum over $z$ implies $h_{x_k}(n)\le 2\|A_{k,j}^\top n\|_2$. Plugging this back, we bound term I.

\paragraph{Bounding term II.} We apply Lemma \ref{lem:exp-acceleration} to bound term II.

Recall that $\widetilde n_{k,j}
=\frac{X(\delta_{k,j})-X(0)}{\delta_{k,j}},
\ n=X'(0)$. By Taylor expansion, we have \[
X(\delta_{k,j})
=
X(0)+\delta_{k,j}X'(0)
+
\int_0^{\delta_{k,j}}
(\delta_{k,j}-s)X''(s)\,\mathrm ds.
\]
Thus, $\|\widetilde n_{k,j}-n\|_2\le
\frac1{\delta_{k,j}}
\int_0^{\delta_{k,j}}
(\delta_{k,j}-s)\|X''(s)\|_2\,\mathrm ds$. Thus, we only need to bound $\|X''(s)\|_2$.

For $0\le s\le\delta_{k,j}$, we have already shown that
$\|X(s)\|_2=d_g(x_k,Y(s))<R_0/2$.
Since $R_0\sqrt K\le1/1024$, it follows that
\[
\sqrt K\|X(s)\|_2\le\frac{R_0\sqrt K}{2}
\le\frac1{2048}<\frac14.
\]

We apply Lemma \ref{lem:exp-acceleration} with $p=x_k, v=X(s), w=X'(s)$. Recall that $Y(s)=\exp_{x_k}(X(s))$ and $\dot Y(s)=(d\exp_{x_k})_{X(s)}X'(s)$, $\|\dot Y(s)\|_{Y(s)}=1$. By the chain rule, we have $\frac23\|X'(s)\|_2
\le1
\le\frac43\|X'(s)\|_2$ and $
\|n\|_2=\|X'(0)\|_2\ge\frac34$.

Now, we control $\|X''(s)\|_2$. Fixing $s$, we consider two curves $$Y(s+t)
=\exp_{x_k}(X(s+t)),\ Y_s(t)
=\exp_{x_k}(X(s)+tX'(s)).$$ In normal coordinates centered at \(x_k\), the two curves are represented by \(X(s+t)\) and \(X(s)+tX'(s)\), respectively. At $t=0$, their coordinates, first and second derivatives with respect to $t$
are
\[
\begin{array}{c|ccc}
\hline
\text{Curve}
& \text{Coordinates}
& \text{First derivative}
& \text{Second derivative}\\
\hline
Y(s+t) & X(s) & X'(s) & X''(s)\\
Y_s(t) & X(s) & X'(s) & 0\\
\hline
\end{array}
\]

Recall that for a smooth curve $c(t)$ with coordinate
representation $x(t)=(x^1(t),\ldots,x^d(t))$, the $i$th
coordinate of its covariant acceleration is
\[
\bigl((\nabla_t\dot c)(t)\bigr)^i
=
\ddot x^i(t)
+\sum_{p,l=1}^d
\Gamma^i_{pl}(x(t))\dot x^p(t)\dot x^l(t),
\ i\in[d],
\]
where $\Gamma^i_{pl}$ are the Christoffel symbols of the
Levi--Civita connection in these coordinates.

Since $Y(s+t)$ and $Y_s(t)$ have the same coordinates
and first derivatives at $t=0$, the terms involving the
Christoffel symbols coincide. Thus, for every $i\in[d]$,
\[
\begin{aligned}
((\nabla_s\dot Y)(s))^i
&=(X^i)''(s)
+\sum_{p,l=1}^d
\Gamma^i_{pl}(X(s))(X^p)'(s)(X^l)'(s),\\
((\nabla_t\dot Y_s)(0))^i
&=\sum_{p,l=1}^d
\Gamma^i_{pl}(X(s))(X^p)'(s)(X^l)'(s).
\end{aligned}
\]
Subtracting the second equality from the first, we obtain
\[
\bigl((\nabla_s\dot Y)(s)\bigr)^i
-\bigl((\nabla_t\dot Y_s)(0)\bigr)^i
=(X^i)''(s).
\]
Since $\exp_{x_k}$ is the inverse of the normal
coordinate map, its differential at $X(s)$ maps the
coordinate vector $X''(s)$ to the corresponding tangent
vector at $Y(s)$. Hence
\[
(\nabla_s\dot Y)(s)-(\nabla_t\dot Y_s)(0)
=(d\exp_{x_k})_{X(s)}X''(s).
\]
Finally, since $Y(s)=\exp_{y_{k,j}^{\mathrm{fail}}}(s\xi)$
is a geodesic, we have $(\nabla_s\dot Y)(s)=0$. Therefore,
\[
(d\exp_{x_k})_{X(s)}X''(s)
=-(\nabla_t\dot Y_s)(0).
\]
Now, we apply Lemma \ref{lem:exp-acceleration}. First, we set $w=X''(s)$ and get $
\frac23\|X''(s)\|_2
\le
\|(d\exp_{x_k})_{X(s)}X''(s)\|_{Y(s)}$. Secondly, we take $w=X'(s)$ and get $
\|(\nabla_t\dot Y_s)(0)\|_{Y(s)}
\le\frac32K\|X(s)\|_2\|X'(s)\|_2^2$.

Combining these two inequalities, we obtain
\[
\begin{aligned}
\frac23\|X''(s)\|_2
\le\frac32K\|X(s)\|_2\|X'(s)\|_2^2\le\frac32K\frac{R_0}{2}
\left(\frac32\right)^2=\frac{27}{16}KR_0.
\end{aligned}
\]
Plugging this back, we get $
\|\widetilde n_{k,j}-n\|_2\le
\frac{3KR_0}{\delta_{k,j}}
\int_0^{\delta_{k,j}}(\delta_{k,j}-s)\,\mathrm ds=\frac32KR_0\delta_{k,j}$. Finally, by direct algebra and recalling $\delta_{k,j}
=
\frac{R_0}
{1024d\|A_{k,j}\|_F\|A_{k,j}^{-1}\|_F}$, we get
\[
\begin{aligned}\frac{
\|A_{k,j}^\top(\widetilde n_{k,j}-n)\|_2}
{\|A_{k,j}^\top n\|_2}\le
\frac{\|A_{k,j}\|_F\|A_{k,j}^{-1}\|_F}
{\|n\|_2}
\|\widetilde n_{k,j}-n\|_2\le
\frac{\|A_{k,j}\|_F\|A_{k,j}^{-1}\|_F}
{3/4}
\frac32KR_0\delta_{k,j}\le \frac{2KR_0^2}{1024d}\le \frac{1}{1024d}.
\end{aligned}
\]
The last inequality uses \(R_0\sqrt K\le1/1024\).

To bound term II, recall from \eqref{b:state} that
$q\in\log_{x_k}\mathcal L\subseteq a_{k,j}+A_{k,j}B_2$.
Write $q=a_{k,j}+A_{k,j}w$ with $w\in B_2$. By the definition
of the trial vector,
\[
q-u_{k,j,i}^{c}
=A_{k,j}\left(w\mp\frac{e_i}{8d}\right),
\ \left\|w\mp\frac{e_i}{8d}\right\|_2
\le1+\frac1{8d}\le2.
\]
By the Cauchy-Schwarz inequality and the relative error bound,
\[
\begin{aligned}
\left|(\widetilde n_{k,j}-n)^\top(q-u_{k,j,i}^{c})\right|
&\le 2\|A_{k,j}^\top(\widetilde n_{k,j}-n)\|_2\le\frac{2}{1024d}\|A_{k,j}^\top n\|_2.
\end{aligned}
\]
Substituting the bounds on terms I and II into the decomposition
of $\widetilde n_{k,j}^\top(q-u_{k,j,i}^{c})$, we obtain
\[
\widetilde n_{k,j}^\top(q-u_{k,j,i}^{c})
\le\left(\frac1{10d}+\frac2{1024d}\right)
\|A_{k,j}^\top n\|_2.
\]

To express this bound in terms of
$\|A_{k,j}^\top\widetilde n_{k,j}\|_2$
as required in \eqref{main:failed-test-cut}, we bound this norm
from below. By the reverse triangle inequality and the relative
error bound,
\[
\begin{aligned}
\|A_{k,j}^\top\widetilde n_{k,j}\|_2\ge\|A_{k,j}^\top n\|_2
-\|A_{k,j}^\top(\widetilde n_{k,j}-n)\|_2\ge\left(1-\frac1{1024d}\right)\|A_{k,j}^\top n\|_2.
\end{aligned}
\]
Since $d\ge2$, we have $8d\left(\frac1{10d}+\frac2{1024d}\right)
=\frac45+\frac1{64}<\frac78\le1-\frac1{1024d}$. Consequently,
\[
\widetilde n_{k,j}^\top(q-u_{k,j,i}^{c})
\le\frac{1-1/(1024d)}{8d}\|A_{k,j}^\top n\|_2
\le\frac{\|A_{k,j}^\top\widetilde n_{k,j}\|_2}{8d}.
\]
Thus $q\in H_{k,j}$ by \eqref{main:failed-test-cut}.
Since $q\in\log_{x_k}\mathcal L_k$ was arbitrary,
we conclude that
$\log_{x_k}\mathcal L_k\subseteq H_{k,j}$.
\end{proof}
\begin{proof}[Proof of Lemma~\ref{lem:failed-test-ellipsoid}]
For the halfspace $H_{k,j}$ in \eqref{main:failed-test-cut}, we need to prove
\[
E_{k,j}\cap H_{k,j}\subseteq E_{k,j+1},\
\operatorname{vol}(E_{k,j+1})\le e^{-1/(10d)}\operatorname{vol}(E_{k,j}).
\]
To use Lemma~\ref{lem:ellipsoid-cap}, we need to write the cut as
$v_{k,j}^\top w\le-\alpha_{k,j}$ for $q=a_{k,j}+A_{k,j}w$
and verify that $\|v_{k,j}\|_2=1$ and $-1/(4d)\le\alpha_{k,j}\le0$.
For $v_{k,j}$ and $\alpha_{k,j}$ to be well defined, we need
$\|A_{k,j}^\top\widetilde n_{k,j}\|_2>0$.
Recall that $\|n\|_2\ge3/4$ for $n=X'(0)$ in the proof of
Lemma~\ref{lem:failed-test-cut-validity}. By the relative error
bound for term II and the reverse triangle inequality, we have
\[
\|A_{k,j}^\top\widetilde n_{k,j}\|_2
\ge\left(1-\frac1{1024d}\right)\|A_{k,j}^\top n\|_2>0.
\]

For $q=a_{k,j}+A_{k,j}w$, we divide the inequality in
\eqref{main:failed-test-cut} by
$\|A_{k,j}^\top\widetilde n_{k,j}\|_2$
and use $u_{k,j,i}^c-a_{k,j}=\pm A_{k,j}e_i/(8d)$ to obtain: $$q\in H_{k,j}
\ \Longleftrightarrow\
v_{k,j}^\top w\le
\frac{\widetilde n_{k,j}^\top(u_{k,j,i}^c-a_{k,j})}
{\|A_{k,j}^\top\widetilde n_{k,j}\|_2}+\frac1{8d}
=\frac{1\pm v_{k,j}^\top e_i}{8d}=-\alpha_{k,j}.$$
Since $\|v_{k,j}\|_2=\|e_i\|_2=1$, we have
$-1/(4d)\le\alpha_{k,j}\le0$.

Both cuts use the same center and shape updates for given
$v_{k,j}$ and $\alpha_{k,j}$. Thus Lemma~\ref{lem:ellipsoid-cap}
with $E=E_{k,j}$, $a=a_{k,j}$, $A=A_{k,j}$, $H=H_{k,j}$,
$v=v_{k,j}$ and $\alpha=\alpha_{k,j}$ identifies $E'$ with
$E_{k,j+1}$ as in \eqref{b:cut-enclosure}. In particular,
$E_{k,j}\cap H_{k,j}\subseteq E_{k,j+1}$.

For the half-axis lengths $r_1,r_2$ in Lemma~\ref{lem:ellipsoid-cap},
we use $\log x\le x-1$ and $1+d\alpha_{k,j}\ge3/4$ to obtain
\begin{equation}\label{b:volume-failed}
\begin{aligned}
\log\frac{\operatorname{vol}(E_{k,j+1})}
{\operatorname{vol}(E_{k,j})}
&=\log r_1+\frac{d-1}{2}\log(r_2^2)\\
&\le r_1-1+\frac{d-1}{2}(r_2^2-1)\\
&\le-\frac{3}{4(d+1)}+\frac{d-1}{2(d^2-1)}
=-\frac{1}{4(d+1)}\le-\frac1{10d}.
\end{aligned}
\end{equation}
Here $r_2^2-1=(1-d^2\alpha_{k,j}^2)/(d^2-1)\le1/(d^2-1)$
and $4(d+1)\le10d$ for $d\ge2$.
Exponentiating proves the asserted volume bound.
\end{proof}

\begin{proof}[Proof of Lemma~\ref{lem:passing-trial-points}]
For $p=x_{k+1}=\exp_{x_k}(\lambda\sigma a_{k,j})$, we want to prove
\[
p\in\operatorname{int}_{\mathcal M}\mathcal L_k,\
0<\tau_k-m_k\le(1+C_0)\Delta_k\le B\Delta_k.
\]
We first prove the interior condition so that we can query the
oracle at $p$. We will then have $\Delta_k=\tau_k-f(p)\ge0$.
Since $m_k\le f(x_k)$ by the definition of $m_k$,
$f(x_k)<\tau_k$ by \eqref{b:state} and $B=1+3C_0$, the identity $\tau_k-m_k=\Delta_k+f(p)-m_k$ reduces the second
claim to proving $f(p)-m_k\le C_0\Delta_k$.

\emph{Step I. Comparing the logarithms of the shortened trial points at $x_k$ and $p$.}
To prove that $p$ is an interior point by Lemma~\ref{lem:log-convex-hull},
we seek points of $\mathcal L_k$ whose logarithms at $p$ have
zero in the interior of their convex hull.
For each $i\in[d]$, we have $a_{k,j}=(u_{k,j,i}^++u_{k,j,i}^-)/2$.
Since both trial vectors passed the length check, $\|a_{k,j}\|_2\le2R_0$.
Thus, by the parameter choices in Theorem~\ref{main:query-complexity},
\begin{equation}\label{b:passing-distance}
d_g(x_k,p)\le\lambda\sigma\|a_{k,j}\|_2
\le2\lambda\sigma R_0<R_0/2.
\end{equation}
In particular, $p\in U=B_g(x_k,3R_0/2)$.

By Lemma~\ref{lem:ball-separation}\textup{(i)},
$\operatorname{inj}_{\mathcal M}(x_k)\ge4R_0$.
Since $\|\lambda u_{k,j,i}^{\pm}\|_2\le2\lambda R_0$,
we have $\log_{x_k}(y_{k,j,i}^{\pm})=\lambda u_{k,j,i}^{\pm}$.
Both $x_k$ and the passing trial points $y_{k,j,i}^{\pm}$ lie in
$\mathcal L_k$. Hence, by geodesic convexity and $0<\sigma<1$,
\[
z_{k,j,i}^{\pm}=\exp_{x_k}(\lambda\sigma u_{k,j,i}^{\pm})
=\exp_{x_k}\bigl(\sigma\log_{x_k}(y_{k,j,i}^{\pm})\bigr)
\in\mathcal L_k.
\]
Set $c=\lambda\sigma/(8d)$. In the same normal ball about $x_k$,
\[
u:=\log_{x_k}(p)=\lambda\sigma a_{k,j},\
v_i^{\pm}:=\log_{x_k}(z_{k,j,i}^{\pm})
=u\pm cA_{k,j}e_i.
\]

Let $Q$ be the matrix of $P_{p\to x_k}$ along the minimizing
geodesic in the fixed orthonormal bases at $p$ and $x_k$.
To compare $Q\log_p(z_{k,j,i}^{\pm})$ with $v_i^{\pm}-u$,
we apply Lemma~\ref{lem:local-log-rebase}\textup{(i)} with
$\mathcal L=\mathcal L_k$, $R=R_0$, $x=x_k$, $v=v_i^{\pm}$ and $h=\sigma$.
By \eqref{b:state} and the discussion following it, $\mathcal L_k$
is compact and geodesically convex with nonempty interior.
Its diameter is at most $2R_0$ since $\mathcal L_k\subseteq D(x_k)$,
and $R_0\sqrt K\le1/1024$. Recall that
$K_{x_k}=\operatorname{conv}(\log_{x_k}\mathcal L_k\cup(-\log_{x_k}\mathcal L_k))$.
Since $\log_{x_k}(y_{k,j,i}^{\pm})\in K_{x_k}$, convexity gives
\[
\lambda a_{k,j}
=\frac{\log_{x_k}(y_{k,j,i}^+)+\log_{x_k}(y_{k,j,i}^-)}{2}
\in K_{x_k}.
\]
Thus $u,v_i^{\pm}\in\sigma K_{x_k}$, so both norms are at most $h$.

To verify the bound on $h$ and control the error below, observe that
\[
\frac{\lambda}{\sigma^2}=1024d^{9/2}L^6\ge147C_dd^{3/2}.
\]
Indeed, $C_d=1$ for $d=2$, whereas for $d\ge3$ we have
$C_d=432d^3L^3$ and $1024L^3\ge1024\cdot4^3>147\cdot432$.
Since $\lambda\le1/8$, we get
$C_d\sigma^2\le\lambda/(147d^{3/2})<1/784$.
Hence $0<h\le1/(28\sqrt{C_d})$, and Lemma~\ref{lem:local-log-rebase}\textup{(i)} with $h=\sigma$ implies
\[
\left\|Q\log_p(z_{k,j,i}^{\pm})\mp cA_{k,j}e_i\right\|_{K_{x_k}}
\le\frac{147}{64}C_d\sigma^3.
\]
By \eqref{b:state}, $E_{k,j}$ contains $\log_{x_k}\mathcal L_k$
and in particular zero. Thus the symmetric convex set
$E_{k,j}-E_{k,j}=2A_{k,j}B_2$ contains $K_{x_k}$.
It follows that $\|A_{k,j}^{-1}w\|_2\le2\|w\|_{K_{x_k}}$ for every $w$.
Applying this inequality to the error and using the bound on
$C_d\sigma^2$, we obtain
\begin{equation}\label{b:passing-columns}
\left\|A_{k,j}^{-1}Q\log_p(z_{k,j,i}^{\pm})\mp ce_i\right\|_2
\le\frac{147}{32}C_d\sigma^3
\le\frac{\lambda\sigma}{32d^{3/2}}=\frac1{C_0}.
\end{equation}

\emph{Step II. Proving that $p\in\operatorname{int}_{\mathcal M}\mathcal L_k$.}
For $\theta\in\mathbb R^d$, the maximum of $\theta^\top(\pm ce_i)$
over the indices and signs is $c\|\theta\|_\infty$.
By \eqref{b:passing-columns} and the Cauchy--Schwarz inequality,
\begin{equation}\label{b:passing-support}
\begin{aligned}
\max_{i,\pm}\theta^\top A_{k,j}^{-1}Q\log_p(z_{k,j,i}^{\pm})
&\ge c\|\theta\|_\infty-\frac{\|\theta\|_2}{C_0}\ge\left(\frac{c}{\sqrt d}-\frac1{C_0}\right)\|\theta\|_2
=\frac3{C_0}\|\theta\|_2,
\end{aligned}
\end{equation}
where $\|\theta\|_2\le\sqrt d\|\theta\|_\infty$ and $c/\sqrt d=4/C_0$.
The left-hand side of \eqref{b:passing-support} is the support
function of the convex hull of the transformed vectors. The
right-hand side is the support function of $(3/C_0)B_2$.
By Lemma~\ref{lem:support-inclusion},
\[
\frac3{C_0}B_2\subseteq
\operatorname{conv}\{A_{k,j}^{-1}Q\log_p(z_{k,j,i}^{\pm}):i\in[d]\}.
\]
Since $A_{k,j}$ is linear, it maps each convex combination on
the right to the same combination of $Q\log_p(z_{k,j,i}^{\pm})$.
Thus
\begin{equation}\label{b:passing-hull}
\frac3{C_0}A_{k,j}B_2
\subseteq\operatorname{conv}\{Q\log_p(z_{k,j,i}^{\pm}):i\in[d]\}.
\end{equation}
The image of the ball on the left under $Q^{-1}$ contains a
neighborhood of zero because $Q^{-1}A_{k,j}$ is invertible.
Since $Q^{-1}$ is linear, the image of the convex hull on the
right is the convex hull of the logarithms at $p$. Hence
\[
0\in\operatorname{int}_{T_p\mathcal M}
\operatorname{conv}\{\log_p(z_{k,j,i}^{\pm}):i\in[d]\}.
\]
We have $p\in U$ and $z_{k,j,i}^{\pm}\in\mathcal L_k$ by Step I.
The remaining hypotheses on $U$ and $\mathcal L_k$ were verified
after \eqref{b:state}. The second implication of
Lemma~\ref{lem:log-convex-hull} now gives
$p\in\operatorname{int}_{\mathcal M}\mathcal L_k$.

\emph{Step III. Bounding $f(p)-m_k$.}
Let $g\in\partial f(p)$ be the subgradient returned at $p$.
Since $D(x_k)$ is compact and $f$ is continuous, choose
$y^*\in\arg\min_{y\in D(x_k)}f(y)$.
By \eqref{b:state}, $f(y^*)=m_k\le f(x_k)<\tau_k$, so
$y^*\in\mathcal L_k$. By \eqref{main:subgradient},
\[
f(p)-m_k\le-\langle g,\log_p(y^*)\rangle_p,\
\langle g,\log_p(z_{k,j,i}^{\pm})\rangle_p
\le f(z_{k,j,i}^{\pm})-f(p)\le\Delta_k.
\]
It therefore suffices to express $-\log_p(y^*)/C_0$ as a convex
combination of the logarithms of the shortened trial points.
By \eqref{b:passing-hull}, it suffices to show that
$Q\log_p(y^*)\in3A_{k,j}B_2$.

By \eqref{b:state} and Step II, $x_k,p\in\mathcal L_k$.
Step I gives $\|\log_{x_k}(p)\|_{K_{x_k}}\le\sigma$.
Since $d\ge2$ and $L\ge3$,
\[
C_d\sigma\le\frac{432d^3L^3}{1024d^{29/4}L^{10}}
=\frac{432}{1024d^{17/4}L^7}<\frac1{20}.
\]
Thus Lemma~\ref{lem:local-log-rebase}\textup{(ii)} with
$x=x_k$, $x'=p$, $\mathcal L=\mathcal L_k$ and $R=R_0$ gives
$Q\log_p(y)-\log_{x_k}(y)\in3C_d\sigma K_{x_k}$ for every
$y\in\mathcal L_k$. Using $K_{x_k}\subseteq2A_{k,j}B_2$ from Step I,
we obtain
\begin{equation}\label{b:first-rebase}
Q\log_p\mathcal L_k
\subseteq(1+3C_d\sigma)K_{x_k}
\subseteq2(1+3C_d\sigma)A_{k,j}B_2
\subseteq3A_{k,j}B_2.
\end{equation}
Since $A_{k,j}B_2$ is centrally symmetric,
$-Q\log_p(y^*)/C_0\in(3/C_0)A_{k,j}B_2$. By
\eqref{b:passing-hull}, there are weights $\omega_i^\pm\ge0$
with $\sum_{i,\pm}\omega_i^\pm=1$ such that
\[
-\frac1{C_0}Q\log_p(y^*)
=\sum_{i,\pm}\omega_i^\pm Q\log_p(z_{k,j,i}^{\pm}).
\]
The matrix $Q$ is linear and invertible, so we can cancel it
from both sides to obtain
\[
-\frac1{C_0}\log_p(y^*)=\sum_{i,\pm}\omega_i^\pm\log_p(z_{k,j,i}^{\pm}).
\]
Taking the inner product with $g$ and using the subgradient
inequalities above, we get
\[
f(p)-m_k\le C_0\sum_{i,\pm}\omega_i^\pm
\langle g,\log_p(z_{k,j,i}^{\pm})\rangle_p\le C_0\Delta_k.
\]
Since $p\in\mathcal L_k$, we have $\Delta_k=\tau_k-f(p)\ge0$.
Using $m_k<\tau_k$ and $B=1+3C_0$, we conclude that
\[
0<\tau_k-m_k=\Delta_k+f(p)-m_k\le(1+C_0)\Delta_k\le B\Delta_k.
\]
In particular, $\Delta_k>0$ and $\mathrm{LB}_k=\tau_k-B\Delta_k\le m_k$.
\end{proof}

\begin{proof}[Proof of Lemma~\ref{lem:outer-ellipsoid-initialization}]
Let $j$ be the last inner iteration of outer iteration $k$ and
write $p=x_{k+1}$. We need to prove that
$p\in\operatorname{int}_{\mathcal M}\mathcal L_{k+1}$,
that $A_{k+1,0}$ is invertible, and that
\[
\beta_*A_{k+1,0}B_2
\subseteq\operatorname{conv}(\log_p\mathcal L_{k+1})
\subseteq E_{k+1,0}=A_{k+1,0}B_2.
\]

By the definition of $\mathcal L_{k+1}$, it suffices for the
interior condition to show that $p$ lies in the interior of the
feasible ball, $d_g(p,p)<R_0$ and $f(p)<\tau_{k+1}$.
By Lemma~\ref{lem:passing-trial-points}, $p\in\operatorname{int}_{\mathcal M}\mathcal L_k$
and $\Delta_k>0$. Thus $p$ is an interior point of the feasible ball and
\[
f(p)<\tau_{k+1}=\frac{\tau_k+f(p)}2<\tau_k.
\]
Since $d_g(p,p)=0<R_0$, continuity of $f$ and $d_g$ gives
$p\in\operatorname{int}_{\mathcal M}\mathcal L_{k+1}$.

The columns of $Z_k$ are logarithms at $p$, whereas
$A_{k,j}B_2$ lies in $T_{x_k}\mathcal M$.
To use \eqref{b:passing-columns} and \eqref{b:passing-hull},
we transport both the convex hull and the new ellipsoid to
$T_{x_k}\mathcal M$. Let $Q$ represent $P_{p\to x_k}$ in the fixed orthonormal bases
and set $c=\lambda\sigma/(8d)$.
Since $Q$ is invertible and linear, the two inclusions are equivalent to
\[
\beta_*QA_{k+1,0}B_2
\subseteq\operatorname{conv}(Q\log_p\mathcal L_{k+1})
\subseteq QA_{k+1,0}B_2.
\]
We compare both sets with $A_{k,j}B_2$. In Step I we bound the
convex hull using the midpoints of geodesics from $p$.
In Step II we use the columns of $QZ_k$ to prove invertibility
of $A_{k+1,0}$ and bound $QA_{k+1,0}B_2$.

\emph{Step I. Comparing the two target sets at $p$.}
We have bounds on $\operatorname{conv}(Q\log_p\mathcal L_k)$ from
\eqref{b:passing-hull} and \eqref{b:first-rebase}.
To use them for $\mathcal L_{k+1}$, we prove that
\begin{equation}\label{b:midpoint-targets}
\frac12\log_p\mathcal L_k
\subseteq\log_p\mathcal L_{k+1}
\subseteq2\log_p\mathcal L_k.
\end{equation}
For $y$ in either target set, let $z=\exp_p(\log_p(y)/2)$.
The feasible ball is geodesically convex, so $z$ is feasible.
The first half of the minimizing segment from $p$ to $y$ is
minimizing, giving $\log_p(z)=\log_p(y)/2$ and
$d_g(p,z)=d_g(p,y)/2$.

If $y\in\mathcal L_k$, then \eqref{b:passing-distance} and
geodesic convexity of $f$ give
\[
\begin{aligned}
d_g(p,z)\le\frac{d_g(p,x_k)+d_g(x_k,y)}2
<\frac{R_0/2+R_0}2<R_0,\ 
f(z)\le\frac{f(p)+f(y)}2\le\frac{f(p)+\tau_k}2=\tau_{k+1}.
\end{aligned}
\]
Thus $z\in\mathcal L_{k+1}$, proving the first inclusion.
Conversely, if $y\in\mathcal L_{k+1}$, then
\[
d_g(x_k,z)\le d_g(x_k,p)+\frac12d_g(p,y)<R_0,\
f(z)\le\frac{f(p)+f(y)}2\le\tau_{k+1}<\tau_k.
\]
Hence $z\in\mathcal L_k$ and $\log_p(y)=2\log_p(z)$, proving
the second inclusion.

Since $z_{k,j,i}^{\pm}\in\mathcal L_k$ and $3A_{k,j}B_2$ is convex,
\eqref{b:passing-hull} and \eqref{b:first-rebase} imply
\[
\frac3{C_0}A_{k,j}B_2
\subseteq\operatorname{conv}(Q\log_p\mathcal L_k)
\subseteq3A_{k,j}B_2.
\]
Since $Q$ is linear, taking convex hulls of the images under
$Q$ in \eqref{b:midpoint-targets} preserves the factors $1/2$ and
$2$. Substituting the bounds above, we obtain
\begin{equation}\label{b:next-target}
\begin{aligned}
\frac3{2C_0}A_{k,j}B_2
&\subseteq\frac12\operatorname{conv}(Q\log_p\mathcal L_k)
\subseteq\operatorname{conv}(Q\log_p\mathcal L_{k+1})\subseteq2\operatorname{conv}(Q\log_p\mathcal L_k)
\subseteq6A_{k,j}B_2.
\end{aligned}
\end{equation}

\emph{Step II. Comparing $QA_{k+1,0}B_2$ with $A_{k,j}B_2$.}
By \eqref{b:next-target}, it suffices to prove
\[
6A_{k,j}B_2\subseteq QA_{k+1,0}B_2\subseteq10A_{k,j}B_2,
\]
since $10\beta_*=5/(4C_0)\le3/(2C_0)$.
Recall that $A_{k+1,0}=(8/c)Z_k$ and
$Z_ke_i=\log_p(z_{k,j,i}^+)$. To use the column estimates
in \eqref{b:passing-columns}, set
\[
D=\frac1c A_{k,j}^{-1}QZ_k,\
QA_{k+1,0}=8A_{k,j}D.
\]
For every $i\in[d]$, the estimate for the positive sign gives
\[
\|(D-I_d)e_i\|_2
=\frac1c\|A_{k,j}^{-1}Q\log_p(z_{k,j,i}^+)-ce_i\|_2
\le\frac1{cC_0}.
\]
Summing the squared column norms and using $cC_0=4\sqrt d$, we obtain
\[
\|D-I_d\|_2\le\|D-I_d\|_F
=\left(\sum_{i=1}^d\|(D-I_d)e_i\|_2^2\right)^{1/2}
\le\frac{\sqrt d}{cC_0}=\frac14.
\]
Thus $\|Dv-v\|_2\le\|v\|_2/4$ for all $v\in\mathbb R^d$, so
\[
\frac34\|v\|_2\le\|Dv\|_2\le\frac54\|v\|_2.
\]
The lower bound implies that $D$ is invertible and
$\|D^{-1}w\|_2\le4\|w\|_2/3$. Hence
$(3/4)B_2\subseteq DB_2\subseteq(5/4)B_2$.
Since $Q$ and $A_{k,j}$ are invertible, so is
$A_{k+1,0}=8Q^{-1}A_{k,j}D$. Applying $8A_{k,j}$ to the ball
inclusions gives
\[
6A_{k,j}B_2\subseteq QA_{k+1,0}B_2\subseteq10A_{k,j}B_2.
\]
Combining these bounds with \eqref{b:next-target}, we have
\[
\begin{aligned}
\beta_*QA_{k+1,0}B_2\subseteq10\beta_*A_{k,j}B_2
\subseteq\frac3{2C_0}A_{k,j}B_2
\subseteq\operatorname{conv}(Q\log_p\mathcal L_{k+1})\subseteq6A_{k,j}B_2\subseteq QA_{k+1,0}B_2.
\end{aligned}
\]
Applying $Q^{-1}$ and recalling that $a_{k+1,0}=0$, we conclude that
\[
\beta_*A_{k+1,0}B_2
\subseteq\operatorname{conv}(\log_p\mathcal L_{k+1})
\subseteq A_{k+1,0}B_2=E_{k+1,0}.\qedhere
\]
\end{proof}

\textbf{Completion of the induction.}
Having proved Lemmas~\ref{lem:length-cut-ellipsoid}--\ref{lem:outer-ellipsoid-initialization}
under the induction hypotheses in \eqref{b:state}, we now verify
that \eqref{b:state} holds at the next iteration whenever
the algorithm continues.

\emph{Case I. A trial vector fails the length check.}
For any $q\in\log_{x_k}\mathcal L_k$,
we have $\|q\|_2\le R_0$. Since $\|u_{k,j,i}^{s}\|_2>2R_0$,
the Cauchy--Schwarz inequality implies
\[
(u_{k,j,i}^{s})^\top(q-u_{k,j,i}^{s})
\le\|u_{k,j,i}^{s}\|_2
(R_0-\|u_{k,j,i}^{s}\|_2)<0.
\]
Thus $q\in H_{k,j}$. By \eqref{b:state} and
Lemma~\ref{lem:length-cut-ellipsoid}, we have $\log_{x_k}\mathcal L_k
\subseteq E_{k,j}\cap H_{k,j}
\subseteq E_{k,j+1}$.

\emph{Case II. All trial vectors pass the length check,
but a trial point fails the membership test.}
By Lemmas~\ref{lem:failed-test-cut-validity}
and~\ref{lem:failed-test-ellipsoid}, we have $\log_{x_k}\mathcal L_k
\subseteq E_{k,j}\cap H_{k,j}
\subseteq E_{k,j+1}$.

In both cases, $x_k$, $\tau_k$ and the initial ellipsoid $E_{k,0}$
are unchanged. Since $E_{k,j+1}$ is convex, it contains
$\operatorname{conv}(\log_{x_k}\mathcal L_k)$.
Moreover, since both half-axis lengths $r_1$ and $r_2$ in
Lemma~\ref{lem:ellipsoid-cap} are positive, we have $|\det A_{k,j+1}|
=r_1r_2^{d-1}|\det A_{k,j}|>0$.

Thus \eqref{b:state} holds at $(k,j+1)$.

\emph{Case III. All trial points pass the membership test.}
By Lemma~\ref{lem:passing-trial-points}, $x_{k+1}$ is feasible and
$\Delta_k>0$. Hence
\[
\tau_{k+1}-f(x_{k+1})=\frac{\tau_k-f(x_{k+1})}{2}
=\frac{\Delta_k}{2}>0.
\]
If the algorithm continues, it sets $a_{k+1,0}=0$.
Lemma~\ref{lem:outer-ellipsoid-initialization} proves that
$x_{k+1}\in\operatorname{int}_{\mathcal M}\mathcal L_{k+1}$,
that $A_{k+1,0}$ is invertible and that
\[
\beta_* A_{k+1,0}B_2
\subseteq\operatorname{conv}(\log_{x_{k+1}}\mathcal L_{k+1})
\subseteq A_{k+1,0}B_2=E_{k+1,0}.
\]
These are the remaining conditions in \eqref{b:state} at $(k+1,0)$.

Since \eqref{b:state} holds at initialization and each of the three
updates preserves it, the induction proves \eqref{b:state} at every
iteration reached by Algorithm~\ref{main:algorithm}.

\section{Proofs in Section \ref{main:theory}}\label{app:proofs_thm}

In Appendix~\ref{app:proofs_method}, we have established that
the conditions in \eqref{b:state} hold at every iteration
reached by Algorithm~\ref{main:algorithm}.
We now prove Theorems~\ref{main:query-complexity}
and~\ref{main:operation-complexity}.
The proof is organized as follows.
\[
\begin{gathered}
\text{Establish the validity of the global lower bound
and the contraction of $\tau_k-\underline f^k$}\\
\Downarrow\\
\text{Bound the number of inner iterations per outer iteration
(Lemma~\ref{loc:round})}\\
\Downarrow\\
\text{Bound the number of bisection steps after a failed membership test
(Lemma~\ref{simp:ray-cost})}\\
\Downarrow\\
\text{Bound the total number of first-order oracle queries
(Theorem~\ref{main:query-complexity})}\\
\Downarrow\\
\text{Bound the arithmetic operations between consecutive queries
(Theorem~\ref{main:operation-complexity}).}
\end{gathered}
\]

Throughout this appendix, we use the assumptions and parameter
choices of Theorem~\ref{main:query-complexity}. Recall that $t_0=\frac{R_0}{2r},\
C_0=\frac{32d^{3/2}}{\lambda\sigma},\
B=1+3C_0$ and $\beta_*=1/(8C_0)$.

\textbf{We first show that $\underline f^k\le f^*$ for every
outer iteration reached by Algorithm~\ref{main:algorithm}.}

Let $x^*$ be a minimizer of the optimization problem.
Since $x_0=x_{\reff}$ and $f$ is $M$-Lipschitz continuous,
we have
\[
f(x_0)-f^*
\le M d_g(x_0,x^*)\le Mr.
\]
Thus, $\underline f^0=f(x_0)-Mr\le f^*$.

Suppose that $\underline f^k\le f^*$ and that outer iteration
$k$ is completed.
Recall from \eqref{b:state} that
$x_k\in\overline B(x_{\reff},r)$.
Since $x^*\in\overline B(x_{\reff},r)$, we have
\[
d_g(x_k,x^*)
\le d_g(x_k,x_{\reff})+d_g(x_{\reff},x^*)
\le2r.
\]
By the geodesic convexity of $\overline B(x_{\reff},r)$,
the minimizing geodesic
\[
c(t):=\exp_{x_k}(t\log_{x_k}(x^*)),\
t\in[0,1],
\]
lies in $\overline B(x_{\reff},r)$.
Moreover, $d_g(x_k,c(t_0))
=t_0d_g(x_k,x^*)\le2rt_0=R_0$.

Therefore, $c(t_0)\in D(x_k)$.
By the definition of $m_k$ and the geodesic convexity of $f$,
we obtain
\begin{equation}\label{app:local-minimum-comparison}
m_k\le f(c(t_0))
\le(1-t_0)f(x_k)+t_0 f^*.
\end{equation}

When outer iteration $k$ is completed, all $2d$ trial points
pass the membership test at its final inner iteration.
By Lemma~\ref{lem:passing-trial-points}, we have
\begin{equation}\label{app:local-gap}
\mathrm{LB}_k=\tau_k-B\Delta_k\le m_k,\
\Delta_k=\tau_k-f(x_{k+1})>0.
\end{equation}
Combining \eqref{app:local-minimum-comparison}
and \eqref{app:local-gap}, we have $\frac{\mathrm{LB}_k-(1-t_0)f(x_k)}{t_0}\le f^*$.

Since $\underline f^k\le f^*$ by the induction hypothesis,
the update of the global lower bound satisfies
\begin{equation}\label{app:global-lower-bound}
\underline f^k\le\underline f^{k+1}
=\max\left\{
\underline f^k,\,
\frac{\mathrm{LB}_k-(1-t_0)f(x_k)}{t_0}
\right\}\le f^*.
\end{equation}
Thus, by induction, $\underline f^k\le f^*$ holds at every outer
iteration reached by the algorithm.

\textbf{We next show that $\tau_k-\underline f^k$ contracts
at each completed outer iteration.}

By \eqref{b:state}, we have $f(x_k)<\tau_k$ at the start
of each outer iteration. At every completed update, including
the last, \eqref{app:local-gap} gives
$f(x_{k+1})<\tau_{k+1}=(\tau_k+f(x_{k+1}))/2$.
Thus it suffices to bound the potential
$\Phi_k:=\tau_k-\underline f^k$, since
\begin{equation}\label{app:potential-lower}
0\le f(x_k)-f^*\le f(x_k)-\underline f^k<\Phi_k.
\end{equation}
Since $\tau_{k+1}=\tau_k-\Delta_k/2$, the decrease in the
potential is
\begin{equation}\label{app:potential-decrease}
\Phi_k-\Phi_{k+1}
=\frac{\Delta_k}{2}+\bigl(\underline f^{k+1}-\underline f^k\bigr).
\end{equation}
To bound this sum from below, we use the term involving
$\mathrm{LB}_k$ in the maximum in \eqref{app:global-lower-bound}.
Substituting \eqref{app:local-gap} gives
\[
t_0\underline f^{k+1}
\ge \tau_k-B\Delta_k-(1-t_0)f(x_k).
\]
Subtracting $t_0\underline f^k$ and moving $B\Delta_k$ to
the left, we obtain
\[
\begin{aligned}
B\Delta_k+t_0\bigl(\underline f^{k+1}-\underline f^k\bigr)\ge \tau_k-(1-t_0)f(x_k)-t_0\underline f^k=t_0\Phi_k+(1-t_0)(\tau_k-f(x_k))\ge t_0\Phi_k,
\end{aligned}
\]
where the last inequality uses $0<t_0<1$ and $f(x_k)<\tau_k$.
Since $\underline f^{k+1}\ge\underline f^k$ by
\eqref{app:global-lower-bound} and $2B\ge t_0$, multiplying
\eqref{app:potential-decrease} by $2B$ yields
\[
\begin{aligned}
2B(\Phi_k-\Phi_{k+1})=B\Delta_k+2B\bigl(\underline f^{k+1}-\underline f^k\bigr)\ge B\Delta_k+t_0\bigl(\underline f^{k+1}-\underline f^k\bigr)
\ge t_0\Phi_k.
\end{aligned}
\]
Rearranging, we obtain
\begin{equation}\label{app:outer-gap-contraction}
\Phi_{k+1}\le\left(1-\frac{t_0}{2B}\right)\Phi_k.
\end{equation}

Both \eqref{app:global-lower-bound} and
\eqref{app:outer-gap-contraction} hold whenever the corresponding
outer update is performed.
We have not assumed that any inner loop terminates.

We now bound the number of inner iterations in each outer
iteration and the number of membership tests within each
inner iteration.

\begin{lemma}\label{loc:round}
Under the assumptions and parameter choices of
Theorem~\ref{main:query-complexity}, fix an outer iteration $k$
of Algorithm~\ref{main:algorithm}. Every inner iteration $j$
reached during this outer iteration satisfies
\[
j\le 10d^2\log(8C_0).
\]
The number of inner iterations is at most
$1+10d^2\log(8C_0)=O(d^2\log(2d))$, uniformly in $k$.
\end{lemma}

Lemma~\ref{loc:round} bounds the number of inner iterations.
If a trial point fails the membership test,
the algorithm performs a bisection before cutting the ellipsoid.
We next bound the number of additional membership tests
performed during this bisection.

\begin{lemma}\label{simp:ray-cost}
Under the assumptions and parameter choices of
Theorem~\ref{main:query-complexity}, let $y_{k,j,i}^{c}$ be the first
trial point to fail the membership test at inner iteration $(k,j)$ of
Algorithm~\ref{main:algorithm}.
Starting from $(\rho_-,\rho_+)=(0,\lambda)$, the bisection along
$\rho\mapsto\exp_{x_k}(\rho u_{k,j,i}^{c})$ reaches
$\rho_+-\rho_-\le\chi\rho_-$ after at most
\[
N_{\mathrm{bis}}:=
\left\lceil\log_2\frac{96C_d(8C_0)^{12}}{\chi}\right\rceil
=O(\log(2d))
\]
additional membership tests.
\end{lemma}

The proofs of Lemmas~\ref{loc:round} and~\ref{simp:ray-cost}
appear in Appendix~\ref{app:complexity-lemma-proofs}.

For each outer iteration $k$, let $n_k$ and $m_k^{\mathrm{test}}$
denote the numbers of inner iterations and membership tests,
respectively. By Lemma~\ref{loc:round}, the number of cuts is at
most $J:=\lceil 10d^2\log(8C_0)\rceil$, since every cut leads
to another inner iteration. Thus
\begin{equation}\label{app:iteration-grouping}
n_k\le J+1=O(d^2\log(2d)).
\end{equation}
Each inner iteration tests at most $2d$ trial points.
Only a failed membership test leads to a bisection, and each
bisection is followed by a cut. Hence, by
Lemma~\ref{simp:ray-cost},
\begin{equation}\label{app:query-grouping}
m_k^{\mathrm{test}}\le 2d(J+1)+JN_{\mathrm{bis}}
=O\bigl(d^3\log(2d)+d^2\log^2(2d)\bigr)
=O(d^3\log(2d)),
\end{equation}
where we used $\log(2d)\le d$ for $d\ge2$.

\begin{proof}[Proof of Theorem~\ref{main:query-complexity}]
Our goal is to bound the number of first-order oracle queries
until Algorithm~\ref{main:algorithm} returns a queried feasible
point $x_k$ with
\[
\underline f^k\le f^*,\ f(x_k)-\underline f^k\le\varepsilon Mr.
\]

\emph{Step I. Counting queries in one outer iteration.}

Each membership test requires at most one first-order oracle
query. When all trial points pass, the algorithm queries
$x_{k+1}$ once and ends the outer iteration. This query is made
even if $x_{k+1}$ coincides with a previously queried point.
The construction of $Z_k$ uses only exponential and logarithm maps
and vector operations. Thus, by \eqref{app:query-grouping}, the
number $q_k$ of queries in outer iteration $k$ satisfies
\[
q_k\le m_k^{\mathrm{test}}+1\le 2d(J+1)+JN_{\mathrm{bis}}+1
=O(d^3\log(2d)).
\]

\emph{Step II. Bounding the number of outer iterations.}

At initialization, $\tau_0=f(x_0)+MR_0/4$ and
$\underline f^0=f(x_0)-Mr$. Since $t_0=R_0/(2r)$, we have
\[
\Phi_0=Mr+\frac{MR_0}{4}=\left(1+\frac{t_0}{2}\right)Mr.
\]
Whenever outer iteration $k$ starts, the preceding $k$ outer
iterations have been completed and the stopping condition has
not been met. By \eqref{app:potential-lower},
\eqref{app:outer-gap-contraction} and $1-x\le e^{-x}$,
\[
\varepsilon Mr<f(x_k)-\underline f^k<\Phi_k
\le\left(1-\frac{t_0}{2B}\right)^k\Phi_0
\le e^{-kt_0/(2B)}\left(1+\frac{t_0}{2}\right)Mr.
\]
Dividing by $Mr>0$ and taking logarithms, we obtain
$k<(2B/t_0)\log((1+t_0/2)/\varepsilon)$.
Since the indices start at zero, the number $N$ of outer
iterations started in any finite prefix satisfies
\begin{equation}\label{app:threshold-count}
N\le\left\lceil\frac{2B}{t_0}
\log\frac{1+t_0/2}{\varepsilon}\right\rceil
=O\left(\frac{B}{t_0}\log\frac2\varepsilon\right),
\end{equation}
where $0<t_0<1$, $B\ge1$ and $0<\varepsilon<1$.

\emph{Step III. Termination and output accuracy.}

Each inner iteration ends after finitely many steps since it
tests at most $2d$ trial points and its only possible bisection
terminates by Lemma~\ref{simp:ray-cost}. If the inner loop of a given outer
iteration never ended, it would perform infinitely many cuts,
contradicting
\eqref{app:iteration-grouping}. Thus every outer iteration
that starts is completed. By \eqref{app:threshold-count}, the
algorithm terminates.

The algorithm queries $x_0=x_{\reff}$ at initialization.
At every completed outer iteration, it queries $x_{k+1}$, and
Lemma~\ref{lem:passing-trial-points} ensures that
\[
x_{k+1}\in D(x_k)\subseteq\overline B(x_{\reff},r).
\]
Thus the returned point $x_k$ is queried and feasible.
By \eqref{app:global-lower-bound} and the stopping condition,
\[
\underline f^k\le f^*,\
0\le f(x_k)-f^*\le f(x_k)-\underline f^k\le\varepsilon Mr.
\]

\emph{Step IV. Bounding the total number of queries.}

Including the initial query at $x_0$, Step I and
\eqref{app:threshold-count} give
\[
\mathcal Q:=1+\sum_{k=0}^{N-1}q_k
\le 1+N\bigl(2d(J+1)+JN_{\mathrm{bis}}+1\bigr)
=O\left(\frac{B}{t_0}d^3\log(2d)\log\frac2\varepsilon\right).
\]
By the choices of $\lambda,\sigma,R_0$ in
Theorem~\ref{main:query-complexity},
\[
\begin{aligned}
B&=1+\frac{96d^{3/2}}{\lambda\sigma}
=1+96\cdot1024^2d^{3/2+10+29/4}L^{14+10}=O\bigl(d^{75/4}\log^{24}(2d)\bigr),\\
t_0^{-1}&=\frac{2r}{R_0}
=2\max\{128,1024r\sqrt K\}
=O(1+r\sqrt K),
\end{aligned}
\]
where $L=\lceil\log_2(4d)\rceil=O(\log(2d))$.
Substituting these estimates for $B$ and $t_0^{-1}$ into
the bound on $\mathcal Q$, we conclude that
\[
\begin{aligned}
\mathcal Q=O\left((1+r\sqrt K)d^{75/4+3}\log^{24+1}(2d)
\log\frac2\varepsilon\right)=O\left((1+r\sqrt K)d^{87/4}\log^{25}(2d)
\log\frac2\varepsilon\right).
\end{aligned}
\]
\end{proof}

\begin{proof}[Proof of Theorem~\ref{main:operation-complexity}]
Fix any two consecutive first-order oracle queries of
Algorithm~\ref{main:algorithm}, indexed by $\ell$ and $\ell+1$.
Let $W_\ell$ be the number of arithmetic operations between
these queries. Our goal is to prove, uniformly in $\ell$, that $W_\ell
=O(d^4\log(2d))$.

Let $W(k)$ denote the total arithmetic cost of outer iteration
$k$, including the initialization of the next ellipsoid if
the algorithm continues. Every completed outer iteration ends
with a query at $x_{k+1}$ and the ensuing updates. A complete
outer iteration therefore cannot lie strictly between queries
$\ell$ and $\ell+1$. The work between them belongs to at most
two successive outer iterations, apart from the initialization
after the first query at $x_0$.
Since $A_{0,0}=2R_0I_d$ and $A_{0,0}^{-1}=I_d/(2R_0)$,
this initialization costs $O(d^2)$ operations. Hence
\[
W_\ell\le O(d^2)+2\max_k W(k).
\]

Let $C_{\mathrm{test}}$ be the maximum cost of one membership
test. For a bisection step, include the construction of the
midpoint and the endpoint update in this cost. Let $C_{\mathrm{iter}}$ bound the
remaining work in one inner iteration, excluding the initialization
of the next ellipsoid. Let $C_{\mathrm{init}}$ bound the cost of
that initialization, which occurs at most once per outer iteration.
By \eqref{app:iteration-grouping} and \eqref{app:query-grouping},
\begin{equation}\label{app:operation-grouping}
\begin{aligned}
W(k)&\le n_k C_{\mathrm{iter}}+m_k^{\mathrm{test}}C_{\mathrm{test}}
+C_{\mathrm{init}}\\
&\le O(d^2\log(2d))C_{\mathrm{iter}}
+O(d^3\log(2d))C_{\mathrm{test}}+C_{\mathrm{init}}.
\end{aligned}
\end{equation}
It therefore suffices to show that $C_{\mathrm{test}}=O(d)$,
$C_{\mathrm{iter}}=O(d^2)$ and $C_{\mathrm{init}}=O(d^3)$.

\emph{Step I. Bounding $C_{\mathrm{test}}$.}

Each trial or bisection point has the form
$y=\exp_{x_k}(\rho u)$ with $0\le\rho\le\lambda$ and
$\|u\|_2\le2R_0$. Since $u$ is already in the fixed orthonormal
basis at $x_k$, forming $y$ costs $O(d)$ scalar operations and
one evaluation of $\exp$. Moreover,
\[
d_g(x_k,y)\le\rho\|u\|_2\le2\lambda R_0<R_0.
\]
The only distance check compares
$d_g(x_{\reff},y)=\|\log_y(x_{\reff})\|_y$ with $r$.
If $d_g(x_{\reff},y)\le r$, uniqueness of $\log_y(x_{\reff})$
follows from geodesic convexity of the feasible ball.
If $d_g(x_{\reff},y)>r$, it follows from
Lemma~\ref{lem:ball-separation}(ii) with $x=z=x_k\in D(x_k)$.

Evaluating $\log_y(x_{\reff})$, computing its norm and comparing
the result with $r$ cost $O(d)$ operations.
If the check fails, forming $\beta=-\log_y(x_{\reff})/d_g(y,x_{\reff})$
also costs $O(d)$ operations. Otherwise we compare the oracle
value $f(y)$ with $\tau_k$ in $O(1)$ operations. In a bisection,
the loop comparison, computing $\rho=(\rho_-+\rho_+)/2$ and updating
$\rho_-$ or $(\rho_+,\nu_{k,j})$ cost at most $O(d)$ additional
operations. Thus $C_{\mathrm{test}}=O(d)$.

\emph{Step II. Bounding $C_{\mathrm{iter}}$.}

Since $A_{k,j}e_i$ is the $i$th column of $A_{k,j}$, forming
each trial vector $u_{k,j,i}^{\pm}=a_{k,j}\pm\frac{A_{k,j}e_i}{8d}$ and checking its norm cost $O(d)$ operations.
The total cost for all $2d$ vectors is $O(d^2)$. Forming all
$2d$ trial points, if needed, also costs $O(d^2)$ by Step I.
We next bound the cost of the updates in each branch.

\emph{Case I. A length check or a membership test fails.}

A length cut requires no bisection or finite difference.
For a failed membership test, Step I accounts for each bisection
step. The final loop comparison costs $O(1)$, and forming
$y_{k,j}^{\mathrm{fail}}$ at $\rho_+$ costs $O(d)$.

The algorithm maintains both $A_{k,j}$ and $A_{k,j}^{-1}$.
Each Frobenius norm requires summing $d^2$ squares, so computing
$\delta_{k,j}=R_0/(1024d\|A_{k,j}\|_F\|A_{k,j}^{-1}\|_F)$
costs $O(d^2)$ operations. To compute
$\widetilde n_{k,j}$ in \eqref{main:cut-normal}, we normalize
$\nu_{k,j}$, scale it by $\delta_{k,j}$, and evaluate $\exp$
and $\log$ once each. The logarithmic vector is already in
the fixed basis at $x_k$. Finally, we subtract
$\rho_+u_{k,j,i}^c$ and divide by $\delta_{k,j}$. Thus, once
$\delta_{k,j}$ is known, forming the normal costs $O(d)$
operations.

For either cut, we compute $A_{k,j}^{\top}u_{k,j,i}^{s}$ or
$A_{k,j}^{\top}\widetilde n_{k,j}$ once and reuse its norm
in $v_{k,j}$ and $\alpha_{k,j}$. Computing these quantities
and the new center $a_{k,j+1}=a_{k,j}
-\frac{1+d\alpha_{k,j}}{d+1}A_{k,j}v_{k,j}$ therefore requires two matrix-vector products and $O(d)$
additional operations.

To see why the update of both matrices costs $O(d^2)$,
write $v=v_{k,j}$ and let $r_1,r_2$ be the two positive
factors in Lemma~\ref{lem:ellipsoid-cap}. Since
$vv^\top$ and $I_d-vv^\top$ are complementary orthogonal
projections, the inverse of $r_1vv^\top+r_2(I_d-vv^\top)$ is
$r_1^{-1}vv^\top+r_2^{-1}(I_d-vv^\top)$.
Thus, the shape update and \eqref{main:inverse-update} take
the form
\[
\begin{aligned}
A_{k,j+1}=r_2 A_{k,j}+(r_1-r_2)(A_{k,j}v)v^\top,\ 
A_{k,j+1}^{-1}=r_2^{-1}A_{k,j}^{-1}
+(r_1^{-1}-r_2^{-1})v(v^\top A_{k,j}^{-1}).
\end{aligned}
\]
We reuse $A_{k,j}v$ from the center update and compute
$v^\top A_{k,j}^{-1}$ in $O(d^2)$ operations. Scaling the
matrices and adding the two rank-one terms cost $O(d^2)$
operations as well. Thus either cut costs $O(d^2)$ operations
in addition to the membership tests.

\emph{Case II. All trial points pass the membership test.}

Forming $x_{k+1}=\exp_{x_k}(\lambda\sigma a_{k,j})$
requires $O(d)$ scalar operations and one evaluation of $\exp$.
After querying $x_{k+1}$, the updates of $\Delta_k$,
$\tau_{k+1}$, $\mathrm{LB}_k$ and $\underline f^{k+1}$ and
the stopping test cost $O(1)$ operations.
Together with the cost of the trial vectors, the two cases
give $C_{\mathrm{iter}}=O(d^2)$.

\emph{Step III. Bounding $C_{\mathrm{init}}$.}

If the algorithm continues, it forms the $i$th column of
$Z_k$ as
\[
Z_k e_i=\log_{x_{k+1}}(z_{k,j,i}^+),\
z_{k,j,i}^+=\exp_{x_k}(\lambda\sigma u_{k,j,i}^+).
\]
Each column requires $O(d)$ scalar operations and one evaluation
each of $\exp$ and $\log$. Forming all $d$ columns and setting
$a_{k+1,0}=0$, $A_{k+1,0}=64d Z_k/(\lambda\sigma)$ therefore
cost $O(d^2)$ operations in total. By
Lemma~\ref{lem:outer-ellipsoid-initialization}, $A_{k+1,0}$
is invertible. Gaussian elimination computes its inverse once
in $O(d^3)$ operations. Thus $C_{\mathrm{init}}=O(d^3)$.

\emph{Step IV. Bounding $W_\ell$.}

Substituting the estimates from Steps I--III into
\eqref{app:operation-grouping}, we obtain
\[
\begin{aligned}
W(k)\le O(d^2\log(2d))\cdot O(d^2)+O(d^3\log(2d))\cdot O(d)+O(d^3)=O(d^4\log(2d)).
\end{aligned}
\]
This bound is uniform in $k$. Consequently,
\[
W_\ell\le O(d^2)+2\max_k W(k)=O(d^4\log(2d)).
\]
Since $\ell$ was arbitrary, the bound holds between any
two consecutive first-order oracle queries.
The same bound covers initialization and the work after the
last query. In particular, $L=\lceil\log_2(4d)\rceil$ can be
computed by repeated doubling and comparison in $O(\log(2d))$
operations. The fractional powers of $d$ in the parameters
require only a constant number of multiplications and square
roots. The final lower bound update, stopping test and return
are included in the cost of the last outer iteration.
\end{proof}

\section{Proofs of the Supporting Lemmas in Appendix \ref{app:tools}}\label{app:lemma-proofs}

We first establish four estimates in the norm with unit ball
$K_z=\operatorname{conv}(\log_z\mathcal L\cup(-\log_z\mathcal L))$.
\[
\begin{gathered}
\text{Bound products of curvature operators
(Lemma~\ref{lem:curvature-products})}\\
\Downarrow\\
\text{Bound the curvature tensor and the interpolation remainder
(Lemma~\ref{lem:curvature-tensor})}\\
\Downarrow\\
\text{Estimate the Hessian of squared distance
(Lemma~\ref{lem:distance-hessian})}\\
\Downarrow\\
\text{Control the change of logarithmic coordinates
(Lemma~\ref{lem:local-log-rebase}).}
\end{gathered}
\]
We prove the polynomial estimate in Lemma~\ref{lem:even-polynomial}
before its first use in Lemma~\ref{lem:distance-hessian}.
Lemma~\ref{lem:log-convex-hull} relates a convex hull of logarithms
to membership in a target set. We use it in
Lemma~\ref{lem:inner-ellipsoid} to pass from an ellipsoid in the
convex hull to a smaller ellipsoid in the set of logarithms itself.
Finally, Lemmas~\ref{lem:ball-separation} and~\ref{lem:extended-ray-taylor}
justify the distance check and the first-order approximation
used in Lemma~\ref{lem:failed-test-cut-validity}.

\begin{proof}[Proof of Lemma~\ref{lem:curvature-products}]
For $j\ge d-1$ and $\kappa_z=\max\{1,\|\mathcal R_z\|_{K_z}\}$,
our goal is to prove
\[
\|D_j\cdots D_1\|_{K_z}
\le\sqrt d(32\sqrt d\kappa_z)^{d-1}(4K\ell^2)^{j-d+1}.
\]
To obtain the factor $(4K\ell^2)^{j-d+1}$, we estimate each
$D_i$ in both the $K_z$-norm and the Riemannian norm.
Recall that $D_i v=\mathcal R_z(v_i,v)w_i$. Since $v_i,w_i\in K_z$
and $\|v_i\|_z,\|w_i\|_z\le\ell$, \eqref{app:trilinear-bound}
and Lemma~\ref{lem:riemannian-curvature-bound} imply
\[
\|D_i v\|_{K_z}\le\kappa_z\|v\|_{K_z},\
\|D_i v\|_z\le\rho_\ell\|v\|_z,\ \rho_\ell:=2K\ell^2.
\]
If $K=0$, every $D_i$ vanishes. Otherwise, the first bound alone
would introduce $\kappa_z^j$. To limit the exponent to $d-1$,
we construct a norm in which every $D_i$ has operator norm at most
$2\rho_\ell$ and use $\kappa_z$ only to compare the norms.

In orthonormal coordinates at $z$, choose $J$ by
Lemma~\ref{lem:john-ellipsoid} so that
\[
JB_2\subseteq K_z\subseteq\sqrt d\,JB_2,\
\|v\|_{K_z}\le\|J^{-1}v\|_z\le\sqrt d\,\|v\|_{K_z}.
\]
Write $Je_p=s_pe_p$ in an orthonormal eigenbasis with
$s_1\ge\cdots\ge s_d>0$. Let $\Pi_p$ be the orthogonal projection
onto $\operatorname{span}\{e_p,\ldots,e_d\}$. For $p\in[d]$, set
\[
h_p(v):=\frac{\|\Pi_p v\|_z}{s_p}.
\]
Since $s_q\le s_p$ for $q\ge p$, we have
$|\langle v,e_p\rangle_z|/s_p\le h_p(v)\le\|J^{-1}v\|_z$.
In particular, with $B_z:=\sqrt d\,\kappa_z$,
\[
h_p(D_i e_q)\le\sqrt d\,\|D_i e_q\|_{K_z}
\le B_z\|e_q\|_{K_z}\le B_z/s_q.
\]
Decomposing $v$ into $\Pi_pv$ and the first $p-1$ coordinates,
we obtain
\[
\begin{aligned}
h_p(D_iv)
&\le\frac{\|D_i\Pi_pv\|_z}{s_p}
+\sum_{q<p}|\langle v,e_q\rangle_z|\,h_p(D_i e_q)\le\rho_\ell h_p(v)+B_z\sum_{q<p}h_q(v).
\end{aligned}
\]

To absorb the sum over $q<p$, set $\alpha:=1+B_z/\rho_\ell$
and $\|v\|_\alpha:=\max_{p\in[d]}\alpha^{1-p}h_p(v)$.
This is a norm since $h_1(v)=\|v\|_z/s_1$ and each $h_p$ is a seminorm.
For every $p$, we have
\[
\alpha^{1-p}h_p(D_iv)
\le\left(\rho_\ell+B_z\sum_{q<p}\alpha^{q-p}\right)\|v\|_\alpha
\le\left(\rho_\ell+\frac{B_z}{\alpha-1}\right)\|v\|_\alpha
=2\rho_\ell\|v\|_\alpha.
\]
Taking the maximum over $p$ and iterating bounds the product
in this norm by $(2\rho_\ell)^j$.
Since $\rho_\ell\le8KR^2<1\le B_z$, we have $\alpha\ge2$. Thus
\[
\|v\|_\alpha\le\sqrt d\,\|v\|_{K_z},\
\|v\|_{K_z}\le\|J^{-1}v\|_z\le\sum_{p=1}^d h_p(v)
\le 2\alpha^{d-1}\|v\|_\alpha.
\]
Using the first inequality for the input and the second for the output, we obtain
\begin{equation}\label{app:relative-products}
\begin{aligned}
\|D_j\cdots D_1\|_{K_z}
&\le 2\sqrt d\,(2\rho_\ell)^j\alpha^{d-1}\le\sqrt d\,(8\sqrt d\,\kappa_z)^{d-1}(4K\ell^2)^{j-d+1}.
\end{aligned}
\end{equation}
The last inequality uses $2\rho_\ell\alpha=2(\rho_\ell+B_z)\le4B_z$
and $d\ge2$. This proves the bound.
\end{proof}

\begin{proof}[Proof of Lemma~\ref{lem:curvature-tensor}]
Fix $z\in\mathcal L$. We want to prove
$\kappa_z\le\min\{C_d,16N^3\}$ and the bounds on $N$ in
\eqref{app:curvature-gauge}. For $v,w\in\log_z\mathcal L$ and
$0\le t\le1$, we must also show that the Taylor series of
$s\mapsto\mu_t(sv,sw)$ at zero represents this map on $[0,1]$,
contains only odd powers and satisfies \eqref{app:interpolation-tail}.

To bound $\kappa_z$, recall that
$K_z=\operatorname{conv}(\log_z\mathcal L\cup(-\log_z\mathcal L))$.
For $a,b,u\in K_z$, expand each of $a,b,u$ as a convex
combination of signed logarithms. By trilinearity,
$\mathcal R_z(a,b)u$ is a convex combination of vectors
$\pm\mathcal R_z(w,c)v$ with $v,w,c\in\log_z\mathcal L$.
The triangle inequality and $\log_z\mathcal L\subseteq K_z$ imply
\[
\|\mathcal R_z\|_{K_z}
=\sup_{v,w,c\in\log_z\mathcal L}\|\mathcal R_z(w,c)v\|_{K_z}.
\]
We first express $\mathcal R_z(w,c)v$ through cubic coefficients
of geodesic interpolations. We then use the bounds on the terms
of degree greater than $N$ to estimate the cubic coefficients
by Markov's coefficient inequality.

\emph{Step I. Expressing $\mathcal R_z(w,c)v$ through midpoints.}
Fix $v,w,c\in\log_z\mathcal L$ and set $H(v,w):=\mu_{1/2}(v,w)$.
By \eqref{app:interpolation-definition}, $H(sv,sw)$ is the
logarithm at $z$ of the midpoint of $\exp_z(sv)$ and $\exp_z(sw)$.
Lemma~\ref{lem:midpoint-cubic} therefore reads
\[
H(sv,sw)=\frac{s}{2}(v+w)+s^3H_3(v,w)+O(s^4),\
H_3(v,w):=\frac1{12}\mathcal R_z(v,w)(w-v).
\]
By Lemma~\ref{lem:symmetric-model}, the map
$(x,a)\mapsto(x,\exp_x(a))$ is analytic. Its differential at
$(z,0)$ is invertible since $(d\exp_z)_0=I$.
By the analytic inverse function theorem,
$(x,y)\mapsto\log_x(y)$ is analytic near $(z,z)$, so $H$ is
analytic near $(0,0)$. Since the expansion holds in every
direction, it identifies the linear and cubic parts of $H$
and shows that the quadratic part vanishes.

The term $H_3(v,w)$ involves only two vectors. To obtain a term
involving $v,w,c$, we take a second midpoint. Geodesic convexity
keeps both midpoints in $\mathcal L$ for $0\le s\le1$.
We use $\exp_z(sc/2)$ as the other endpoint so that interchanging
$w$ and $c$ preserves the linear term. Set
\[
U(v,w,c):=H(c/2,H(v,w)),\
U_3(v,w,c):=[s^3]U(sv,sw,sc).
\]
Indeed, the linear part of the outer midpoint contributes
\[
\frac12\left(\frac{sc}{2}+H(sv,sw)\right)
=\frac{s}{4}(v+w+c)+\frac{s^3}{2}H_3(v,w)+O(s^4).
\]
In the cubic part of the outer midpoint, using the cubic term
of $H(sv,sw)$ in any factor would produce degree at least
$3+1+1=5$. We therefore substitute only $c/2$ and $(v+w)/2$
into $H_3$ and add the contribution from the linear part.
\[
\begin{aligned}
U_3(v,w,c)=\frac12H_3(v,w)+H_3\left(\frac c2,\frac{v+w}{2}\right)=\frac12H_3(v,w)+\frac1{96}\mathcal R_z(c,v+w)(v+w-c).
\end{aligned}
\]
To isolate $\mathcal R_z(w,c)v$, we interchange $w$ and $c$.
Since $\mathcal R_z(c,v)(v-c)=12H_3(v,c)$ by antisymmetry,
expanding the two cubic coefficients yields
\[
\begin{aligned}
96U_3(v,w,c)
={}&48H_3(v,w)+12H_3(v,c)+12H_3(w,c)+\mathcal R_z(c,v)w+\mathcal R_z(c,w)v,\\
96U_3(v,c,w)
={}&48H_3(v,c)+12H_3(v,w)+12H_3(c,w)+\mathcal R_z(w,v)c+\mathcal R_z(w,c)v.
\end{aligned}
\]
Subtracting the second equality from the first cancels
$12H_3(w,c)=12H_3(c,w)$. By antisymmetry and the first Bianchi
identity in Lemma~\ref{lem:curvature-symmetries}, the four
remaining curvature terms sum to
\[
\underbrace{\mathcal R_z(v,w)c-\mathcal R_z(v,c)w}
_{-\mathcal R_z(w,c)v}
-2\mathcal R_z(w,c)v=-3\mathcal R_z(w,c)v.
\]
The coefficients of $H_3(v,w)$ and $H_3(v,c)$ are $48-12=36$
and $12-48=-36$, respectively. Hence
\[
96\bigl(U_3(v,w,c)-U_3(v,c,w)\bigr)
=36\bigl(H_3(v,w)-H_3(v,c)\bigr)-3\mathcal R_z(w,c)v.
\]
Solving for $\mathcal R_z(w,c)v$, we obtain
\begin{equation}\label{app:curvature-cubic}
\begin{aligned}
\mathcal R_z(w,c)v
={}&12\bigl(H_3(v,w)-H_3(v,c)\bigr)-32\bigl(U_3(v,w,c)-U_3(v,c,w)\bigr).
\end{aligned}
\end{equation}

\emph{Step II. Reducing the cubic estimate to a Taylor remainder.}
Let $\Phi(s)$ denote either $\mu_t(sv,sw)$ for $0\le t\le1$
or $U(sv,sw,sc)$, with arbitrary $v,w,c\in\log_z\mathcal L$.
This includes all four interpolations in \eqref{app:curvature-cubic}.
For $0\le s\le1$, geodesic convexity first ensures that
$\exp_z(sv),\exp_z(sw),\exp_z(sc/2)\in\mathcal L$ and then that
every intermediate point lies in $\mathcal L$. Hence
\[
\Phi(s)\in\log_z\mathcal L\subseteq K_z,\
\|\Phi(s)\|_{K_z}\le1,\ 0\le s\le1.
\]

To use Lemma~\ref{lem:markov-cubic}, we need a polynomial
bounded on $[-1,1]$ whose cubic coefficient we can relate to
$[s^3]\Phi(s)$. We allow a scale $0<\delta\le1$ because
the curvature product bound in Lemma~\ref{lem:curvature-products}
involves the unknown factor $\kappa_z^G$. We will choose $\delta$
in Step V. Set
\[
P(s):=\sum_{m=0}^N\delta^m s^m[u^m]\Phi(u),\
R_N(s):=\Phi(\delta s)-P(s).
\]
By \eqref{app:degree-gauge}, $N$ is odd and $N\ge9$, since
$G\log_2(8192\sqrt d C_d)+\tfrac12\log_2d+3\ge17$.
In particular,
\[
[s^3]P(s)=\delta^3[s^3]\Phi(s),\
\|P(s)\|_{K_z}\le1+\|R_N(s)\|_{K_z},\ 0\le s\le1.
\]

Suppose for the moment that the Taylor series of $\Phi$ agrees
with $\Phi$ on $[0,1]$, contains only odd powers, and satisfies
\[
\|[s^{N+2+2i}]\Phi(\delta s)\|_{K_z}\le2^{-7-8i},\
i=0,1,\ldots.
\]
Since $N$ is odd, the remainder would be
\[
R_N(s)=\sum_{i\ge0}s^{N+2+2i}[u^{N+2+2i}]\Phi(\delta u),\
0\le s\le1.
\]
Taking norms and using $|s|^{N+2+2i}\le1$, we would obtain
\[
\begin{aligned}
\sup_{0\le s\le1}\|R_N(s)\|_{K_z}\le\sum_{i\ge0}2^{-7-8i}=\frac2{255},\ 
\max_{|s|\le1}\|P(s)\|_{K_z}=\max_{0\le s\le1}\|P(s)\|_{K_z}
\le1+\frac2{255}\le\frac{128}{127},
\end{aligned}
\]
where the equality in the second line uses oddness of $P$.
Lemma~\ref{lem:markov-cubic} with $p=P$, $n=N$ and
$V=(T_z\mathcal M,\|\cdot\|_{K_z})$ would then imply
\[
\delta^3\|[s^3]\Phi(s)\|_{K_z}
=\|[s^3]P(s)\|_{K_z}
\le\frac{128}{127}\frac{N(N^2-1)}6.
\]
Substituting this estimate for both $H_3$ terms and both $U_3$
terms in \eqref{app:curvature-cubic} and taking the supremum
over $v,w,c\in\log_z\mathcal L$ would yield
\[
\delta^3\|\mathcal R_z\|_{K_z}
\le(2\cdot12+2\cdot32)\frac{128}{127}\frac{N(N^2-1)}6
<16N^3.
\]
We next prove the three assertions about the Taylor series
for a suitable $\delta$ and then show that $\delta=1$.

\emph{Step III. Expressing the higher coefficients as Lie polynomials.}
To bound the odd coefficients of $\Phi$ by
Lemma~\ref{lem:curvature-products},
we need products of operators of the form
$u\mapsto\mathcal R_z(a,u)b$. By Lemma~\ref{lem:symmetric-model}(ii),
\[
\mathcal R_z(a,u)b=[b,[a,u]],\ a,b,u\in T_z\mathcal M.
\]
Thus we seek an expansion of $\Phi$ in nested Lie brackets.
The Baker--Campbell--Hausdorff formula provides such an expansion
once we write the interpolation as a group logarithm.

Use Lemma~\ref{lem:symmetric-model}(i) on the connected component
of $z$. Take $|s|$ small enough that the points and segments
below lie in the same normal neighborhood of the lift of $z$.
In this local model,
$e^{sv}=\exp_{\mathsf G}(sv)$ is an isometry with
$e^{sv}(z)=\exp_z(sv)$. Its inverse sends the two endpoints
$\exp_z(sv)$ and $\exp_z(sw)$ to $z$ and $\exp_z(b)$, where $b:=\log_z\bigl(e^{-sv}(\exp_z(sw))\bigr)$.

The image of the minimizing segment is therefore
$t\mapsto\exp_z(tb)$. Mapping it back by $e^{sv}$, we obtain
\[
\exp_z(\mu_t(sv,sw))=e^{sv}(\exp_z(tb)).
\]
Recall from Lemma~\ref{lem:reflection-product} that
$\mathcal C_z(\exp_z(u))=e^{2u}$ and
$\mathcal C_z(e^u(p))=e^u\mathcal C_z(p)e^u$. Hence
\[
\begin{aligned}
e^{2b}=\mathcal C_z\bigl(e^{-sv}(\exp_z(sw))\bigr)
=e^{-sv}e^{2sw}e^{-sv},\ e^{2\mu_t(sv,sw)}=\mathcal C_z\bigl(e^{sv}(\exp_z(tb))\bigr)
=e^{sv}e^{2tb}e^{sv}.
\end{aligned}
\]
Both products are near the identity for small $|s|$.
Taking the local group logarithm and writing $Z(s)$ for $2b$,
we obtain
\begin{equation}\label{app:cartan-mean}
\begin{aligned}
Z(s):=\log_{\mathsf G}(e^{-sv}e^{2sw}e^{-sv})=2b,\ 2\mu_t(sv,sw)&=\log_{\mathsf G}(e^{sv}e^{tZ(s)}e^{sv}).
\end{aligned}
\end{equation}
Replacing $s$ by $-s$ inverts the first product, so $Z(-s)=-Z(s)$.
The second product is then inverted as well. Thus
$\mu_t(-sv,-sw)=-\mu_t(sv,sw)$. The identities in
\eqref{app:cartan-mean} hold for any two sufficiently small
inputs, in particular for $sc/2$ and $H(sv,sw)$. Hence
\[
U(-sv,-sw,-sc)=H(-sc/2,-H(sv,sw))=-U(sv,sw,sc).
\]
Both Taylor series contain only odd powers.

By Lemma~\ref{lem:bch}, expanding the two group logarithms in
\eqref{app:cartan-mean} two factors at a time expresses
$[s^m]\Phi(s)$ as a homogeneous Lie polynomial of degree $m$.
Indeed, the inputs $sv,sw,sc$ contribute one power of $s$
per factor. For $U$, we use \eqref{app:cartan-mean} with $t=1/2$
twice, substituting the series for $H(sv,sw)$ into the second
input of $H(sc/2,H(sv,sw))$.

To estimate $[s^m]\Phi(s)$, we separate the scalar coefficients
of the Lie polynomial from the tangent vectors obtained by
evaluating its brackets. To compute the scalar coefficients,
we treat $v,w,c$ as noncommuting formal variables and expand
every bracket by $[X,Y]=XY-YX$. For example,
\[
[v,[w,c]]=v(wc-cw)-(wc-cw)v
=vwc-vcw-wcv+cwv.
\]
The products $vwc$ and $vcw$ are distinct because the order
of the factors matters. Their coefficients in this expansion
are $1$ and $-1$, respectively.

In general, write $W=a_m\cdots a_1,\ a_i\in\{v,w,c\},\ 1\le i\le m,\ |W|:=m$. Here $|W|$ counts the factors, including repetitions.
Let $c_W$ be the scalar coefficient of $W$ after expanding
all brackets in $[s^m]\Phi(s)$ and collecting identical ordered
products. By Lemma~\ref{lem:bch-associative}, the same coefficients
occur when we expand the exponentials and logarithms in
\eqref{app:cartan-mean} as formal series.

To recover the Lie polynomial from the coefficients $c_W$,
recall the recursion in Lemma~\ref{lem:dynkin-specht-wever},
\[
D(a_1):=a_1,\
D(a_i\cdots a_1):=[a_i,D(a_{i-1}\cdots a_1)],\ 2\le i\le m.
\]
We evaluate these brackets at the original tangent vectors
$v,w,c$. For instance, if $W=vwc$, then $a_1=c$, $a_2=w$ and
$a_3=v$, so Lemma~\ref{lem:symmetric-model}(ii) implies
\[
D(c)=c,\ D(wc)=[w,c],\
D(vwc)=[v,[w,c]]=\mathcal R_z(w,c)v.
\]
For $m=2j+1$, the recursion starts with $a_1\in T_z\mathcal M$
and uses $j$ pairs of brackets. Since
$[b,[a,u]]=\mathcal R_z(a,u)b\in T_z\mathcal M$ for tangent
vectors $a,b,u$, we have $D(W)\in T_z\mathcal M$.
Lemma~\ref{lem:dynkin-specht-wever} and the triangle inequality
therefore imply
\[
\begin{aligned}
[s^m]\Phi(s)=\frac1m\sum_{|W|=m}c_W D(W),\ \|[s^m]\Phi(s)\|_{K_z}
\le\frac1m
\left(\sum_{|W|=m}|c_W|\right)
\max_{|W|=m}\|D(W)\|_{K_z}.
\end{aligned}
\]
We first bound the sum of the absolute coefficients. In Step IV
we bound the maximum over the corresponding nested brackets.

To estimate $\sum_{|W|=m}|c_W|$ for all $m$ at once, assign
weight $16^{-m}$ to every ordered product of $m$ factors.
For a formal series $\sum_W c_W W$, define
\[
\left\|\sum_W c_W W\right\|
:=\sum_W|c_W|16^{-|W|}
=\sum_{m\ge0}16^{-m}\sum_{|W|=m}|c_W|.
\]
The unsubscripted norm here measures the scalar coefficients
of a formal series. The norms $\|\cdot\|_z$ and $\|\cdot\|_{K_z}$
act on tangent vectors. As formal series, $v,w,c$ each have
a single nonzero coefficient, equal to $1$ at degree one. Thus $\|v\|=\|w\|=\|c\|=1\cdot16^{-1}=\frac1{16},\
\|c/2\|=\frac1{32}$. The weight $1/16$ ensures that $2\|X\|+\|Y\|<1$ for the
logarithms $\log(e^Xe^Ye^X)$ below, as required by
Lemma~\ref{lem:magnus-bound}.

The series of finite norm form a complete space since their
coefficients belong to a weighted $\ell^1$ space.
The empty product is the multiplicative identity. For
$X=\sum_W x_W W$ and $Y=\sum_W y_W W$, the coefficient of $W$
in $XY$ is $\sum_{W_1W_2=W}x_{W_1}y_{W_2}$. Since
$|W_1W_2|=|W_1|+|W_2|$, we have
\[
\begin{aligned}
\|XY\|=\sum_W16^{-|W|}
\left|\sum_{W_1W_2=W}x_{W_1}y_{W_2}\right|\le\sum_{W_1,W_2}|x_{W_1}|16^{-|W_1|}
|y_{W_2}|16^{-|W_2|}
=\|X\|\|Y\|.
\end{aligned}
\]
Thus the hypotheses on the algebra in
Lemma~\ref{lem:magnus-bound} hold.

Let $X,Y$ have zero constant term and set $x:=2\|X\|+\|Y\|$.
For $x<1$, Lemma~\ref{lem:magnus-bound} implies
\[
\left\|[u^k]\log(e^{uX}e^{uY}e^{uX})\right\|
\le\frac{x^k}{k},\ k\ge1.
\]
Since the coefficient of $u^k$ contains $k$ factors from
$\{X,Y\}$, each with zero constant term, only $k\le m$ can
contribute to a product of degree $m$ in $v,w,c$.
Summing the absolutely convergent series at $u=1$ yields
\begin{equation}\label{app:word-weights}
\|\log(e^Xe^Ye^X)\|
\le\sum_{k\ge1}\frac{x^k}{k}\le\frac{x}{1-x}.
\end{equation}

For the following coefficient estimates, we set $s=1$ in the
formal series in \eqref{app:cartan-mean}. We will verify in
Step IV that the Taylor series of the geometric interpolation
converges to $\Phi(s)$ on $[0,1]$.

For the first logarithm, $X=-v$ and $Y=2w$. Hence
\[
x=2\|v\|+2\|w\|=\frac2{16}+\frac2{16}=\frac14,\
\|Z(1)\|\le\frac{1/4}{1-1/4}=\frac13.
\]
For the second logarithm, $X=v$ and $Y=tZ(1)$, so $x=2\|v\|+t\|Z(1)\|
\le\frac18+\frac t3\le\frac{11}{24}$.

For $H(v,w)$, we have $t=1/2$, so $x\le1/8+1/6=7/24$.
Dividing the bound in \eqref{app:word-weights} by $2$ as
required by \eqref{app:cartan-mean}, we obtain
\[
\begin{aligned}
\|\mu_t(v,w)\|&\le\frac12\frac{11/24}{1-11/24}=\frac{11}{26},\ 
\|H(v,w)\|&\le\frac12\frac{7/24}{1-7/24}=\frac7{34}<\frac7{32}.
\end{aligned}
\]
For the outer midpoint $U(v,w,c)=H(c/2,H(v,w))$, the first
logarithm has $X=-c/2$ and $Y=2H(v,w)$. Thus
\[
\begin{aligned}
x=2\|c/2\|+2\|H(v,w)\|
\le\frac2{32}+\frac{14}{32}=\frac12,\ \left\|\log(e^{-c/2}e^{2H(v,w)}e^{-c/2})\right\|
\le\frac{1/2}{1-1/2}=1.
\end{aligned}
\]
In the second logarithm, $X=c/2$ and $Y$ is half the first
logarithm since $t=1/2$. Hence
\[
x\le\frac2{32}+\frac12=\frac9{16},\
\|U(v,w,c)\|\le\frac12\frac{9/16}{1-9/16}=\frac9{14}.
\]
For both choices of $\Phi$, the weighted sum of absolute
coefficients is therefore less than one. Keeping only the
terms of degree $m$, we obtain
\[
16^{-m}\sum_{|W|=m}|c_W|
\le\sum_W|c_W|16^{-|W|}<1,\
\sum_{|W|=m}|c_W|\le16^m.
\]

\emph{Step IV. Bounding the Taylor coefficients in the $K_z$-norm.}
We now bound $\max_{|W|=2j+1}\|D(W)\|_{K_z}$.
Fix an ordered product $W=a_{2j+1}\cdots a_1$ and interpret
each $a_i$ as the corresponding tangent vector in $\{v,w,c\}$.
Grouping the brackets in $D(W)$ in pairs, we define
\[
D_i u:=[a_{2i+1},[a_{2i},u]]
=\mathcal R_z(a_{2i},u)a_{2i+1},\
u\in T_z\mathcal M,\ 1\le i\le j.
\]
The equality follows from Lemma~\ref{lem:symmetric-model}(ii).
Starting from $D(a_1)=a_1$, the recursion in Step III yields $D(a_{2i+1}\cdots a_1)=D_i D(a_{2i-1}\cdots a_1),\
D(W)=D_j\cdots D_1a_1$.

Each $a_i$ lies in $\log_z\mathcal L\subseteq K_z$ and satisfies
$\|a_i\|_z\le2R$. For $j\ge G=d-1$, Lemma~\ref{lem:curvature-products}
with $v_i=a_{2i}$, $w_i=a_{2i+1}$ and $\ell=2R$ implies
\[
\|D(W)\|_{K_z}
\le\|D_j\cdots D_1\|_{K_z}\|a_1\|_{K_z}
\le\sqrt d(32\sqrt d\kappa_z)^G(16KR^2)^{j-G}.
\]
Substituting this bound and the sum of absolute coefficients
from Step III into the expression for $[s^{2j+1}]\Phi(s)$, we obtain
\[
\begin{aligned}
\|[s^{2j+1}]\Phi(s)\|_{K_z}
&\le\frac1{2j+1}\left(\sum_{|W|=2j+1}|c_W|\right)
\max_{|W|=2j+1}\|D(W)\|_{K_z}\le16^{2j+1}\sqrt d(32\sqrt d\kappa_z)^G(16KR^2)^{j-G}\\
&=16\sqrt d(8192\sqrt d\kappa_z)^G(4096KR^2)^{j-G}\le16\sqrt d(8192\sqrt d\kappa_z)^G2^{-8(j-G)}.
\end{aligned}
\]
Here $16^{2j+1}=16\cdot256^G\cdot256^{j-G}$ and
$4096KR^2\le4096/1024^2=2^{-8}$.

After multiplication by $|s|^{2j+1}$, successive upper bounds
form a geometric sequence with ratio $|s|^2/256$. Thus the
Taylor series converges for $|s|<16$. To identify its sum
on $[0,1]$, we verify that $\Phi$ is analytic there.

For any $x,y\in\mathcal L$, the minimizing segment is unique
and $d_g(x,y)\sqrt K\le2R\sqrt K<\pi$.
By Lemma~\ref{lem:distance-comparison},
$(d\exp_x)_{\log_x(y)}$ is invertible, so
Lemma~\ref{lem:cut-radius} ensures that the minimizing
logarithm is smooth near $(x,y)$. In the analytic charts of
Lemma~\ref{lem:symmetric-model}, the differential of
$(x,a)\mapsto(x,\exp_x(a))$ at $(x,\log_x(y))$ is block
triangular with invertible diagonal blocks $I$ and
$(d\exp_x)_{\log_x(y)}$. Its local inverse
$(x,y)\mapsto(x,\log_x(y))$ is therefore analytic.

All intermediate points in Step II lie in $\mathcal L$ for
$0\le s\le1$. Hence \eqref{app:interpolation-definition} and
the definition of $U$ express $\Phi$ locally as a composition
of analytic maps at every such $s$. Since the Taylor series
agrees with $\Phi$ near zero, the real analytic identity theorem
extends the equality to $[0,1]$.

\emph{Step V. Choosing $\delta$ and bounding the terms beyond degree $N$.}
The bound in Step IV contains $\kappa_z^G$, whereas the degree
$N=N(C_d)$ depends on $C_d$. To replace $\kappa_z^G$ by $C_d^G$
without assuming $\kappa_z\le C_d$, observe that for $m\ge3G$,
\[
[s^m]\Phi(\delta s)=\delta^m[s^m]\Phi(s),\
\delta^m\kappa_z^G\le(\delta^3\kappa_z)^G.
\]
We therefore choose the largest $\delta\le1$ for which
$\delta^3\kappa_z\le C_d$, namely
\[
\delta:=\min\{1,(C_d/\kappa_z)^{1/3}\},\
\delta^3\kappa_z=\min\{\kappa_z,C_d\}.
\]
Set $h:=\log_2(8192\sqrt d C_d)$. Since $h\ge13$,
\eqref{app:degree-gauge} implies $N\ge2G+Gh/4+1>3G$.
Thus every omitted odd degree $2j+1=N+2+2i$, $i\ge0$,
satisfies $2j+1\ge3G$ and $j\ge G$. By Step IV,
\[
\begin{aligned}
\|[s^{N+2+2i}]\Phi(\delta s)\|_{K_z}
&\le16\sqrt d(8192\sqrt d)^G
\delta^{2j+1}\kappa_z^G2^{-8(j-G)}\\
&\le2^{4+\frac12\log_2d+Gh-8(j-G)}.
\end{aligned}
\]

Each increase of $i$ by one decreases the exponent by eight.
Thus it suffices to make the exponent at the first omitted
degree $N+2$ at most $-7$. Since $j=(N-1)/2+1+i$, we need
\[
\begin{aligned}
4+\tfrac12\log_2d+Gh
-8\left(\frac{N-1}{2}+1-G\right)\le-7
\Longleftrightarrow\
8\left(\frac{N-1}{2}-G\right)\ge Gh+\tfrac12\log_2d+3.
\end{aligned}
\]
This is why \eqref{app:degree-gauge} sets $\frac{N-1}{2}-G
=\lceil\frac{Gh+\tfrac12\log_2d+3}{8}\rceil$.
Thus, $\|[s^{N+2+2i}]\Phi(\delta s)\|_{K_z}\le2^{-7-8i},\
i=0,1,\ldots$.

Together with oddness from Step III and convergence to $\Phi$
from Step IV, this verifies all the conditions in Step II.
The remainder and cubic estimates there now imply
\[
\sup_{0\le s\le1}\|R_N(s)\|_{K_z}\le\frac2{255},\
\delta^3\|\mathcal R_z\|_{K_z}<16N^3.
\]

\emph{Step VI. Bounding $N$ and proving that $\delta=1$.}
If $\kappa_z>C_d\ge1$, then $\|\mathcal R_z\|_{K_z}=\kappa_z$
and Step V would imply
$C_d=\delta^3\|\mathcal R_z\|_{K_z}<16N^3$.
Thus for $d\ge3$, it suffices to show that
$16N^3\le432d^3L^3=C_d$, or equivalently $N\le3dL$.

For $d\ge3$, the definition $L=\lceil\log_2(4d)\rceil$
implies $L\ge4$ and $\log_2d\le L-2$. Also $\log_2 L\le L/2$
since $x/2-\log_2 x$ vanishes at $4$ and is increasing for
$x\ge4$. Substituting $C_d=432d^3L^3$ into $h$, we obtain
\[
\begin{aligned}
h=13+\log_2 432+\tfrac72\log_2d+3\log_2L\le13+9+\tfrac72(L-2)+\tfrac32L=15+5L.
\end{aligned}
\]
Using $\lceil x\rceil\le x+1$ in \eqref{app:degree-gauge}
and $h=13+\tfrac12\log_2d+\log_2 C_d$, we obtain
\[
\begin{aligned}
N\le2(d-1)+3+\frac{(d-1)h+\tfrac12\log_2d+3}{4}=d\left(2+\frac h4\right)-\frac{6+\log_2 C_d}{4}
\le\frac{d(23+5L)}4.
\end{aligned}
\]
Therefore
\[
\frac{N}{dL}\le\frac54+\frac{23}{4L}
\le\begin{cases}
5/4+23/16<3,&L=4,\\
5/4+23/20=2.4,&L\ge5.
\end{cases}
\]
Since $d\ge5$ implies $L\ge5$, both upper bounds on $N$ follow.
In particular, $16N^3\le C_d$, so $\kappa_z\le C_d$ and
$\delta=1$ for $d\ge3$.

For $d=2$, we have $G=1$, $L=3$, $C_d=1$ and $h=13.5$.
Thus \eqref{app:degree-gauge} yields
$N=2(1+\lceil17/8\rceil)+1=9\le3dL$.
By Lemma~\ref{lem:surface-curvature}, for $a,b,c\in K_z$, $\mathcal R_z(a,b)c
=k_z\bigl(\langle b,c\rangle_z a-\langle a,c\rangle_z b\bigr)$. Since $|k_z|\le K$ and every vector in $K_z$ has a Riemannian
norm at most $2R$, the Cauchy-Schwarz inequality implies
\[
\begin{aligned}
\|\mathcal R_z(a,b)c\|_{K_z}
&\le K\bigl(|\langle b,c\rangle_z|\|a\|_{K_z}
+|\langle a,c\rangle_z|\|b\|_{K_z}\bigr)\le 2K(2R)^2=8KR^2<1.
\end{aligned}
\]
Taking the supremum over $a,b,c\in K_z$ yields
$\kappa_z=1=C_d$, so again $\delta=1$.

With $\delta=1$, the curvature bound in Step V becomes
$\|\mathcal R_z\|_{K_z}<16N^3$. Since $16N^3\ge1$, we have
\[
\kappa_z=\max\{1,\|\mathcal R_z\|_{K_z}\}
\le\min\{C_d,16N^3\}.
\]
Finally, setting $\delta=1$ and $\Phi(s)=\mu_t(sv,sw)$ in the
coefficient bound of Step V proves \eqref{app:interpolation-tail}
for all $v,w\in\log_z\mathcal L$, $0\le t\le1$ and $i\ge0$.
\end{proof}

In Lemmas~\ref{lem:distance-hessian}(ii) and~\ref{lem:extended-ray-taylor}
we will estimate $P(t)-tP(1)$ for an even polynomial $P$.
We first show how this controls both $P(1)$ and $P(t)$.

\begin{proof}[Proof of Lemma~\ref{lem:even-polynomial}]
Our goal is to prove $\|P(1)\|\le4DM_0,\
\|P(t)\|\le3D^2M_0t^2,\ 0\le t\le1$.

To see how the two bounds are related, recall that
$\|P(t)-tP(1)\|\le M_0$ for $0\le t\le1$. Hence
\[
t\|P(1)\|
=\|P(t)-[P(t)-tP(1)]\|
\le\|P(t)\|+M_0.
\]
Choosing $t=1/D$ makes $D^2t^2=1$. Thus the second inequality
would imply $\|P(1/D)\|\le3M_0$ and consequently
$\|P(1)\|/D\le4M_0$. It suffices to prove the second inequality.

\emph{Step I. Reducing the quadratic bound to a derivative bound.}
Since $P$ is even, only even powers of $t$ occur in $P(t)$.
Thus there is a polynomial $Q$ such that
\[
P(t)=Q(t^2),\ Q(0)=P(0)=0,\
\deg Q\le\lfloor D/2\rfloor.
\]
For a vector-valued polynomial $H$, write
$\|H\|_\infty:=\max_{0\le x\le1}\|H(x)\|$.
By the fundamental theorem of calculus, for $0\le t\le1$,
\[
\begin{aligned}
\|P(t)\|=\|Q(t^2)-Q(0)\|
=\left\|\int_0^{t^2}Q'(x)\ dx\right\|\le\int_0^{t^2}\|Q'(x)\|\ dx
\le t^2\|Q'\|_\infty.
\end{aligned}
\]
It therefore suffices to prove $\|Q'\|_\infty\le3D^2M_0$.

\emph{Step II. Eliminating $tP(1)$ and bounding $\|Q'\|_\infty$.}
To use Lemma~\ref{lem:markov-inequality} directly on $Q$,
we would need a bound on $\|Q\|_\infty$.
The hypothesis bounds $\|Q(t^2)-tP(1)\|$, where $P(1)$
is still unknown. At $t/2$, the linear term is $(t/2)P(1)$.
Multiplying by two and subtracting cancels $tP(1)$, since
\[
\begin{aligned}
[P(t)-tP(1)]-2[P(t/2)-(t/2)P(1)]=P(t)-2P(t/2)
=Q(t^2)-2Q(t^2/4).
\end{aligned}
\]
Accordingly, define $S(x):=Q(x)-2Q(x/4)$.
Since $t,t/2\in[0,1]$, the hypothesis at these two points
and the triangle inequality imply
\[
\begin{aligned}
\|S(t^2)\|\le\|P(t)-tP(1)\|+2\|P(t/2)-(t/2)P(1)\|\le M_0+2M_0=3M_0.
\end{aligned}
\]
As $t^2$ ranges over $[0,1]$, we obtain $\|S\|_\infty\le3M_0$.

We now bound $\|S'\|_\infty$ by Markov's inequality.
To see why this suffices to control $\|Q'\|_\infty$, recall
that $S(x)=Q(x)-2Q(x/4)$. By the chain rule, we have $S'(x)=Q'(x)-2\cdot\frac14 Q'(x/4)
=Q'(x)-\frac12 Q'(x/4)$. Since $\frac x4\in[0,1]$ whenever $x\in[0,1]$, we have $\|Q'(x)\|
\le\|S'(x)\|+\frac12\|Q'(\frac x4)\|
\le\|S'\|_\infty+\frac12\|Q'\|_\infty$. Taking the maximum over $x\in[0,1]$ and subtracting
$\frac{\|Q'\|_\infty}{2}$ from both sides, we obtain $\frac{\|Q'\|_\infty}{2}\le\|S'\|_\infty$.

Both $Q(x)$ and $Q(x/4)$ have degree at most $\lfloor D/2\rfloor$,
so the same holds for $S$. Since $D\ge2$,
Lemma~\ref{lem:markov-inequality} with $p=S$,
$n=\lfloor D/2\rfloor$ and $[a,b]=[0,1]$ implies
\[
\begin{aligned}
\|Q'\|_\infty\le2\|S'\|_\infty
\le4\lfloor D/2\rfloor^2\|S\|_\infty\le4\left(\frac D2\right)^2\cdot3M_0
=3D^2M_0.
\end{aligned}
\]
\emph{Step III. Establishing both bounds in \eqref{app:even-gauge}.}
Substituting the derivative bound from Step II into Step I,
we obtain $\|P(t)\|\le t^2\|Q'\|_\infty\le3D^2M_0t^2,\
0\le t\le1$. Since $D\ge2$, we may set $t=1/D$ in
$t\|P(1)\|\le\|P(t)\|+M_0$. Substituting the quadratic
bound at this point, we obtain
\[
\frac1D\|P(1)\|
\le\|P(1/D)\|+M_0
\le3D^2M_0\left(\frac1D\right)^2+M_0
=4M_0.
\]
Multiplying by $D$ proves $\|P(1)\|\le4DM_0$.
\end{proof}

\emph{An estimate for $(\psi(T)-I)w$.}
Let $T:V\to V$ be self-adjoint on a finite-dimensional real
inner product space $V$, and let $I$ be the identity on $V$.
Write $\|\cdot\|$ for any norm on $V$ and its induced operator
norm. Suppose $\delta:=\|T\|<\pi^2$. For every $w\in V$,
our goal is to prove
\[
\|(\psi(T)-I)w\|\le\frac{\|Tw\|}{3(1-\delta/\pi^2)}.
\]

If $\delta=0$, then $T=0$ and $\psi(T)=I$ since $\psi(0)=1$,
so both sides vanish.
Suppose $0<\delta<\pi^2$. For every eigenpair $(\xi,v)$ of $T$, $|\xi|\|v\|=\|Tv\|\le\delta\|v\|$. Since $v\ne0$, we have $|\xi|\le\delta<\pi^2$.
Thus the series in \eqref{app:cotangent-series} converges
absolutely in the induced operator norm by
Lemma~\ref{lem:cotangent-operator}. For $m\ge1$, set $u_m:=\left[\left(I-\frac{T}{\pi^2m^2}\right)^{-1}-I\right]w$. Subtracting $I$ from \eqref{app:cotangent-series} and evaluating
both sides at $w$, we obtain
\[
(\psi(T)-I)w=-2\sum_{m\ge1}u_m,\
\|(\psi(T)-I)w\|\le2\sum_{m\ge1}\|u_m\|.
\]

To express $u_m$ in terms of $Tw$, multiply its defining
identity by $\pi^2m^2I-T$. Since
$\pi^2m^2I-T=\pi^2m^2(I-T/(\pi^2m^2))$, we have
\[
(\pi^2m^2I-T)u_m
=\pi^2m^2w-(\pi^2m^2I-T)w=Tw.
\]
Rearranging and using $\|Tu_m\|\le\delta\|u_m\|$, we obtain
\[
\pi^2m^2\|u_m\|=\|Tu_m+Tw\|
\le\delta\|u_m\|+\|Tw\|.
\]
Since $\pi^2m^2-\delta\ge\pi^2-\delta>0$, it follows that $\|u_m\|\le\frac{\|Tw\|}{\pi^2m^2-\delta}$. To sum these bounds, take $V=\mathbb R$ and $T=\delta I$
in \eqref{app:cotangent-series}. Since $\psi(\delta I)=\psi(\delta)I$,
\[
\begin{aligned}
1-\psi(\delta)=2\sum_{m\ge1}
\left[\left(1-\frac{\delta}{\pi^2m^2}\right)^{-1}-1\right]=2\delta\sum_{m\ge1}\frac1{\pi^2m^2-\delta}.
\end{aligned}
\]
Dividing by $\delta>0$ identifies the scalar sum.
By \eqref{app:cot-small} in Lemma~\ref{lem:cotangent-bound} with $s=\delta$, we have 
$1-\psi(\delta)\le\delta/[3(1-\delta/\pi^2)]$.
Substituting the bound on $\|u_m\|$ into
$\|(\psi(T)-I)w\|\le2\sum_{m\ge1}\|u_m\|$, we conclude that
\begin{equation}\label{app:psi-induced-estimate}
\begin{aligned}
\|(\psi(T)-I)w\|\le2\sum_{m\ge1}\frac{\|Tw\|}{\pi^2m^2-\delta}=\frac{1-\psi(\delta)}{\delta}\|Tw\|
\le\frac{\|Tw\|}{3(1-\delta/\pi^2)}.
\end{aligned}
\end{equation}

\begin{proof}[Proof of Lemma~\ref{lem:distance-hessian} \textup{(ii)}]
Fix $z,y\in\mathcal L$ and set $a=\log_z(y)$.
Our goal is to bound the $K_z$-norm of the Hessian of
$d_g(\cdot,y)^2/2$ at $z$ by $2C_d$ and to prove
\eqref{app:jacobi-gauge}, namely
\[
\begin{aligned}
\|\psi(T_a)\|_{K_z}&\le\min\{11N^3,2C_d\},\ \|\psi(t^2T_a)-t\psi(T_a)\|_{K_z}&\le2.05N^2,\ 0\le t\le1.
\end{aligned}
\]
By the Hessian formula in Lemma~\ref{lem:distance-hessian} \textup{(i)}, the first inequality also bounds the Hessian
once we verify that $d_g(z,y)\sqrt K<\pi$ and that the minimizing
logarithm is smooth near $(z,y)$. Any two points of $\mathcal L$ are joined by a unique
minimizing geodesic of length at most $2R$. Since $2R\sqrt K<\pi$,
the lower bound in Lemma~\ref{lem:distance-comparison} is positive
on every nonzero vector. Thus the differential of the exponential
map at the initial velocity is invertible.
By Lemma~\ref{lem:cut-radius}, the minimizing logarithm is smooth
near each such pair. In particular, \eqref{app:endpoint-jacobi} implies $\operatorname{Hess}_z\left(\tfrac12 d_g(z,y)^2\right)=\psi(T_a)$.

We start with the second inequality because we can express
$\psi(t^2T_a)-t\psi(T_a)$ as the derivative of $\mu_t$ in its
first argument at $(0,a)$. The estimates for the Taylor coefficients
of $\mu_t$ in Lemma~\ref{lem:curvature-tensor} will then allow us
to bound both operators.

\emph{Step I. Expressing $\psi(t^2T_a)-t\psi(T_a)$ as a derivative.}
Fix $t\in[0,1]$ and $w\in T_z\mathcal M$.
By trilinearity of $\mathcal R_z$, we have $T_{ta}w=\mathcal R_z(w,ta)ta=t^2\mathcal R_z(w,a)a=t^2T_aw$.

Thus the two operators in the second inequality correspond
in \eqref{app:endpoint-jacobi} to the endpoints $\exp_z(ta)$
and $y$. To differentiate both logarithms along the same curve,
let
\[
x(\rho):=\exp_z(\rho w),\
q(\rho):=\exp_z(\mu_t(\rho w,a))
\]
for $\rho$ near zero. By \eqref{app:interpolation-definition},
\[
q(\rho)=\exp_{x(\rho)}\bigl(t\log_{x(\rho)}(y)\bigr),\
q(0)=\exp_z(ta)\in\mathcal L.
\]
Since $q(\rho)$ lies at fraction $t$ along the minimizing geodesic
from $x(\rho)$ to $y$, we have
\[
\log_{x(\rho)}(q(\rho))=t\log_{x(\rho)}(y).
\]
Both logarithms take values in $T_{x(\rho)}\mathcal M$.
We differentiate this identity covariantly along $x$ at
$\rho=0$. Since $x'(0)=w$ and $y$ is fixed, the chain rule reads
\[
\underbrace{\nabla_w\log_z(q(0))}_{\text{base point}}
+\underbrace{(d\log_z)_{q(0)}q'(0)}_{\text{endpoint}}
=t\nabla_w\log_z(y).
\]
By \eqref{app:endpoint-jacobi} at $(z,q(0))$ and $(z,y)$,
\[
\nabla_w\log_z(q(0))=-\psi(t^2T_a)w,\
\nabla_w\log_z(y)=-\psi(T_a)w.
\]
For the endpoint term, recall that $\mu_t(0,a)=ta$ and
$(d\log_z)_{\exp_z(ta)}(d\exp_z)_{ta}=I$ since $\log_z$ and
$\exp_z$ are local inverses. Differentiating the definition
of $q(\rho)$, we obtain
\[
\begin{aligned}
(d\log_z)_{q(0)}q'(0)=(d\log_z)_{\exp_z(ta)}(d\exp_z)_{ta}
\left.\partial_\rho\mu_t(\rho w,a)\right|_{\rho=0}=\left.\partial_\rho\mu_t(\rho w,a)\right|_{\rho=0}.
\end{aligned}
\]
Substituting into the chain rule, we have
\[
-\psi(t^2T_a)w+
\left.\partial_\rho\mu_t(\rho w,a)\right|_{\rho=0}
=-t\psi(T_a)w.
\]
Rearranging, we obtain
\begin{equation}\label{app:mean-derivative}
\left.\partial_\rho\mu_t(\rho w,a)\right|_{\rho=0}
=\bigl(\psi(t^2T_a)-t\psi(T_a)\bigr)w.
\end{equation}

\emph{Step II. Separating the Taylor polynomial and the remainder.}
To use \eqref{app:interpolation-tail}, we need both inputs of
$\mu_t$ before scaling to lie in $\log_z\mathcal L$.
It suffices to consider $w\in\log_z\mathcal L$ in
\eqref{app:mean-derivative}. Indeed, for any linear operator
$D:T_z\mathcal M\to T_z\mathcal M$,
\[
\|D\|_{K_z}
=\sup_{w\in K_z}\|Dw\|_{K_z}
=\sup_{w\in\log_z\mathcal L}\|Dw\|_{K_z},
\]
because $w\mapsto\|Dw\|_{K_z}$ is convex and even and
$K_z=\operatorname{conv}(\log_z\mathcal L\cup(-\log_z\mathcal L))$.

Fix $w\in\log_z\mathcal L$. For $0\le\rho\le1$, geodesic
convexity implies $\rho w\in\log_z\mathcal L$. Hence
\eqref{app:interpolation-tail} with inputs $\rho w,a$ bounds
the coefficients of $s\mapsto\mu_t(s\rho w,sa)$ beyond degree $N$.
We need the derivatives of these coefficients at $\rho=0$.
In Step III we will use Markov's inequality to estimate these
derivatives from bounds that hold for all $\rho\in[0,1]$.

To identify the powers of $s$ in the derivative, replace $w$
by $sw$ and $y$ by $\exp_z(sa)$ in \eqref{app:mean-derivative}
for $0\le s\le1$. The geodesic from $z$ to $y$ lies in
$\mathcal L$, so $\exp_z(sa)\in\mathcal L$ and
$\log_z(\exp_z(sa))=sa$. Using $T_{sa}=s^2T_a$ and factoring
out $s$ from $sw$, we obtain
\[
\left.\partial_\rho\mu_t(s\rho w,sa)\right|_{\rho=0}
=s\bigl(\psi(s^2t^2T_a)-t\psi(s^2T_a)\bigr)w.
\]

To expand the right-hand side in $s$, recall that $T_a$ is
self-adjoint by Lemma~\ref{lem:curvature-symmetries}.
For each unit eigenvector $e$ with eigenvalue $\xi$, the
sectional curvature bound implies
\[
|\xi|=|\langle\mathcal R_z(e,a)a,e\rangle_z|
\le K\|a\|_z^2\le4KR^2<\pi^2.
\]
For any $|\xi|<\pi^2$, take $T=\xi I$ on $\mathbb R$
in \eqref{app:cotangent-series}. Since $|\xi|/(\pi^2m^2)<1$
for every $m\ge1$, the geometric series expansion reads
\[
\psi(\xi)=1-2\sum_{m\ge1}\frac{\xi}{\pi^2m^2-\xi}
=1-2\sum_{m\ge1}\sum_{j\ge1}
\left(\frac{\xi}{\pi^2m^2}\right)^j.
\]
By Lemma~\ref{lem:cotangent-scalar},
\[
\sum_{m\ge1}\sum_{j\ge1}\left(\frac{|\xi|}{\pi^2m^2}\right)^j
=\sum_{m\ge1}\frac{|\xi|}{\pi^2m^2-|\xi|}
\le\frac{|\xi|}{1-|\xi|/\pi^2}\sum_{m\ge1}\frac1{\pi^2m^2}
=\frac{|\xi|}{6(1-|\xi|/\pi^2)}.
\]
Collecting powers of $\xi$ in this absolutely convergent series,
we obtain
\[
\psi(\xi)=1+\sum_{j\ge1}\frac{\psi^{(j)}(0)}{j!}\xi^j,\
\frac{\psi^{(j)}(0)}{j!}=-2\sum_{m\ge1}\frac1{(\pi^2m^2)^j},\ j\ge1.
\]
On each eigenspace of $T_a$, the operator series reduces to
the scalar series at the corresponding eigenvalue. Since there
are finitely many eigenspaces and each spectral projection has
finite $K_z$-operator norm, the operator series converges
absolutely in $\|\cdot\|_{K_z}$.

For $j\ge1$, set $B_j:=\psi^{(j)}(0)T_a^j/j!$. Then
\[
\begin{aligned}
\psi(s^2t^2T_a)&=I+\sum_{j\ge1}s^{2j}t^{2j}B_j,\ \psi(s^2T_a)&=I+\sum_{j\ge1}s^{2j}B_j.
\end{aligned}
\]
Substituting both series into the derivative, we have
\[
\left.\partial_\rho\mu_t(s\rho w,sa)\right|_{\rho=0}
=s(1-t)w+\sum_{j\ge1}s^{2j+1}(t^{2j}-t)B_jw.
\]
Thus the term containing $B_j$ has degree $2j+1$ in $s$.
Since $N$ in \eqref{app:degree-gauge} is odd, we split the
series at $j=(N-1)/2$ and write
\begin{equation}\label{app:hessian-split}
\begin{aligned}
\psi(t^2T_a)=I+P(t)+R_N(t),\ 
P(t):=\sum_{j=1}^{(N-1)/2}t^{2j}B_j,\
R_N(t):=\sum_{2j+1>N}t^{2j}B_j.
\end{aligned}
\end{equation}
Subtracting $t$ times the expansion at $1$ from the expansion at $t$,
we obtain
\[
\begin{aligned}
\psi(t^2T_a)-t\psi(T_a)
&=(1-t)I+P(t)-tP(1)+\sum_{2j+1>N}(t^{2j}-t)B_j.
\end{aligned}
\]
By the triangle inequality,
\[
\begin{aligned}
\|\psi(t^2T_a)-t\psi(T_a)\|_{K_z}\le\underbrace{\|(1-t)I+P(t)-tP(1)\|_{K_z}}_{\text{Term I}}+
\underbrace{\sum_{2j+1>N}\|(t^{2j}-t)B_j\|_{K_z}}_{\text{Term II}}.
\end{aligned}
\]
It suffices to bound Term I by $(256/127)N^2$ and Term II by
$N^2/40$, since $256/127+1/40<2.05$.

We will also use the two estimates separately to bound
$\psi(T_a)=I+P(1)+R_N(1)$. Term I controls $P(t)-tP(1)$
as required by Lemma~\ref{lem:even-polynomial}. We keep the
sum of the individual norms in Term II so that we can bound
the sum of the coefficient norms of $R_N$ by taking $t=1/2$.

\emph{Step III. Bounding Terms I and II.}
To express the operators in Terms I and II as derivatives
of polynomials in $\rho$, define, for $m\ge1$,
\[
p_m(\rho):=[s^m]\mu_t(s\rho w,sa)
=\frac1{m!}\left.\partial_s^m\mu_t(s\rho w,sa)\right|_{s=0}.
\]
The $m$th differential of $\mu_t$ at $(0,0)$ is $m$-linear.
Each of its $m$ arguments is $(\rho w,a)$, which is affine in
$\rho$, so $p_m$ is a polynomial in $\rho$ of degree at most $m$.
Since $\mu_t$ is smooth near $(0,0)$, we can interchange
$\partial_\rho$ and $\partial_s^m$ for each fixed $m$. Thus
\[
\begin{aligned}
p_m'(0)
&=\frac1{m!}\left.\partial_\rho\partial_s^m
\mu_t(s\rho w,sa)\right|_{s=\rho=0}=\frac1{m!}\left.\partial_s^m\partial_\rho
\mu_t(s\rho w,sa)\right|_{s=\rho=0}
=[s^m]\left.\partial_\rho\mu_t(s\rho w,sa)\right|_{\rho=0}.
\end{aligned}
\]
Reading off the coefficients in Step II, we have
\[
p_1'(0)=(1-t)w,\ p_{2j}'(0)=0,\
p_{2j+1}'(0)=(t^{2j}-t)B_jw,\ j\ge1.
\]
Set $p:=\sum_{m=1}^N p_m$. Summing the derivatives through degree $N$,
we obtain
\[
p'(0)=(1-t)w+\sum_{j=1}^{(N-1)/2}(t^{2j}-t)B_jw
=\bigl((1-t)I+P(t)-tP(1)\bigr)w.
\]
We can therefore estimate Term I from $p'(0)$ and each summand
of Term II from $p_{2j+1}'(0)$.

To use Markov's inequality in $\rho$, take $0\le\rho\le1$.
Since $\rho w\in\log_z\mathcal L$, the segment from
$\exp_z(\rho w)$ to $y$ lies in $\mathcal L$. Hence
$\mu_t(\rho w,a)\in\log_z\mathcal L\subseteq K_z$.
For the inputs $\rho w,a$, Lemma~\ref{lem:curvature-tensor}
asserts that only odd powers of $s$ occur and that the series
agrees with $\mu_t(s\rho w,sa)$ at $s=1$.
Thus, with $m_i:=N+2+2i$ for $i\ge0$, we have
\[
\mu_t(\rho w,a)=p(\rho)+\sum_{i\ge0}p_{m_i}(\rho),\
\|p_{m_i}(\rho)\|_{K_z}\le2^{-7-8i}
\]
by \eqref{app:interpolation-tail}. In particular, $\|p(\rho)\|_{K_z}
\le\|\mu_t(\rho w,a)\|_{K_z}+\sum_{i\ge0}2^{-7-8i}
\le1+\frac2{255}\le\frac{128}{127}$. Since $\deg p\le N$ and $\deg p_{m_i}\le m_i$,
Lemma~\ref{lem:markov-inequality} on $[0,1]$ implies
\[
\begin{aligned}
\|p'(0)\|_{K_z}
\le2N^2\max_{0\le\rho\le1}\|p(\rho)\|_{K_z}
\le\frac{256}{127}N^2,\ \|p_{m_i}'(0)\|_{K_z}
\le2m_i^2\max_{0\le\rho\le1}\|p_{m_i}(\rho)\|_{K_z}
\le2m_i^2\cdot2^{-7-8i}.
\end{aligned}
\]
Substituting the formulas for $p'(0)$ and $p_{m_i}'(0)$
and taking the supremum over $w\in\log_z\mathcal L$
separately for each derivative, we obtain
\[
\begin{aligned}
\|(1-t)I+P(t)-tP(1)\|_{K_z}\le\frac{256}{127}N^2,\ \ 
\|(t^{2j}-t)B_j\|_{K_z}\le2m_i^2\cdot2^{-7-8i},\ 2j+1=m_i.
\end{aligned}
\]
The first inequality bounds Term I. For Term II, use $N\ge9$
from \eqref{app:curvature-gauge} and $1+i\le2^i$ to write
$m_i\le(N+2)(1+i)\le(11N/9)2^i$. Hence
\[
\begin{aligned}
\sum_{2j+1>N}\|(t^{2j}-t)B_j\|_{K_z}
&\le\sum_{i\ge0}2m_i^2\cdot2^{-7-8i}\le\frac{121N^2}{81}\sum_{i\ge0}2^{-6-6i}
=\frac{121N^2}{81\cdot63}<\frac{N^2}{40}.
\end{aligned}
\]
Substituting both bounds into the decomposition in Step II,
we conclude that
\[
\|\psi(t^2T_a)-t\psi(T_a)\|_{K_z}
\le\left(\frac{256}{127}+\frac1{40}\right)N^2
\le2.05N^2.
\]

\emph{Step IV. Bounding $\|\psi(T_a)\|_{K_z}$.}
At $t=1$, the operator $\psi(t^2T_a)-t\psi(T_a)$ vanishes.
We therefore return to \eqref{app:hessian-split} at $t=1$,
which implies $\|\psi(T_a)\|_{K_z}\le1+\|P(1)\|_{K_z}+\|R_N(1)\|_{K_z}$.

To estimate $P(1)$ by Lemma~\ref{lem:even-polynomial}, we need
a uniform bound on $\|P(t)-tP(1)\|_{K_z}$.
Subtracting $(1-t)I$ from the operator in Term I and using
$N\ge9$, we obtain, for all $t\in[0,1]$,
\[
\begin{aligned}
\|P(t)-tP(1)\|_{K_z}
&\le\|(1-t)I+P(t)-tP(1)\|_{K_z}+1-t\le\frac{256}{127}N^2+1
\le\left(\frac{256}{127}+\frac1{81}\right)N^2
\le2.1N^2.
\end{aligned}
\]
By definition, $P$ is an even operator-valued polynomial
of degree at most $N-1$ with $P(0)=0$.
Taking $D=N-1$ and $M_0=2.1N^2$ in
Lemma~\ref{lem:even-polynomial}, we obtain
\[
\|P(1)\|_{K_z}\le4(N-1)\cdot2.1N^2.
\]
To bound $R_N(1)=\sum_{2j+1>N}B_j$, it suffices to estimate
$\sum_{2j+1>N}\|B_j\|_{K_z}$. We choose $t=1/2$ in Term II
because $|4^{-j}-1/2|=1/2-4^{-j}\ge1/4$ for every $j\ge1$.
Consequently,
\[
\begin{aligned}
\|R_N(1)\|_{K_z}\le\sum_{2j+1>N}\|B_j\|_{K_z}\le4\sum_{2j+1>N}\|(4^{-j}-1/2)B_j\|_{K_z}
\le4\cdot\frac{N^2}{40}=\frac{N^2}{10}.
\end{aligned}
\]
Substituting the bounds for $P(1)$ and $R_N(1)$, we have
\[
\|\psi(T_a)\|_{K_z}
\le1+4(N-1)\cdot2.1N^2+\frac{N^2}{10}\le11N^3.
\]

It remains to bound $\|\psi(T_a)\|_{K_z}$ by $2C_d$.
For $d\ge3$, \eqref{app:curvature-gauge} implies
$11N^3\le11(3dL)^3\le432d^3L^3=C_d$.
For $d=2$, we have $C_d=1$ and $a\in K_z$.
By \eqref{app:trilinear-bound} and \eqref{app:curvature-gauge},
\[
\|T_a\|_{K_z}
=\sup_{w\in K_z}\|\mathcal R_z(w,a)a\|_{K_z}
\le\|\mathcal R_z\|_{K_z}\|a\|_{K_z}^2\le1.
\]
If $T_a=0$, then $\psi(T_a)=I$. Otherwise, take $T=T_a$
and $\delta=\|T_a\|_{K_z}$ in \eqref{app:psi-induced-estimate}.
Taking the supremum over $w\in K_z$, we obtain
\[
\|\psi(T_a)-I\|_{K_z}
\le\frac{\|T_a\|_{K_z}}{3(1-\|T_a\|_{K_z}/\pi^2)}
\le\frac1{3(1-1/\pi^2)}<1.
\]
Thus $\|\psi(T_a)\|_{K_z}\le1+\|\psi(T_a)-I\|_{K_z}\le2=2C_d$
when $d=2$.
This proves both inequalities in \eqref{app:jacobi-gauge}.
By \eqref{app:endpoint-jacobi},
\[
\left\|\operatorname{Hess}_z\left(\tfrac12 d_g(z,y)^2\right)
\right\|_{K_z}=\|\psi(T_a)\|_{K_z}\le2C_d.
\]
\end{proof}

\begin{proof}[Proof of Lemma~\ref{lem:local-log-rebase}]
Fix $x\in\mathcal L$ and let $h,u,v$ satisfy the assumptions
of part~\textup{(i)}. Our first goal is to prove
\[
\left\|
P_{\exp_x(u)\to x}\log_{\exp_x(u)}\bigl(\exp_x(v)\bigr)
-(v-u)
\right\|_{K_x}
\le\frac{147}{64}C_dh^3.
\]

In part~\textup{(ii)}, we will bound
$\|P_{x'\to x}\log_{x'}(y)-\log_x(y)\|_{K_x}$ by
$3C_d\|\log_x(x')\|_{K_x}$ for every $y\in\mathcal L$ whenever
$x'\in\mathcal L$ and $\|\log_x(x')\|_{K_x}\le1/(20C_d)$.
From this bound we will deduce \eqref{app:target-log-rebase}
and the inclusions in \eqref{app:rebase-unit-balls}.

\emph{Step I. We express the error in \eqref{app:local-log-rebase}
as an integral.}

To vary the base point while keeping the endpoint fixed, set
\[
x_s:=\exp_x(su),\ 0\le s\le1,\ y:=\exp_x(v).
\]
Whenever the minimizing logarithm is defined, write
\[
q_s(y):=P_{x_s\to x}\log_{x_s}(y)\in T_x\mathcal M,
\]
where parallel transport follows the geodesic $s\mapsto x_s$.

Since $K_x\subseteq\{w\in T_x\mathcal M:\|w\|_x\le2R\}$,
the definition of $\|\cdot\|_{K_x}$ implies
$\|w\|_x\le2R\|w\|_{K_x}$. Since $h\le1/(28\sqrt{C_d})$ and
$C_d\ge1$,
\[
\max\{\|u\|_x,\|v\|_x\}
\le2R\frac{7h}{4}\le\frac{R}{8\sqrt{C_d}}\le\frac R8
<\operatorname{inj}_{\mathcal M}(x).
\]
In particular, $q_0(y)=\log_x(\exp_x(v))=v$.

Suppose for the moment that $s\mapsto q_s(y)$ is smooth on
$[0,1]$. Integrating the derivative of $q_s(y)-(v-su)$
and using $q_0(y)=v$, we obtain
\[
q_s(y)-(v-su)=\int_0^s\bigl(q_\rho'(y)+u\bigr)\ d\rho.
\]
At $s=1$ the left-hand side is the vector in
\eqref{app:local-log-rebase}. Hence it suffices to prove
\[
\|q_s'(y)+u\|_{K_x}\le\frac{147}{64}C_dh^3,\ 0\le s\le1.
\]

\emph{Step II. We verify smoothness and compute $q_s'(y)$.}

The assumptions in part~\textup{(i)} do not require $x_s$ or
$y$ to lie in $\mathcal L$. By the bounds on $\|u\|_x$ and
$\|v\|_x$ in Step~I and the triangle inequality,
\[
d_g(x,x_s)=s\|u\|_x\le R/8,\
d_g(x_s,y)\le s\|u\|_x+\|v\|_x\le R/4.
\]
In Lemma~\ref{lem:distance-comparison}, take $p=x_s$ and $k=K$.
The lower bound on $\|(d\exp_{x_s})_w V\|_{\exp_{x_s}(w)}$
is positive for every $V\ne0$ whenever $\|w\|_{x_s}\sqrt K<\pi$.
Thus $\operatorname{conj}(x_s)\ge\pi/\sqrt K>2R$ if $K>0$,
and $\operatorname{conj}(x_s)=+\infty$ if $K=0$.

Lemma~\ref{lem:injectivity-estimate} with $p=x$ and $q=x_s$
therefore implies
\[
\begin{aligned}
\operatorname{inj}_{\mathcal M}(x_s)
&\ge\min\{\operatorname{inj}_{\mathcal M}(x),
          \operatorname{conj}(x_s)\}-d_g(x,x_s)>2R-R/8>R/4\ge d_g(x_s,y).
\end{aligned}
\]
Hence the minimizing logarithm is smooth near each $(x_s,y)$
by Lemma~\ref{lem:cut-radius}, and $d_g(x_s,y)\sqrt K<\pi$.
In particular, $q_s(y)$ is smooth in $s$, as required in Step~I.

The derivative formula below holds for any geodesic
$x_s=\exp_x(su)$ and fixed endpoint $y$ for which the minimizing
logarithm is smooth near $(x_s,y)$ and $d_g(x_s,y)\sqrt K<\pi$.

In a parallel orthonormal frame, parallel transport preserves
the components of a differentiable vector field $V$, and the
components of $\nabla_s V$ are their ordinary derivatives. Thus
\[
\frac{d}{ds}\bigl(P_{x_s\to x}V(s)\bigr)
=P_{x_s\to x}(\nabla_s V)(s).
\]
For $V(s)=\log_{x_s}(y)$, we use \eqref{app:endpoint-jacobi}
with $z=x_s$ and $w=\dot x_s$. Since $\dot x_s=P_{x\to x_s}u$,
\[
\begin{aligned}
q_s'(y)=-P_{x_s\to x}\psi(T_{\log_{x_s}(y)})\dot x_s=-P_{x_s\to x}\psi(T_{\log_{x_s}(y)})P_{x\to x_s}u.
\end{aligned}
\]

By local symmetry and Lemma~\ref{lem:jacobi-equation}\textup{(ii)},
$(\nabla_{\dot x_s}\mathcal R)_{x_s}=0$.
Thus the components of $\mathcal R$ are constant in the parallel
frame. For every $w\in T_x\mathcal M$,
\[
\begin{aligned}
P_{x_s\to x}T_{\log_{x_s}(y)}P_{x\to x_s}w=P_{x_s\to x}\mathcal R_{x_s}
  \bigl(P_{x\to x_s}w,\log_{x_s}(y)\bigr)\log_{x_s}(y)=\mathcal R_x(w,q_s(y))q_s(y)=T_{q_s(y)}w.
\end{aligned}
\]
Parallel transport therefore maps each eigenspace of
$T_{\log_{x_s}(y)}$ onto the eigenspace of $T_{q_s(y)}$
with the same eigenvalue. By the definition of $\psi$ on
eigenspaces,
\[
P_{x_s\to x}\psi(T_{\log_{x_s}(y)})P_{x\to x_s}
=\psi(T_{q_s(y)}).
\]
Substituting into the formula for $q_s'(y)$, we obtain
\begin{equation}\label{app:moving-log-jacobi}
q_s'(y)=P_{x_s\to x}\nabla_{\dot x_s}\log_{x_s}(y)
=-\psi(T_{q_s(y)})u.
\end{equation}

\emph{Step III. We bound $\|q_s'(y)+u\|_{K_x}$ and prove
part~\textup{(i)}.}

Return to $y=\exp_x(v)$. By \eqref{app:moving-log-jacobi}, $q_s'(y)+u=\bigl(I-\psi(T_{q_s(y)})\bigr)u$. To use \eqref{app:psi-induced-estimate}, we need bounds on
$\|T_{q_s(y)}\|_{K_x}$ and $\|T_{q_s(y)}u\|_{K_x}$.
We first control $q_s(y)$ by comparing it with $v-su$.
The assumptions on $u,v$ imply
\[
\|v-su\|_{K_x}\le\|v\|_{K_x}+\|u\|_{K_x}
\le h+7h/4=11h/4.
\]
Thus an error of at most $h/4$ ensures $\|q_s(y)\|_{K_x}\le3h$.

It suffices to prove the derivative bound in Step~I whenever
$\|q_s(y)-(v-su)\|_{K_x}\le h/4$. Indeed, the error is continuous
and starts at zero. If it first reached $h/4$ at $s_*\in(0,1]$,
the bound would hold throughout $[0,s_*]$. Since $C_dh^2\le1/784$,
the integral in Step~I would then imply
\[
\begin{aligned}
\frac h4=\|q_{s_*}(y)-(v-s_*u)\|_{K_x}
\le\int_0^{s_*}\|q_\rho'(y)+u\|_{K_x}\ d\rho\le\frac{147}{64}C_dh^3\le\frac{3h}{1024}<\frac h4,
\end{aligned}
\]
which is a contradiction.

Fix $s$ with $\|q_s(y)-(v-su)\|_{K_x}\le h/4$.
Since $\|q_s(y)\|_{K_x}\le3h$, \eqref{app:trilinear-bound}
and \eqref{app:curvature-gauge} at $x$ imply
\[
\begin{aligned}
\|T_{q_s(y)}\|_{K_x}=\sup_{w\in K_x}\|\mathcal R_x(w,q_s(y))q_s(y)\|_{K_x}\le C_d\|q_s(y)\|_{K_x}^2
\le9C_dh^2\le\frac9{784}<\pi^2.
\end{aligned}
\]
By Lemma~\ref{lem:curvature-symmetries}, $T_{q_s(y)}$ is
self-adjoint. In \eqref{app:psi-induced-estimate}, take
$T=T_{q_s(y)}$, $w=u$ and $\delta=\|T_{q_s(y)}\|_{K_x}$.
Since $\delta\le9/784$,
\[
\|q_s'(y)+u\|_{K_x}
\le\frac{\|T_{q_s(y)}u\|_{K_x}}{3(1-9/(784\pi^2))}
\le\frac7{20}\|T_{q_s(y)}u\|_{K_x}.
\]
If $T_{q_s(y)}=0$, both sides vanish since $\psi(0)=1$.

To use $\|u\|_{K_x}\|v\|_{K_x}\le7h^2/4$, we need a factor
controlled by $\|v\|_{K_x}$. We can add $su$ to the second
argument of $\mathcal R_x$ because $\mathcal R_x(u,u)=0$
by Lemma~\ref{lem:curvature-symmetries}. Hence
\[
T_{q_s(y)}u
=\mathcal R_x(u,q_s(y))q_s(y)
=\mathcal R_x(u,q_s(y)+su)q_s(y).
\]
The error bound at $s$ implies
$\|q_s(y)+su\|_{K_x}\le\|v\|_{K_x}+h/4$. Thus
\[
\begin{aligned}
\|u\|_{K_x}\|q_s(y)+su\|_{K_x}
&\le\|u\|_{K_x}\|v\|_{K_x}+\frac h4\|u\|_{K_x}\le\frac{7h^2}{4}+\frac{7h^2}{16}=\frac{35h^2}{16}.
\end{aligned}
\]
Using \eqref{app:trilinear-bound} for
$\mathcal R_x(u,q_s(y)+su)q_s(y)$ in the bound on
$\|q_s'(y)+u\|_{K_x}$, we obtain
\[
\begin{aligned}
\|q_s'(y)+u\|_{K_x}
\le\frac7{20}C_d\|u\|_{K_x}   \|q_s(y)+su\|_{K_x}\|q_s(y)\|_{K_x}\le\frac7{20}C_d\frac{35h^2}{16}\cdot3h
=\frac{147}{64}C_dh^3.
\end{aligned}
\]

We have now proved the derivative bound whenever the error
is at most $h/4$. The contradiction at $s_*$ rules out a first
time at which the error reaches $h/4$. Hence the derivative
bound holds throughout $[0,1]$. At $s=1$, Step~I yields
\[
\|q_1(y)-(v-u)\|_{K_x}
\le\int_0^1\|q_s'(y)+u\|_{K_x}\ ds
\le\frac{147}{64}C_dh^3,
\]
which proves \eqref{app:local-log-rebase}.

\emph{Step IV. We express the change of logarithms in
part~\textup{(ii)} as an integral.}

Let $x'\in\mathcal L$ and $u=\log_x(x')$ with
$\|u\|_{K_x}\le1/(20C_d)$. By geodesic convexity,
$c(t):=\exp_x(tu)$ lies in $\mathcal L$ for $0\le t\le1$.
Let $P_t$ denote parallel transport along $c$ from time $t$ to time
$0$. To estimate the change at $x'=c(1)$, we will bound
\[
\|P_t\log_{c(t)}(y)-\log_x(y)\|_{K_x},\
y\in\mathcal L,\ 0\le t\le1.
\]

Fix $y\in\mathcal L$. The minimizing geodesic from $c(s)$ to $y$
is unique by geodesic convexity, and
$d_g(c(s),y)\sqrt K\le2R\sqrt K<\pi$.
Thus $(d\exp_{c(s)})_{\log_{c(s)}(y)}$ is invertible by
Lemma~\ref{lem:distance-comparison}, and the logarithm is smooth
near $(c(s),y)$ by Lemma~\ref{lem:cut-radius}.

Differentiating in a parallel frame along $c$ as in Step~II
and integrating from $0$ to $t$, we obtain
\[
P_t\log_{c(t)}(y)-\log_x(y)
=\int_0^t P_s\nabla_{\dot c(s)}\log_{c(s)}(y)\ ds.
\]
Since $c(s),y\in\mathcal L$, \eqref{app:endpoint-jacobi} and
\eqref{app:jacobi-gauge} with $a=\log_{c(s)}(y)$ imply
\[
\begin{aligned}
\|\nabla_{\dot c(s)}\log_{c(s)}(y)\|_{K_{c(s)}}
&=\|\psi(T_a)\dot c(s)\|_{K_{c(s)}}\le2C_d\|\dot c(s)\|_{K_{c(s)}}.
\end{aligned}
\]
To bound the integral in $\|\cdot\|_{K_x}$, we need to compare
$\|P_s w\|_{K_x}$ with $\|w\|_{K_{c(s)}}$ for
$w\in T_{c(s)}\mathcal M$.

\emph{Step V. We compare the unit balls and bound the change
of the logarithms uniformly over $\mathcal L$.}

Since $K_{c(t)}$ is the convex hull of the vectors
$\pm\log_{c(t)}(y)$ for $y\in\mathcal L$, we can compare its
image under $P_t$ with $K_x$ by tracking these vectors. Define
\[
B_t:=P_tK_{c(t)},\
E(t):=\max_{y\in\mathcal L}
\|P_t\log_{c(t)}(y)-\log_x(y)\|_{K_x}.
\]
We have $B_0=K_x$ and $E(0)=0$. The map
$(t,y)\mapsto P_t\log_{c(t)}(y)$ is continuous on the compact
set $[0,1]\times\mathcal L$, so the maximum exists and $E$ is
continuous.

A linear functional has the same maximum on a compact set and
on its convex hull. Taking both signs of each logarithm and
using the linearity of $P_t$, we obtain for $\theta\in T_x\mathcal M$
\[
\begin{aligned}
h_{B_t}(\theta)=\max_{y\in\mathcal L}
|\langle\theta,P_t\log_{c(t)}(y)\rangle_x|,\ 
h_{K_x}(\theta)=\max_{y\in\mathcal L}|\langle\theta,\log_x(y)\rangle_x|.
\end{aligned}
\]
The absolute difference of two maxima is at most the maximum
of the absolute differences. By the reverse triangle inequality
and $P_t\log_{c(t)}(y)-\log_x(y)\in E(t)K_x$,
\[
\begin{aligned}
|h_{B_t}(\theta)-h_{K_x}(\theta)|
&\le\max_{y\in\mathcal L}
|\langle\theta,P_t\log_{c(t)}(y)-\log_x(y)\rangle_x|\le E(t)h_{K_x}(\theta).
\end{aligned}
\]
Here we used $K_x=-K_x$ in the last inequality. Since
$h_{\alpha K_x}=\alpha h_{K_x}$ for $\alpha\ge0$,
Lemma~\ref{lem:support-inclusion} implies
\[
B_t\subseteq(1+E(t))K_x,\
(1-E(t))K_x\subseteq B_t\ \text{if }E(t)\le1.
\]

For $w\in T_{c(t)}\mathcal M$ and $r>0$, we have
$P_tw\in rB_t$ if and only if $w\in rK_{c(t)}$.
Taking the infimum over $r$ and using the two inclusions, we find
\[
\begin{aligned}
\|P_tw\|_{K_x}
&\le(1+E(t))\|P_tw\|_{B_t}
=(1+E(t))\|w\|_{K_{c(t)}},\\
\|w\|_{K_{c(t)}}
&=\|P_tw\|_{B_t}
\le\frac{\|P_tw\|_{K_x}}{1-E(t)}
\ \text{if }E(t)<1.
\end{aligned}
\]

To verify continuity of the speed in the varying norm, fix
$t_0\in[0,1]$. By uniform continuity, for every $0<\delta<1$
and all $t$ sufficiently close to $t_0$,
\[
\max_{y\in\mathcal L}
\|P_t\log_{c(t)}(y)-P_{t_0}\log_{c(t_0)}(y)\|_{B_{t_0}}
\le\delta.
\]
The support function comparison with $B_{t_0}$ in place of $K_x$
now yields $(1-\delta)B_{t_0}\subseteq B_t\subseteq(1+\delta)B_{t_0}$.
Consequently,
\[
\frac{\|P_t\dot c(t)\|_{B_{t_0}}}{1+\delta}
\le\|\dot c(t)\|_{K_{c(t)}}
\le\frac{\|P_t\dot c(t)\|_{B_{t_0}}}{1-\delta}.
\]
Since $P_t\dot c(t)$ is continuous and $\delta$ is arbitrary,
$\|\dot c(t)\|_{K_{c(t)}}$ is continuous at $t_0$.

We now return to the integral in Step~IV. The inclusion
$B_s\subseteq(1+E(s))K_x$ bounds the norm of the transported
derivative. Using the bound from Step~IV before transport, we have
\[
\begin{aligned}
\|P_t\log_{c(t)}(y)-\log_x(y)\|_{K_x}
&\le\int_0^t
\|P_s\nabla_{\dot c(s)}\log_{c(s)}(y)\|_{K_x}\ ds\le\int_0^t(1+E(s))
\|\nabla_{\dot c(s)}\log_{c(s)}(y)\|_{K_{c(s)}}\ ds\\
&\le2C_d\int_0^t(1+E(s))\|\dot c(s)\|_{K_{c(s)}}\ ds.
\end{aligned}
\]
The right-hand side is independent of $y$. Taking the maximum
over $y\in\mathcal L$, we conclude that
\[
E(t)\le2C_d\int_0^t(1+E(s))\|\dot c(s)\|_{K_{c(s)}}\ ds,
\ 0\le t\le1.
\]

\emph{Step VI. We prove part~\textup{(ii)} along the geodesic
from $x$ to $x'$.}

Since $c(1)=x'$ and $P_1=P_{x'\to x}$,
the first bound in part~\textup{(ii)} is equivalent to
\[
E(1)\le3C_d\|u\|_{K_x}.
\]
The integral in Step~V involves the speed in the norm at $c(s)$,
whereas the hypothesis bounds $\|u\|_{K_x}$.
Since $P_s\dot c(s)=u$, the inclusion $(1-E(s))K_x\subseteq B_s$
in Step~V implies, whenever $E(s)<1$,
\[
\|\dot c(s)\|_{K_{c(s)}}=\|u\|_{B_s}
\le\frac{\|u\|_{K_x}}{1-E(s)}.
\]
If $E(s)<1$ for every $s\in[0,t]$, substitution into the
integral inequality in Step~V yields
\[
E(t)\le C_d\|u\|_{K_x}\int_0^t
\frac{2(1+E(s))}{1-E(s)}\ ds.
\]
To obtain the coefficient $3$, observe that for $E(s)<1$,
\[
\frac{2(1+E(s))}{1-E(s)}\le3
\ \Longleftrightarrow\ 2+2E(s)\le3-3E(s)
\ \Longleftrightarrow\ E(s)\le\frac15.
\]
Thus, if $E(s)\le1/5$ throughout $[0,t]$, then
\[
E(t)\le3tC_d\|u\|_{K_x}\le\frac3{20}<\frac15.
\]
Since $E$ is continuous and $E(0)=0$, a first time $t$ with
$E(t)=1/5$ would contradict this strict inequality.
Hence $E(s)<1/5$ on $[0,1]$ and $E(1)\le3C_d\|u\|_{K_x}$.

By the definition of $E(1)$ and the triangle inequality,
for every $y\in\mathcal L$,
\[
\begin{aligned}
\|P_{x'\to x}\log_{x'}(y)-\log_x(y)\|_{K_x}
&\le E(1)\le3C_d\|u\|_{K_x},\\
\|P_{x'\to x}\log_{x'}(y)-(\log_x(y)-u)\|_{K_x}
&\le E(1)+\|u\|_{K_x}\le(1+3C_d)\|u\|_{K_x}.
\end{aligned}
\]
The second line proves \eqref{app:target-log-rebase}.
Since $E(1)\le3C_d\|u\|_{K_x}<1$, the inclusions in Step~V
at $t=1$ imply
\[
\begin{aligned}
(1-3C_d\|u\|_{K_x})K_x
&\subseteq(1-E(1))K_x\subseteq P_{x'\to x}K_{x'}\subseteq(1+E(1))K_x\subseteq(1+3C_d\|u\|_{K_x})K_x.
\end{aligned}
\]
This proves \eqref{app:rebase-unit-balls}.
\end{proof}

\begin{proof}[Proof of Lemma~\ref{lem:log-convex-hull}]
Fix $x\in U$ and $y_1,\ldots,y_N\in\mathcal L$.
We want to show that $x\in\mathcal L$ if zero belongs to
$\operatorname{conv}\{\log_x(y_1),\ldots,\log_x(y_N)\}$,
and that $x\in\operatorname{int}_{\mathcal M}\mathcal L$ if zero
lies in the interior of this convex hull in $T_x\mathcal M$.
For the second claim, we will show that
$0\in\operatorname{conv}\{\log_z(y_i):i\in[N]\}$ for all
$z$ in a neighborhood of $x$ and use the first claim at each such $z$.

\emph{Step I. Proving that $x\in\mathcal L$.}
Suppose that $0\in\operatorname{conv}\{\log_x(y_1),\ldots,\log_x(y_N)\}$. By the definition of the convex hull, there exist
$\omega_1,\ldots,\omega_N\ge0$ such that $\sum_{i=1}^N\omega_i=1,\
\sum_{i=1}^N\omega_i\log_x(y_i)=0$.

Suppose for contradiction that $x\notin\mathcal L$.
Since $\mathcal L$ is nonempty and compact and $d_g(x,\cdot)$
is continuous, we can choose
\[
p\in\arg\min_{y\in\mathcal L}d_g(x,y).
\]
Taking the inner product of $\sum_{i=1}^N\omega_i\log_x(y_i)=0$
with $\log_x(p)$, we obtain
\[
0=\langle\log_x(p),\sum_{i=1}^N\omega_i\log_x(y_i)\rangle_x
=\sum_{i=1}^N\omega_i\langle\log_x(p),\log_x(y_i)\rangle_x.
\]
Since the weights are nonnegative and sum to one, it suffices
to prove that
\[
\langle\log_x(p),\log_x(y_i)\rangle_x>0,\ i\in[N].
\]

To relate the inner product at $x$ to the optimality of $p$,
consider the minimizing geodesic
\[
c(t):=\exp_p(t\log_p(x)),\ 0\le t\le1.
\]
Since $p,x\in U$ and $U$ is geodesically convex, $c([0,1])\subseteq U$.
The reversed geodesic satisfies $c(1-t)=\exp_x(t\log_x(p))$, so
\[
c(0)=p,\ \dot c(0)=\log_p(x),\
c(1)=x,\ \dot c(1)=-\log_x(p).
\]
To express the desired inner product as a derivative at $t=1$,
fix $i\in[N]$ and define
\[
\phi_i(t):=\frac12d_g(c(t),y_i)^2,\ 0\le t\le1.
\]
Since $y_i\in\mathcal L$, the function
$z\mapsto d_g(z,y_i)^2/2$ is smooth on $U$ by assumption.
By Lemma~\ref{lem:first-variation} and the chain rule,
\[
\phi_i'(t)
=\left\langle
\left.\operatorname{grad}_z\left(\tfrac12d_g(z,y_i)^2\right)
\right|_{z=c(t)},\dot c(t)
\right\rangle_{c(t)}
=-\langle\log_{c(t)}(y_i),\dot c(t)\rangle_{c(t)}.
\]
Substituting the endpoint velocities, we obtain
\[
\begin{aligned}
\phi_i'(0)=-\langle\log_p(x),\log_p(y_i)\rangle_p,\ \phi_i'(1)=\langle\log_x(p),\log_x(y_i)\rangle_x.
\end{aligned}
\]
Since $p\ne x$, the geodesic $c$ is nonconstant. The strict
geodesic convexity of $z\mapsto d_g(z,y_i)^2/2$ on $U$
therefore implies that $\phi_i$ is strictly convex on $[0,1]$.
Comparing the endpoint derivatives with the two secant slopes
on $[0,1/2]$ and $[1/2,1]$, we have
\[
\phi_i'(0)
\le 2\bigl(\phi_i(1/2)-\phi_i(0)\bigr)
< 2\bigl(\phi_i(1)-\phi_i(1/2)\bigr)
\le\phi_i'(1),
\]
where the strict inequality follows from
$2\phi_i(1/2)<\phi_i(0)+\phi_i(1)$.
Since the desired inner product equals $\phi_i'(1)$, it now
suffices to show that $\phi_i'(0)\ge0$.

To use the optimality of $p$, we need a squared distance function
that is smooth near $p$ and has gradient proportional to
$-\log_p(x)$ at $p$. The smoothness assumption only covers
centers in $\mathcal L$, and $x\notin\mathcal L$.
For $0<s<1$, however,
\[
-\langle\log_p(c(s)),\log_p(y_i)\rangle_p
=-s\langle\log_p(x),\log_p(y_i)\rangle_p=s\phi_i'(0).
\]
Since squared distance is smooth near $(p,p)$ and $c(s)\to p$
as $s\downarrow0$, we can fix $s\in(0,1)$ small enough that
$z\mapsto d_g(c(s),z)^2/2$ is smooth near $p$.

We claim that $p$ also minimizes $d_g(c(s),\cdot)$ over $\mathcal L$.
Indeed, for every $y\in\mathcal L$,
\[
\begin{aligned}
d_g(c(s),y)\ge d_g(x,y)-d_g(x,c(s))\ge d_g(x,p)-d_g(x,c(s))=d_g(c(s),p).
\end{aligned}
\]
The first inequality follows from the triangle inequality,
the second from the choice of $p$, and the equality from
the fact that $c(s)$ lies on the minimizing segment from $p$ to $x$.

By geodesic convexity of $\mathcal L$, $\gamma_i(u):=\exp_p(u\log_p(y_i))\in\mathcal L,\ 0\le u\le1$.

Since $\gamma_i(0)=p$, the function
$u\mapsto d_g(c(s),\gamma_i(u))^2/2$ attains its minimum
on $[0,1]$ at $u=0$. Its right derivative is therefore nonnegative.
By Lemma~\ref{lem:first-variation},
\[
\begin{aligned}
0\le\left.\frac{d}{du}\frac12d_g(c(s),\gamma_i(u))^2
\right|_{u=0^+}=-\langle\log_p(c(s)),\dot\gamma_i(0)\rangle_p=-s\langle\log_p(x),\log_p(y_i)\rangle_p
=s\phi_i'(0),
\end{aligned}
\]
where $\log_p(c(s))=s\log_p(x)$ and
$\dot\gamma_i(0)=\log_p(y_i)$.
Dividing by $s>0$ and using the endpoint comparison, we conclude that
\[
\langle\log_x(p),\log_x(y_i)\rangle_x
=\phi_i'(1)>\phi_i'(0)\ge0,\ i\in[N].
\]
Consequently, $0=\sum_{i=1}^N\omega_i\langle\log_x(p),\log_x(y_i)\rangle_x>0$, which is a contradiction. Hence $x\in\mathcal L$.

\emph{Step II. Proving that $x\in\operatorname{int}_{\mathcal M}\mathcal L$.}
Suppose that
\[
0\in\operatorname{int}_{T_x\mathcal M}
\operatorname{conv}\{\log_x(y_1),\ldots,\log_x(y_N)\}.
\]
To prove that $x$ is an interior point of $\mathcal L$, we need
an open neighborhood $V$ of $x$ contained in $\mathcal L$.
By Step I, it suffices to find an open neighborhood $V\subseteq U$
of $x$ such that
\[
0\in\operatorname{conv}\{\log_z(y_1),\ldots,\log_z(y_N)\},
\ \forall z\in V.
\]

If $\dim\mathcal M=0$, then $\{x\}$ is open and Step I suffices.
Assume $\dim\mathcal M=d\ge1$.
By Lemma~\ref{lem:support-inclusion} in $T_x\mathcal M$, we have $\max_{i\in[N]}\langle\theta,\log_x(y_i)\rangle_x>0,
\ \forall\theta\in T_x\mathcal M\setminus\{0\}$. By Lemma~\ref{lem:support-inclusion}, it suffices to prove this strict inequality
with $x$ replaced by each $z$ in a neighborhood of $x$.
To choose one neighborhood for all directions, we first obtain
a uniform lower bound at $x$ over the unit sphere.

The maximum of these finitely many linear functions is continuous
in $\theta$. Since the unit sphere in $T_x\mathcal M$ is compact,
the minimum is attained and satisfies
\[
\delta:=\min_{\|\theta\|_x=1}\max_{i\in[N]}
\langle\theta,\log_x(y_i)\rangle_x>0.
\]

To compare the logarithms at different base points, choose a
smooth orthonormal frame $\{e_j(z)\}_{j=1}^d$ on a neighborhood
of $x$ contained in $U$. In this frame, write
\[
v_i(z):=\bigl(\langle\log_z(y_i),e_j(z)\rangle_z\bigr)_{j=1}^d
\in\mathbb R^d,\ i\in[N].
\]
By Lemma~\ref{lem:first-variation}, $\log_z(y_i)=-\operatorname{grad}_z\left(\tfrac12d_g(z,y_i)^2\right)$. The squared distance to each $y_i$ is smooth on $U$ by assumption,
so each $v_i$ is continuous. Since the frame is orthonormal,
\[
\min_{\|\theta\|_2=1}\max_{i\in[N]}\theta^\top v_i(x)=\delta.
\]
Since there are only finitely many $v_i$, their continuity
at $x$ ensures that there is an open neighborhood
$V$ of $x$ in the domain of the frame such that
\[
\max_{i\in[N]}\|v_i(z)-v_i(x)\|_2\le\frac{\delta}{2},
\ \forall z\in V.
\]
For any $z\in V$ and $\theta\in\mathbb R^d$ with $\|\theta\|_2=1$,
the Cauchy--Schwarz inequality implies
\[
\begin{aligned}
\max_{i\in[N]}\theta^\top v_i(z)\ge\max_{i\in[N]}\theta^\top v_i(x)
-\max_{i\in[N]}\|v_i(z)-v_i(x)\|_2\ge\delta-\frac{\delta}{2}=\frac{\delta}{2}>0.
\end{aligned}
\]
By positive homogeneity, the maximum is positive for every
nonzero $\theta\in\mathbb R^d$. Returning to the orthonormal
frame at $z$ and using Lemma~\ref{lem:support-inclusion} in
$T_z\mathcal M$, we obtain
\[
0\in\operatorname{int}_{T_z\mathcal M}
\operatorname{conv}\{\log_z(y_1),\ldots,\log_z(y_N)\},
\ \forall z\in V.
\]
In particular, the convex hull contains zero at every $z\in V$.
Step I therefore implies $V\subseteq\mathcal L$, and hence
$x\in\operatorname{int}_{\mathcal M}\mathcal L$.
\end{proof}

\begin{proof}[Proof of Lemma~\ref{lem:inner-ellipsoid}]
Fix $v\in\frac{\beta^2}{24C_d}AB_2$.
We want to show that $v=\log_x(y)$ for some $y\in\mathcal L$.
The hypothesis only places $v$ in the convex hull of the
logarithms. We will follow the geodesic $s\mapsto\exp_x(sv)$
and show that it cannot reach the boundary of $\mathcal L$.

\emph{Step I. We reduce the claim to an interior condition at a first exit point.}

Recall that $K_x=\operatorname{conv}(\log_x\mathcal L\cup(-\log_x\mathcal L))$.
Since $AB_2$ is convex and centrally symmetric, the two inclusions
in the hypothesis imply
\[
\beta AB_2\subseteq\operatorname{conv}(\log_x\mathcal L)
\subseteq K_x\subseteq AB_2.
\]
In particular,
\[
v\in\frac{\beta}{24C_d}K_x,\
\|v\|_{K_x}\le\frac{\beta}{24C_d}<\frac{1}{20C_d}.
\]
Every vector of $K_x$ has Riemannian norm at most $2R$ because
$\mathcal L$ has diameter at most $2R$. Thus
$\|v\|_x\le2R\|v\|_{K_x}<2R<\operatorname{inj}_{\mathcal M}(x)$.
For $c(s):=\exp_x(sv)$ we therefore have
$\log_x(c(s))=sv$ for $0\le s\le1$. It suffices to prove that
$c(1)\in\mathcal L$.

Suppose that $c$ leaves $\operatorname{int}_{\mathcal M}\mathcal L$.
Since $c$ is continuous and $c(0)=x$ is interior, the set of
times outside this open set is closed in $[0,1]$ and has a
positive minimum
\[
s_*:=\min\{s\in[0,1]:c(s)\notin\operatorname{int}_{\mathcal M}\mathcal L\}.
\]
Put $q:=c(s_*)$. For $s<s_*$, we have $c(s)\in\mathcal L$.
Taking $s$ up to $s_*$ and using closedness, we obtain
$q\in\mathcal L\subseteq U$. By Lemma~\ref{lem:log-convex-hull},
to contradict the definition of $s_*$ it suffices to find
$y_1,\ldots,y_N\in\mathcal L$ such that
\[
0\in\operatorname{int}_{T_q\mathcal M}
\operatorname{conv}\{\log_q(y_i):i\in[N]\}.
\]

\emph{Step II. We show that the logarithms at $q$ have positive
support in every direction.}

To use the inclusion at $x$, we transport the logarithms at $q$
back to $T_x\mathcal M$. Since $q\in\mathcal L$ and
$\|\log_x(q)\|_{K_x}=s_*\|v\|_{K_x}\le\beta/(24C_d)$,
Lemma~\ref{lem:local-log-rebase}\textup{(ii)} with $x'=q$ and
$u=s_*v$ implies, for every $y\in\mathcal L$,
\[
\|P_{q\to x}\log_q(y)-\log_x(y)\|_{K_x}
\le 3C_d s_*\|v\|_{K_x}\le\frac{\beta}{8}.
\]
As $K_x\subseteq AB_2$, the vector inside this norm belongs to
$(\beta/8)AB_2$. For any $\theta\in T_x\mathcal M$, the maximum
of $\langle\theta,Aw\rangle_x$ over $w\in B_2$ is
$\|A^\top\theta\|_2$ by Cauchy-Schwarz inequality. Hence
\[
\begin{aligned}
\max_{y\in\mathcal L}\langle\theta,P_{q\to x}\log_q(y)\rangle_x
&\ge\max_{y\in\mathcal L}\langle\theta,\log_x(y)\rangle_x
       -\frac{\beta}{8}\|A^\top\theta\|_2\ge\frac{7\beta}{8}\|A^\top\theta\|_2.
\end{aligned}
\]
Indeed, the maximum of a linear functional is unchanged on
passing to the convex hull, which contains $\beta AB_2$.
The maxima exist by compactness of $\mathcal L$ and continuity
of the logarithms on $\mathcal L$. Since $A$ is invertible,
the last bound is positive for every $\theta\ne0$.

For each $y\in\mathcal L$, let
\[
V_y=\{\theta\in T_x\mathcal M:\|\theta\|_x=1,\
\langle\theta,P_{q\to x}\log_q(y)\rangle_x>0\}.
\]
The sets $V_y$ are relatively open in the unit sphere and cover it
by the preceding bound. Compactness of the sphere provides a finite
subcover $V_{y_1},\ldots,V_{y_N}$. By positive homogeneity,
\[
\max_{i\in[N]}\langle\theta,P_{q\to x}\log_q(y_i)\rangle_x>0
\ \text{for every nonzero }\theta\in T_x\mathcal M.
\]
For each nonzero $w\in T_q\mathcal M$, take $\theta=P_{q\to x}w$.
Parallel transport preserves inner products, so
$\max_{i\in[N]}\langle w,\log_q(y_i)\rangle_q>0$.
Lemma~\ref{lem:support-inclusion} now proves the interior condition
in Step I. Lemma~\ref{lem:log-convex-hull} at $q$ implies
$q\in\operatorname{int}_{\mathcal M}\mathcal L$, a contradiction.
Thus $c(1)\in\mathcal L$, and
$v=\log_x(c(1))\in\log_x\mathcal L$.
\end{proof}

\begin{proof}[Proof of Lemma~\ref{lem:ball-separation}]
In part~\textup{(i)}, we want to prove
$\operatorname{inj}_{\mathcal M}(p)\ge4R_0$ for every $p$ with
$d_g(x_{\reff},p)\le r+2R_0$.
In each case of part~\textup{(ii)}, we must show that the
logarithms are uniquely defined and that the outward radial
unit vector at $y$ has strictly negative inner product with
$\log_y(z)$ for every $z\in D(x)$. The center of the ball is
$x$ in the first case and $x_{\reff}$ in the second.

Fix $p$ as in part~\textup{(i)}.
By Lemma~\ref{lem:klingenberg}, if $\operatorname{inj}_{\mathcal M}(p)<4R_0
\le\operatorname{conj}(p)$, then there is a geodesic loop at $p$ of length
$2\operatorname{inj}_{\mathcal M}(p)<8R_0$.
We first bound the conjugate radius and then rule out such a
loop by lifting it in both directions to the universal cover.

\emph{Step I. Bounding the conjugate radius on $\mathcal M$
and the injectivity radius on its universal cover.}
Let $\varpi:\widetilde{\mathcal M}\to\mathcal M$ be the Riemannian
universal covering and $\widetilde d$ the distance on the cover.
Set
\[
k:=\max\{0,\sup\sec_{\mathcal M}\},\
T:=
\begin{cases}
\pi/\sqrt{k},&k>0,\\
+\infty,&k=0.
\end{cases}
\]
For any $q\in\mathcal M$ and $v,w\in T_q\mathcal M$ with
$\|v\|_q<T$ and $w\ne0$, Lemma~\ref{lem:distance-comparison}
implies
\[
\|(d\exp_q)_v w\|_{\exp_q(v)}
\ge\frac{\sin(\|v\|_q\sqrt k)}{\|v\|_q\sqrt k}\|w\|_q>0,
\]
where the ratio equals one at zero. Thus $(d\exp_q)_v$ is
invertible for $\|v\|_q<T$, and
$\operatorname{conj}(q)\ge T$.

To distinguish the endpoints of the lifted geodesics, we need
injectivity of the exponential map on the cover.
By Lemma~\ref{lem:symmetric-model}, the cover splits isometrically
into a Euclidean space and simply connected irreducible symmetric
factors of compact or noncompact type.
Since $\varpi$ is a local isometry, the cover has the same
sectional curvatures as $\mathcal M$.

For an orthonormal pair $u,v$ on the cover, let $u_i,v_i$ be
their components in the $i$th factor. The product curvature
formula reads
\[
\sec(u,v)=\sum_i\sec_i(u_i,v_i)
\bigl(\|u_i\|^2\|v_i\|^2-\langle u_i,v_i\rangle^2\bigr),
\]
where we omit linearly dependent pairs. The weights are
nonnegative by Cauchy--Schwarz and satisfy
\[
\sum_i\bigl(\|u_i\|^2\|v_i\|^2-\langle u_i,v_i\rangle^2\bigr)
\le\sum_i\|u_i\|^2\|v_i\|^2
\le\left(\sum_i\|u_i\|^2\right)\left(\sum_i\|v_i\|^2\right)=1.
\]
Let $k_i$ be the maximum sectional curvature of the $i$th
compact factor. If $k_i\le0$, this simply connected factor has
nonpositive sectional curvature and is complete by compactness.
By Lemma~\ref{lem:cartan-hadamard}, it would be diffeomorphic
to its tangent space, which is noncompact since the factor has
positive dimension. Thus $k_i>0$.

The other factors have nonpositive curvature. Since each plane
in a factor is also a plane in the product, the weight bound
implies $k=\max_i k_i$ if there is a compact factor, and $k=0$
otherwise.

The exponential map acts componentwise, so the injectivity
radius of the product is the minimum of the factor radii.
The Euclidean and noncompact factors have infinite injectivity
radius. By Lemma~\ref{lem:compact-symmetric-radius}, for every
$\widetilde p\in\widetilde{\mathcal M}$,
\[
\operatorname{inj}_{\widetilde{\mathcal M}}(\widetilde p)
=\begin{cases}
\min_i\pi/\sqrt{k_i}=\pi/\sqrt k,&k>0,\\
+\infty,&k=0
\end{cases}
=T.
\]
The radius $110R_0$ used below is less than $T$,
since $110R_0\sqrt k\le110R_0\sqrt K\le110/1024<\pi$.

\emph{Step II. Proving that $\operatorname{inj}_{\mathcal M}(p)\ge4R_0$.}
Suppose $\operatorname{inj}_{\mathcal M}(p)<4R_0$.
Since $\operatorname{conj}(p)\ge T>4R_0$,
Lemma~\ref{lem:klingenberg} provides a geodesic loop at $p$
of length $2\operatorname{inj}_{\mathcal M}(p)<8R_0$.

The point $p$ may lie outside the feasible ball. We therefore
seek a nearby point $o$ with $B_g(o,100R_0)$ inside the feasible
ball. We will show that distinct lifts of $o$ are at least
$200R_0$ apart, whereas the loop forces two of them to be closer.

Choose $o$ on a minimizing geodesic from $x_{\reff}$ to $p$ with
\[
d_g(x_{\reff},o)=\min\{d_g(x_{\reff},p),r-100R_0\}.
\]
This choice is possible since $r\ge128R_0$. Along this geodesic,
\[
\begin{aligned}
d_g(p,o)=d_g(x_{\reff},p)-d_g(x_{\reff},o)=\max\{0,d_g(x_{\reff},p)-r+100R_0\}\le102R_0.
\end{aligned}
\]
For every $q\in B_g(o,100R_0)$, $d_g(x_{\reff},q)\le d_g(x_{\reff},o)+d_g(o,q)
<r-100R_0+100R_0=r$.

If $\operatorname{inj}_{\mathcal M}(o)<100R_0<T\le\operatorname{conj}(o)$,
Lemma~\ref{lem:klingenberg} would yield two distinct minimizing
geodesics from $o$ to a cut point in $B_g(o,100R_0)$.
Both endpoints lie in the feasible ball, contradicting uniqueness.
Hence $\operatorname{inj}_{\mathcal M}(o)\ge100R_0$.

We claim that any two distinct lifts of $o$ satisfy $\widetilde d(\widetilde o_i,\widetilde o_j)\ge200R_0$.

Otherwise, let $\widetilde q$ be the midpoint of a minimizing
segment between them. Both halves, oriented toward $\widetilde q$,
project to geodesics from $o$ to $\varpi(\widetilde q)$ of length
\[
\tfrac12\widetilde d(\widetilde o_i,\widetilde o_j)
<100R_0\le\operatorname{inj}_{\mathcal M}(o).
\]
The projected geodesics therefore coincide. Lifting their common
reverse path from $\widetilde q$ forces
$\widetilde o_i=\widetilde o_j$ by uniqueness of path lifting.

Now fix a lift $\widetilde p_1:=\widetilde p$ of $p$.
Lift the loop in both directions from $\widetilde p$, and denote
the endpoints by $\widetilde p_2,\widetilde p_3$.
By Lemma~\ref{lem:klingenberg}, the two minimizing halves meet
smoothly at the cut point, so both lifts are geodesics.

Parametrize both lifts at constant speed on $[0,1]$.
Their initial velocities are distinct because they project to
the initial velocities of the two distinct minimizing halves
from $p$. Both norms equal the loop length, which lies in $(0,8R_0)$.
By Step I, $\exp_{\widetilde p}$ maps these two velocities and
the zero vector to three distinct points. Thus
\[
\varpi(\widetilde p_i)=p,\
\widetilde d(\widetilde p,\widetilde p_i)<8R_0,\
\widetilde p_i\ne\widetilde p_j\ \text{for }i\ne j.
\]
From each $\widetilde p_i$, lift the same minimizing segment
from $p$ to $o$ and denote its endpoint by $\widetilde o_i$.
These endpoints are distinct, since reversing two lifts with
the same endpoint would identify their starting points.
As lifting preserves length,
\[
\begin{aligned}
\widetilde d(\widetilde p,\widetilde o_i)\le\widetilde d(\widetilde p,\widetilde p_i)
+\widetilde d(\widetilde p_i,\widetilde o_i)<8R_0+d_g(p,o)\le110R_0,\ i=1,2,3.
\end{aligned}
\]

The triangle inequality alone bounds each pairwise distance
by $220R_0$, which exceeds $200R_0$. To improve the bound
for at least one pair, we use all three vectors
\[
v_i:=\log_{\widetilde p}(\widetilde o_i),\
\|v_i\|=\widetilde d(\widetilde p,\widetilde o_i)<110R_0<T.
\]
They are well-defined by Step I. Expanding the squared norms
in $T_{\widetilde p}\widetilde{\mathcal M}$, we obtain
\[
\begin{aligned}
\sum_{i<j}\|v_i-v_j\|^2=2\sum_{i=1}^3\|v_i\|^2-2\sum_{i<j}\langle v_i,v_j\rangle=3\sum_{i=1}^3\|v_i\|^2
-\|\sum_{i=1}^3v_i\|^2\le9(110R_0)^2.
\end{aligned}
\]
Choose $i<j$ for which the squared distance is smallest. Then
\[
\|v_i-v_j\|^2\le\frac13\sum_{m<n}\|v_m-v_n\|^2
\le3(110R_0)^2.
\]

To bound the distance between the corresponding lifts, set
$v(t):=(1-t)v_i+tv_j$ for $0\le t\le1$. Then $\|v(t)\|\sqrt K
\le\bigl((1-t)\|v_i\|+t\|v_j\|\bigr)\sqrt K
\le110/1024<1/4$. By Lemma~\ref{lem:distance-comparison} on the cover and the
power series for $\sinh$, with the ratio taken as one at zero,
\[
\begin{aligned}
\|(d\exp_{\widetilde p})_{v(t)}\|\le\frac{\sinh(\|v(t)\|\sqrt K)}{\|v(t)\|\sqrt K}
\le\sum_{n=0}^{\infty}\frac{(1/4)^{2n}}{(2n+1)!}<\sum_{n=0}^{\infty}96^{-n}=\frac{96}{95}.
\end{aligned}
\]
Indeed, $(2n+1)!=\prod_{m=1}^n(2m)(2m+1)\ge6^n$,
strictly for $n\ge2$.

The curve $t\mapsto\exp_{\widetilde p}(v(t))$ joins
$\widetilde o_i$ to $\widetilde o_j$. Its length bounds
their distance, so
\[
\begin{aligned}
\widetilde d(\widetilde o_i,\widetilde o_j)\le\int_0^1\left\|\frac{d}{dt}
\exp_{\widetilde p}(v(t))\right\|dt=\int_0^1\|(d\exp_{\widetilde p})_{v(t)}(v_j-v_i)\|dt\le\frac{96}{95}\|v_j-v_i\|\le\frac{96}{95}\cdot110\sqrt3R_0.
\end{aligned}
\]
Since $\frac{96}{95}\cdot110\sqrt3R_0<200R_0$, this contradicts the separation of distinct lifts of $o$
and proves \textup{(i)}.

\emph{Step III. Proving that $T>2r$ and
$\operatorname{inj}_{\mathcal M}(x_{\reff})\ge r+2R_0$.}
In the second case of \textup{(ii)}, we need $\log_y(x_{\reff})$
even when $d_g(x_{\reff},y)>r$. We first show that $T>2r$
to rule out conjugate points at these distances and to bound
the curvature in terms of $r$.

Suppose $T\le2r$. Then $k>0$, and by Step I some compact
factor has maximum sectional curvature $k$.
By Lemma~\ref{lem:compact-symmetric-radius}, a closed geodesic
of length $2T$ passes through the corresponding component of
a lift of $x_{\reff}$. Fixing the other components and projecting
by $\varpi$, we obtain a unit-speed geodesic $c$ satisfying $c(0)=x_{\reff},\ c(t+2T)=c(t)$. The arc from $u:=c(-T/2)$ to $v:=c(T/2)$ lies in the feasible ball,
since
\[
d_g(x_{\reff},c(t))\le|t|\le T/2\le r,\ -T/2\le t\le T/2.
\]
If the first cut point $q$ along this arc occurred before
length $T$, then $d_g(u,q)<T\le\operatorname{conj}(u)$.
By Lemma~\ref{lem:cut-radius}, two distinct minimizing geodesics
would join $u$ to $q$, contradicting uniqueness in the feasible ball.
Thus
\[
d_g(u,c(-T/2+s))=s,\ 0\le s<T.
\]
Letting $s$ increase to $T$, we obtain $d_g(u,v)=T$ by continuity.
But the two arcs
\[
s\mapsto c(-T/2+s),\ s\mapsto c(-T/2-s),\ 0\le s\le T,
\]
both join $u$ to $v$ by periodicity. Both have length $T$,
and their initial velocities are opposite. This contradicts
the uniqueness of the minimizing geodesic in $\mathcal M$ between
the feasible points $u$ and $v$. Hence, $T>2r$. Now suppose that
\[
\ell:=\operatorname{inj}_{\mathcal M}(x_{\reff})
<r+2R_0<2r<T\le\operatorname{conj}(x_{\reff}).
\]
By Lemma~\ref{lem:klingenberg}, two distinct minimizing geodesics
of length $\ell$ join $x_{\reff}$ to a nearest cut point $q$.
If $\ell\le r$, then $q$ is feasible, contradicting uniqueness.

If $\ell>r$, let $u$ and $v$ be the points at distance $r$
from $x_{\reff}$ on the two geodesics. By
Lemma~\ref{lem:klingenberg}, the arc from $u$ through $q$ to $v$
is a geodesic, smooth at $q$. Its length satisfies
\[
d_g(u,q)+d_g(q,v)=2(\ell-r)<4R_0
\le\operatorname{inj}_{\mathcal M}(u),
\]
where the last inequality follows from \textup{(i)} since $u$
is feasible. Thus the arc minimizes from $u$ to $v$. Both
endpoints are feasible, but $d_g(x_{\reff},q)=\ell>r$,
contradicting geodesic convexity of the feasible ball.
This proves $\operatorname{inj}_{\mathcal M}(x_{\reff})\ge r+2R_0$.

\emph{Step IV. Proving the two strict inequalities in \textup{(ii)}.}
Fix $x,y,z$ satisfying one of the two cases in \textup{(ii)} and set
\[
p:=
\begin{cases}
x,&d_g(x,y)>R_0,\\
x_{\reff},&d_g(x,y)\le R_0\ \text{and}\ d_g(x_{\reff},y)>r.
\end{cases}
\]
In both cases, our goal is to prove $\langle-\frac{\log_y(p)}{d_g(y,p)},\log_y(z)\rangle_y<0$.

We express this inner product in terms of the derivative of
the distance to $p$ along the minimizing geodesic from $y$ to $z$.

Since $z\in D(x)$, we have
\[
\begin{cases}
d_g(p,z)\le R_0<d_g(p,y)&\text{in the first case},\\
d_g(p,z)\le r<d_g(p,y)&\text{in the second case}.
\end{cases}
\]
In particular, $y\ne z$. By the triangle inequality,
\[
\begin{aligned}
0<a:=d_g(y,z)\le d_g(y,x)+d_g(x,z)<3R_0,\ d_g(x_{\reff},y)\le d_g(x_{\reff},x)+d_g(x,y)<r+2R_0.
\end{aligned}
\]
By \textup{(i)}, $a<4R_0\le\operatorname{inj}_{\mathcal M}(y)$,
so $\log_y(z)$ is unique. Define the unit-speed minimizing geodesic
and the distance along it by $c(s):=\exp_y\left(\frac{s}{a}\log_y(z)\right),\
D(s):=d_g(p,c(s)),\ 0\le s\le a$.

Then $c(0)=y$, $c(a)=z$ and $d_g(c(s),z)=a-s$. In particular,
\[
D(a)<D(0),\ D(a)\le r,\ D(s)\le D(a)+a-s.
\]

To differentiate the distance away from $p$, we verify that
$c(s)$ stays inside the injectivity radius at $p$.
In the first case, \textup{(i)} implies
\[
D(s)\le R_0+a-s<4R_0\le\operatorname{inj}_{\mathcal M}(x).
\]
In the second case, $a\le d_g(y,x)+d_g(x,z)\le2R_0$, so
\[
\begin{aligned}
D(0)\le d_g(x_{\reff},x)+d_g(x,y)\le r+R_0,\ D(s)\le r+a-s<r+2R_0,\ 0<s\le a.
\end{aligned}
\]
Since $128R_0\le r$, the two cases and Step III imply
\[
D(s)<\min\{\operatorname{inj}_{\mathcal M}(p),2r\},\ 0\le s\le a.
\]
Thus $d_g(p,\cdot)^2$ is smooth near $y$, and reversing the
unique minimizing geodesic from $p$ to $y$ shows that
$\log_y(p)$ is unique. By Lemma~\ref{lem:first-variation} and
$\dot c(0)=\log_y(z)/a$,
\[
\begin{aligned}
D(0)D'(0)=\left.\frac{d}{ds}\frac12d_g(p,c(s))^2\right|_{s=0}=-\langle\log_y(p),\dot c(0)\rangle_y=-\frac1a\langle\log_y(p),\log_y(z)\rangle_y.
\end{aligned}
\]
Since $D(0)=d_g(y,p)>0$, we have $\langle-\frac{\log_y(p)}{d_g(y,p)},\log_y(z)\rangle_y
=aD'(0)$.
It thus suffices to prove that $D'(0)<0$. 

To relate $D'(0)$ to $D(a)<D(0)$, set $\omega:=\frac{\pi}{2r}$.
By Step III and the bounds on $D$, we have
\[
\sec_{\mathcal M}\le k<\omega^2,\
\omega D(a)\le\pi/2,\ \omega D(s)<\pi.
\]
Thus, whenever $D(s)>0$,
Lemma~\ref{lem:hessian-comparison} with upper curvature bound
$\omega^2$ implies
\[
D''(s)\ge\omega\cot(\omega D(s))\bigl(1-D'(s)^2\bigr).
\]
The cotangent is negative when $D(s)>r$, so this bound
does not ensure convexity of $D$ throughout the segment.
To cancel the sine in the denominator of the cotangent, set $h(s):=\cos(\omega D(s))$. Since $0<\omega D(0)<\pi$,
\[
h'(0)=-\omega\sin(\omega D(0))D'(0),\
D'(0)<0\ \Longleftrightarrow\ h'(0)>0.
\]
For $D(s)>0$, the coefficient of $D''(s)$ in $h''(s)$ is
negative. Substituting the lower bound on $D''(s)$, we obtain
\[
\begin{aligned}
h''(s)
&=-\omega^2\cos(\omega D(s))D'(s)^2
-\omega\sin(\omega D(s))D''(s)\\
&\le-\omega^2\cos(\omega D(s))D'(s)^2
-\omega^2\cos(\omega D(s))(1-D'(s)^2)=-\omega^2h(s).
\end{aligned}
\]
If $D(s_0)=0$, then $c(s_0)=p$. Since $c$ is unit-speed and
minimizing, $D(s)=|s-s_0|$ and $h(s)=\cos(\omega(s-s_0))$.
Thus, in all cases $h''(s)+\omega^2h(s)\le0,\ 0\le s\le a$.

To isolate $h'(0)$ without introducing $h'(a)$, choose $w(s):=\sin(\omega(a-s))$. Since $0<a<3R_0<r$, we have $0<\omega a<\pi/2$.
Hence $w\ge0$ on $[0,a]$. The choice $w(a)=0$ eliminates the
boundary term involving $h'(a)$, while $w''=-\omega^2w$ ensures that
\[
\begin{aligned}
\frac{d}{ds}\bigl(h'(s)w(s)-h(s)w'(s)\bigr)=h''(s)w(s)-h(s)w''(s)=w(s)\bigl(h''(s)+\omega^2h(s)\bigr)\le0.
\end{aligned}
\]
Integrating over $[0,a]$ and using $w'(s)=-\omega\cos(\omega(a-s))$,
we obtain
\[
\begin{aligned}
0\ge\bigl[h'(s)w(s)-h(s)w'(s)\bigr]_0^a=\omega h(a)-h'(0)\sin(\omega a)-\omega h(0)\cos(\omega a).
\end{aligned}
\]
Since $D(a)\le r$ and $D(a)<D(0)<2r$, the monotonicity of cosine
on $[0,\pi]$ implies
\[
h(a)\ge\cos(\omega r)=0,\ h(a)>h(0).
\]
Using $0<\cos(\omega a)<1$ in the boundary inequality, we find
\[
\begin{aligned}
h'(0)\sin(\omega a)
&\ge\omega\bigl(h(a)-h(0)\cos(\omega a)\bigr)\\
&=\omega h(a)(1-\cos(\omega a))
+\omega(h(a)-h(0))\cos(\omega a)>0.
\end{aligned}
\]
Thus $h'(0)>0$ since $\sin(\omega a)>0$. Substituting back
into the expression for the inner product, we conclude that
\[
\langle-\frac{\log_y(p)}{d_g(y,p)},\log_y(z)\rangle_y
=aD'(0)=-\frac{a h'(0)}{\omega\sin(\omega D(0))}<0.
\]
Taking $p=x$ in the first case and $p=x_{\reff}$ in the second
proves \textup{(ii)}.
\end{proof}

\begin{proof}[Proof of Lemma~\ref{lem:extended-ray-taylor}]
Fix $q\in\log_b\mathcal L$ and $0\le t\le\lambda$. Set
$c(u)=\exp_b(uq)$ for $0\le u\le\lambda$. Our goal is to prove $|F(c(t))-F(b)-t\langle n,q\rangle_b|
\le\frac{t}{20d}h_b(n)$.
To express the remainder as an integral, we first need to
differentiate $F(c(u))=\langle\xi,\log_y(c(u))\rangle_y$.
We therefore check that $d_g(y,c(u))<\operatorname{inj}_{\mathcal M}(y)$
for every $0\le u\le\lambda$.

\emph{Step I. We reduce the Taylor remainder to a bound on the
derivative of the transported gradient.}

Write $a=\log_b(p)$. Since $q\in\log_b\mathcal L$ and
$\lambda<1$, geodesic convexity ensures that $c(u)\in\mathcal L$.
By the diameter bound and the assumption on $d_g(b,p)$,
$\|q\|_b\le2R_0$ and $\|a\|_b\le2\lambda R_0$. Hence
\[
\begin{aligned}
d_g(b,c(u))=&u\|q\|_b\le2\lambda R_0,\\ 
d_g(b,y)\le &s\|a\|_b\le2(1+\chi)\lambda R_0,\\ 
d_g(c(u),y)\le &d_g(c(u),b)+d_g(b,y)
\le2(2+\chi)\lambda R_0<2R_0.
\end{aligned}
\]
Here we used $\lambda<1/4$ and $\chi<1$ from the parameter
choices in Theorem~\ref{main:query-complexity}.
Also, $128R_0\le r$ and $R_0\sqrt K\le1/1024$.
Since $b,c(u)\in\overline B(x_{\reff},r)$ and
$d_g(x_{\reff},y)\le r+d_g(b,y)<r+2R_0$,
Lemma~\ref{lem:ball-separation}(i) bounds all three injectivity
radii from below by $4R_0$.

In particular, $\log_b(y)=sa$ since $\|sa\|_b<4R_0$.
Since $d_g(c(u),y)<2R_0$ and both injectivity radii are at least $4R_0$,
the minimizing segment is unique and the differentials of the
exponential maps at the two minimizing logarithms are invertible.
By Lemma~\ref{lem:cut-radius} applied to $(c(u),y)$ and $(y,c(u))$,
both logarithms are smooth near the respective pairs.
The squared distance is smooth as the squared norm of either logarithm.

To compare the gradients at $c(u)$ and $b$, define $n_u:=P_{c(u)\to b}\operatorname{grad}F(c(u))\in T_b\mathcal M,
\ n_0=n$, where parallel transport follows $c$. Since $c$ is a geodesic,
$\dot c(u)=P_{b\to c(u)}q$. Parallel transport preserves the
inner product, so $\frac{d}{du}F(c(u))
=\langle\operatorname{grad}F(c(u)),\dot c(u)\rangle_{c(u)}
=\langle n_u,q\rangle_b$. Integrating and subtracting $t\langle n,q\rangle_b$, we obtain
\[
\begin{aligned}
|F(c(t))-F(b)-t\langle n,q\rangle_b|
=\left|\int_0^t\langle n_u-n,q\rangle_b\ du\right|\le\int_0^t h_b(n_u-n)\ du,
\end{aligned}
\]
where the inequality follows from $q\in K_b$ and the definition
of $h_b$.

We claim that
\begin{equation}\label{app:ray-gradient-goal}
h_b(n_u')\le\frac{h_b(n_u)}{12d\lambda},
\ 0\le u\le\lambda.
\end{equation}
To see why this suffices, suppose for the moment that
\eqref{app:ray-gradient-goal} holds. Since $u\mapsto n_u$ is
smooth and $h_b$ is a norm, $H:=\max_{0\le u\le\lambda}h_b(n_u)$
exists. Then
\[
\begin{aligned}
h_b(n_u-n)=h_b\left(\int_0^u n_\rho'\ d\rho\right)
\le\int_0^u h_b(n_\rho')\ d\rho
\le\frac{uH}{12d\lambda},\ 
h_b(n_u)\le h_b(n)+h_b(n_u-n)
\le h_b(n)+\frac{H}{12d}.
\end{aligned}
\]
Taking the maximum over $u$ in the second line, we have
$H\le h_b(n)+H/(12d)$, so $H\le12d h_b(n)/(12d-1)$.
Substituting the first line into the integral for the
remainder and using $t\le\lambda$, we obtain
\[
\begin{aligned}
|F(c(t))-F(b)-t\langle n,q\rangle_b|\le\int_0^t\frac{uH}{12d\lambda}\ du
=\frac{t^2H}{24d\lambda}\le\frac{t}{2(12d-1)}h_b(n)
\le\frac{t}{20d}h_b(n),
\end{aligned}
\]
where $2(12d-1)\ge20d$ since $d\ge2$.
It remains to prove \eqref{app:ray-gradient-goal}.

\emph{Step II. We express $n_u'$ as a derivative with respect
to the endpoint of a geodesic.}

Recall that $F(w)=\langle\xi,\log_y(w)\rangle_y$.
To recover this inner product by first variation, let
$y(v)=\exp_y(v\xi)$ for real $v$ near zero. Since
\[
d_g(c(u),y(v))
\le2(2+\chi)\lambda R_0+|v|\|\xi\|_y,
\]
we have $d_g(c(u),y(v))<2R_0$ uniformly in $u$ for sufficiently
small $|v|$. Since $c(u)$ is feasible,
$d_g(x_{\reff},y(v))\le r+d_g(c(u),y(v))<r+2R_0$.
By Lemma~\ref{lem:ball-separation}\textup{(i)}, the injectivity
radii at $c(u)$ and $y(v)$ are both at least $4R_0$.
Thus, as in Step~I, Lemma~\ref{lem:cut-radius} applies in both
directions, so the minimizing logarithms and the squared distance
are smooth near $(c(u),y(v))$.

As $\dot y(0)=\xi$, Lemma~\ref{lem:first-variation} at the
two endpoints implies that, for $w$ near $c(u)$,
\[
\begin{aligned}
\left.\partial_v\frac{d_g(w,y(v))^2}{2}\right|_{v=0}=-\langle\xi,\log_y(w)\rangle_y=-F(w),\ 
\operatorname{grad}_w\frac{d_g(w,y(v))^2}{2}=-\log_w(y(v)).
\end{aligned}
\]
The metric at $w$ is independent of $v$, so smoothness of the
squared distance allows us to interchange the two derivatives.
Consequently,
\[
\operatorname{grad}F(w)
=-\left.\partial_v\left(
\operatorname{grad}_w\frac{d_g(w,y(v))^2}{2}\right)\right|_{v=0}
=\left.\partial_v\log_w(y(v))\right|_{v=0}.
\]

To take the derivative with respect to $u$ in $T_b\mathcal M$, set
\[
a_u(v):=P_{c(u)\to b}\log_{c(u)}(y(v)),
\ a_u:=a_u(0),\ a_0=\log_b(y)=sa.
\]
Taking $w=c(u)$ in the gradient identity and using the
independence of $P_{c(u)\to b}$ from $v$, we obtain
\[
n_u=\left.\partial_v a_u(v)\right|_{v=0}.
\]
For fixed $v$, the endpoint $y(v)$ is independent of $u$ and
$d_g(c(u),y(v))\sqrt K\le2R_0\sqrt K<\pi$.
With initial point $b$, initial velocity $q$ and endpoint $y(v)$,
\eqref{app:moving-log-jacobi} reads
\[
\partial_u a_u(v)=-\psi(T_{a_u(v)})q,
\ T_w V:=\mathcal R_b(V,w)w,\ w,V\in T_b\mathcal M.
\]
Evaluating at $v=0$ and differentiating in $v$ at zero,
respectively, we find
\[
\begin{aligned}
a_u'=-\psi(T_{a_u})q,\ 
n_u'=\left.\partial_v\partial_u a_u(v)\right|_{v=0}
=-\left.\partial_v\bigl(\psi(T_{a_u(v)})q\bigr)\right|_{v=0}.
\end{aligned}
\]
The second line uses the smoothness of $(u,v)\mapsto a_u(v)$
to commute its partial derivatives.

Thus, to prove \eqref{app:ray-gradient-goal}, it suffices to show
that for $w=a_u(v)$ and $w'=a_u$,
\[
h_b\bigl((\psi(T_w)-\psi(T_{w'}))q\bigr)
\le\frac{h_b(w-w')}{12d\lambda}.
\]
Indeed, after division by $|v|$, the two sides converge to
$h_b(n_u')$ and $h_b(n_u)/(12d\lambda)$ as $v\to0$.
We will prove this estimate near $a_0$ and use the equation
for $a_u'$ to show that $a_u$ stays in that neighborhood.

To compare $\psi(T_w)$ and $\psi(T_{w'})$, we use
\eqref{app:cotangent-series}. For $w\in T_b\mathcal M$,
$T_w$ is self-adjoint by Lemma~\ref{lem:curvature-symmetries},
and the sectional curvature bound implies
\[
|\langle T_w V,V\rangle_b|
\le K\bigl(\|w\|_b^2\|V\|_b^2-\langle w,V\rangle_b^2\bigr)
\le K\|w\|_b^2\|V\|_b^2.
\]
Taking $V$ to be a unit eigenvector shows that all eigenvalues
of $T_w$ lie in $(-1,1)$ whenever $K\|w\|_b^2<1$.
For such $w$, with $I$ the identity on $T_b\mathcal M$, write
\[
J_m(w):=\left(I-\frac{T_w}{\pi^2m^2}\right)^{-1},
\ m\ge1,\ \psi(T_w)=I-2\sum_{m\ge1}(J_m(w)-I).
\]
By Lemma~\ref{lem:cotangent-operator}, the series converges
absolutely in every induced operator norm. Thus, if also
$K\|w'\|_b^2<1$, then
\[
(\psi(T_w)-\psi(T_{w'}))q
=-2\sum_{m\ge1}(J_m(w)-J_m(w'))q.
\]
To see which norms we need, write
\[
J_m(w)-J_m(w')
=J_m(w)\bigl(J_m(w')^{-1}-J_m(w)^{-1}\bigr)J_m(w').
\]
The right factor acts on $q\in K_b$. In the dual norm $h_b$,
self-adjointness lets us move the left factor to the test
vector in $K_b$. We therefore need bounds on $\|J_m(w)\|_{K_b}$
near $a_0$, starting with $w=a_0$. We also need
$\|\psi(T_{a_0})\|_{K_b}$ to bound the initial speed
$\|a_0'\|_{K_b}$.

\emph{Step III. We bound $\|\psi(T_{a_0})\|_{K_b}$ by extending
the polynomial estimate from $[0,1]$ to $s$.}

Since $\operatorname{diam}(\mathcal L)\le2R_0$ and
$R_0\sqrt K\le1/1024$, we may take $R=R_0$ and $z=b$ in
Lemmas~\ref{lem:curvature-products}--\ref{lem:distance-hessian}.
Recall $G=d-1$ and $N=N(C_d)$ from \eqref{app:degree-gauge}.
We will keep $G+\lfloor d/3\rfloor$ powers of $T_a$ so that
the remaining powers absorb the prefactor in
Lemma~\ref{lem:curvature-products}.
Set $D:=2(G+\lfloor d/3\rfloor),\ B_N:=DN^2$. In this step and the next, we prove the two bounds
\begin{equation}\label{app:ray-initial}
\max\{\|\psi(T_{a_0})\|_{K_b},\|J_m(a_0)\|_{K_b}\}
\le9B_N,\ m\ge1.
\end{equation}

For $0\le\rho\le1$, geodesic convexity implies that
$\rho a\in\log_b\mathcal L$. Since $T_{\rho a}=\rho^2T_a$,
the second inequality in \eqref{app:jacobi-gauge} at $\rho a$
with $t=\theta$ reads
\[
\|\psi((\rho\theta)^2T_a)-\theta\psi(\rho^2T_a)\|_{K_b}
\le2.05N^2,\ 0\le\rho,\theta\le1.
\]
For $s>1$, $sa$ need not belong to $\log_b\mathcal L$.
We approximate $\psi(\rho^2T_a)-I$ by an even polynomial $P$.
We can then extend the bound on $P(\rho\theta)-\theta P(\rho)$
to $\rho=s$ by Lemma~\ref{lem:chebyshev-extension} and bound
$P(s)$ by Lemma~\ref{lem:even-polynomial}.

For $0\le\tau\le1+\chi$, we have
$K\tau^2\|a\|_b^2\le4(1+\chi)^2\lambda^2 K R_0^2<1$.
Expanding on each of the finitely many eigenspaces of $T_a$,
we obtain the absolutely convergent geometric series
\[
J_m(\tau a)-I
=\sum_{j\ge1}\left(\frac{\tau^2 T_a}{\pi^2m^2}\right)^j.
\]
Since $J_m(\tau a)=J_1(\tau a/m)$, truncating the series for
$J_1(\tau a)-I$ at $j=D/2$ and then using
\eqref{app:cotangent-series} leads to the polynomials
\[
Q(\tau):=\sum_{j=1}^{D/2}\left(\frac{\tau^2 T_a}{\pi^2}\right)^j,
\ P(\tau):=-2\sum_{m\ge1}Q(\tau/m).
\]
Both are even, have degree at most $D$ and vanish at zero.
Each coefficient of $P$ is finite since
$\sum_{m\ge1}m^{-2j}<\infty$ for $j\ge1$.

To bound the omitted powers $T_a^j$ in the $K_b$-norm,
take $\ell=2\lambda R_0$ and $v_i=w_i=a$ in
Lemma~\ref{lem:curvature-products}. We have $a\in K_b$,
$\|a\|_b\le\ell\le2R_0$ and
$D_i V=\mathcal R_b(a,V)a=-T_a V$.

Set $X:=32\sqrt d C_d$ and $\beta:=4K\ell^2=16K\lambda^2R_0^2$.
Since $\kappa_b\le C_d$ by \eqref{app:curvature-gauge},
the product bound implies
\[
\|T_a^j\|_{K_b}
\le\sqrt d X^G\beta^{j-G}
\le(X^3\beta)^{j-G},\ j>D/2.
\]
For the last inequality, $X\ge\sqrt d$ and
$3(j-G)\ge3\lfloor d/3\rfloor+3\ge d+1$, so
$\sqrt d X^G\le X^d\le X^{3(j-G)}$.
Substituting $C_d\le432d^3L^3$, $KR_0^2\le2^{-20}$ and
$\lambda=2^{-10}d^{-10}L^{-14}$, we obtain
\[
X^3\beta
\le\frac{16(32\cdot432)^3}{2^{40}}d^{-19/2}L^{-19}
\le2^6 d^{-19/2}L^{-19}<2^{-33},
\]
where $d\ge2$ and $L\ge3$. Since $\tau<\pi$ and $j-G\ge1$ for $j>D/2$, the two
truncation errors satisfy
\[
\begin{aligned}
\|J_m(\tau a)-I-Q(\tau/m)\|_{K_b}\le&\sum_{j>D/2}
\left(\frac{\tau}{\pi m}\right)^{2j}\|T_a^j\|_{K_b}\le\frac{1}{m^2}\sum_{j>D/2}2^{-33(j-G)}
\le\frac{2^{-32}}{m^2},\\
\|\psi(\tau^2T_a)-I-P(\tau)\|_{K_b}\le&2\sum_{m\ge1}\|J_m(\tau a)-I-Q(\tau/m)\|_{K_b}\le2^{-31}\sum_{m\ge1}m^{-2}\le2^{-30}.
\end{aligned}
\]
The second estimate uses \eqref{app:cotangent-series} and
$\sum_{m\ge1}m^{-2}=\pi^2/6<2$ by
Lemma~\ref{lem:cotangent-scalar}.

In the estimate at $\rho a$, the identity operators contribute
$(1-\theta)I$ and the two errors contribute at most
$(1+\theta)2^{-30}$. Thus, for $0\le\rho,\theta\le1$,
\[
\begin{aligned}
\|P(\rho\theta)-\theta P(\rho)\|_{K_b}\le\|\psi((\rho\theta)^2T_a)-\theta\psi(\rho^2T_a)\|_{K_b}+1-\theta+(1+\theta)2^{-30}\le2.05N^2+1-\theta+2^{-29}.
\end{aligned}
\]

For fixed $\theta$, the map $\rho\mapsto P(\rho\theta)-\theta P(\rho)$
is a polynomial of degree at most $D$. The factor in
Lemma~\ref{lem:chebyshev-extension} satisfies
\[
\cosh\bigl(D\operatorname{arcosh}(1+2\chi)\bigr)
\le\cosh(2D\sqrt\chi)
\le\cosh(1/18)<1.002.
\]
Indeed, $\cosh(2\sqrt\chi)\ge1+2\chi$, and
$2D\sqrt\chi\le 2(8d/3)/(32dL)\le1/18$.
The hypothesis $s\le1+\chi$ allows us to evaluate the polynomial
at $\rho=s$. Using $N\ge9$ from \eqref{app:curvature-gauge}, we get
\[
\|P(s\theta)-\theta P(s)\|_{K_b}
\le1.002(2.05N^2+1+2^{-29})
\le M_0,\ M_0:=2.1N^2.
\]
The polynomial $\theta\mapsto P(s\theta)$ is even and vanishes
at zero. Lemma~\ref{lem:even-polynomial} with degree bound $D$
therefore yields
\[
\|P(s)\|_{K_b}\le4DM_0,
\ \|P(s\theta)\|_{K_b}\le3D^2M_0\theta^2,\ 0\le\theta\le1.
\]
Substituting the first bound into the approximation at $\tau=s$
proves the first part of \eqref{app:ray-initial} because
$B_N=DN^2\ge162$ and $\|\psi(T_{a_0})\|_{K_b}
\le1+\|P(s)\|_{K_b}+2^{-30}
\le1+8.4B_N+2^{-30}\le9B_N$.

\emph{Step IV. We recover $Q(s/m)$ from $P$ to bound
$\|J_m(a_0)\|_{K_b}$.}
By the first truncation estimate in Step III at $\tau=s$,
\[
\|J_m(a_0)\|_{K_b}\le1+\|Q(s/m)\|_{K_b}+2^{-32}m^{-2}.
\]
Thus, it suffices to prove $\|Q(s/m)\|_{K_b}\le4DM_0$.
Evaluating the definition of $P$ at $s/m$, we have
\[
-\frac12 P(s/m)=\sum_{j\ge1}Q(s/(mj)).
\]
Since the lowest possible power in $Q$ is two, we have $\|Q(s/m)\|_{K_b}
\le\frac{1}{m^2}\sum_{j=1}^{D/2}
\left(\frac{s}{\pi}\right)^{2j}\|T_a^j\|_{K_b}$. Hence, the sequence $(Q(s/m))_{m\ge1}$ satisfies the hypothesis
of Lemma~\ref{lem:mobius-multiples}. Inverting the sum, we have
\[
-2Q(s/m)=\sum_{i\ge1}\mu(i)P(s/(mi)).
\]
The quadratic bound from Step III has a factor $D^2$.
We use it only for $i>2D$, where summing $i^{-2}$ saves a
factor of $D$. For $i\le2D$, we use the estimate for
$P(s\theta)-\theta P(s)$ at $\theta=1/(mi)$.

Indeed, adding and subtracting $P(s)/(mi)$, we have
\[
\begin{aligned}
\sum_{i=1}^{2D}\mu(i)P(s/(mi))
&=\sum_{i=1}^{2D}\mu(i)
\left(P(s/(mi))-\frac{P(s)}{mi}\right)
+\frac{P(s)}{m}\sum_{i=1}^{2D}\frac{\mu(i)}{i}.
\end{aligned}
\]
By \eqref{app:mobius-function}, $|\mu(i)|\le1$.
Lemma~\ref{lem:gram-inequality} with $h=2D$ bounds
$\left|\sum_{i=1}^{2D}\mu(i)/i\right|$ by $1$. Hence
\[
\left\|\sum_{i=1}^{2D}\mu(i)P(s/(mi))\right\|_{K_b}
\le2DM_0+\frac{\|P(s)\|_{K_b}}{m}
\le6DM_0.
\]
For the remaining terms, the quadratic estimate yields
\[
\begin{aligned}
\left\|\sum_{i>2D}\mu(i)P(s/(mi))\right\|_{K_b}\le\frac{3D^2M_0}{m^2}\sum_{i>2D}i^{-2}\le\frac{3D^2M_0}{m^2}\int_{2D}^\infty x^{-2}\ dx
\le\frac32DM_0.
\end{aligned}
\]
Substituting both estimates into the inversion formula, we find
\[
2\|Q(s/m)\|_{K_b}\le(6+3/2)DM_0\le8DM_0.
\]
Consequently,
$\|J_m(a_0)\|_{K_b}\le1+4DM_0+2^{-32}m^{-2}\le9B_N$,
which completes \eqref{app:ray-initial}.

\emph{Step V. We bound the change in $\psi(T_w)q$ in both
$\|\cdot\|_{K_b}$ and $h_b$.}

By Step II and \eqref{app:ray-initial},
$\|a_0'\|_{K_b}\le9B_N\|q\|_{K_b}\le9B_N$.
A speed bound of $10B_N$ over $[0,\lambda]$ would keep $a_u$
within $10\lambda B_N$ of $a_0$. We therefore consider
$w,w'\in T_b\mathcal M$ satisfying
\[
\max\{\|w-a_0\|_{K_b},\|w'-a_0\|_{K_b}\}\le10\lambda B_N.
\]
Set $C_N:=16N^3$, so $\|\mathcal R_b\|_{K_b}\le C_N$
by \eqref{app:curvature-gauge}. We will prove that
\[
\nu\bigl((\psi(T_w)-\psi(T_{w'}))q\bigr)
\le80C_NB_N^2\nu(w-w'),
\ \nu\in\{\|\cdot\|_{K_b},h_b\}.
\]
To compare the coefficient with $1/(12d\lambda)$ in Step II,
we first verify that
\[
\Gamma:=d\lambda C_N B_N^2
=\frac{16D^2N^7}{1024d^9L^{14}}<10^{-3}.
\]
For $d=2,3,4$, the triples $(L,N,D)$ from
\eqref{app:degree-gauge} and the definition of $D$ are
$(3,9,2)$, $(4,23,6)$ and $(4,35,8)$, respectively.
Substitution yields $\Gamma<0.00092$ in all three cases.
For $d\ge5$, \eqref{app:curvature-gauge} implies $N\le2.4dL$.
Since $D\le8d/3$ and $L\ge5$,
\[
\Gamma\le\frac{16(8d/3)^2(2.4dL)^7}{1024d^9L^{14}}
\le\frac{16(8/3)^2(2.4)^7}{1024\cdot5^7}<10^{-3}.
\]

We first bound $J_m(w)$ throughout the neighborhood.
Since $a_0=sa$, $a\in K_b$, $\chi=1/(1024d^2L^2)$ and
$\lambda B_N=\Gamma/(dC_NB_N)\le\Gamma/d$, we have
\[
\max\{\|w\|_{K_b},\|w'\|_{K_b}\}
\le1+\chi+10\lambda B_N
\le1+\chi+10\Gamma/d<6/5.
\]
Every vector in $K_b$ has Riemannian norm at most $2R_0$.
Thus $\|w\|_b,\|w'\|_b\le12R_0/5$ and
$K(12R_0/5)^2<1$, so both inverses below exist.
Substituting $J_m(w)^{-1}=I-T_w/(\pi^2m^2)$ into the
factorization in Step II, we obtain
\begin{equation}\label{app:ray-resolvent}
\begin{aligned}
J_m(w)-J_m(w')=J_m(w)\bigl(J_m(w')^{-1}-J_m(w)^{-1}\bigr)J_m(w')=\frac{J_m(w)(T_w-T_{w'})J_m(w')}{\pi^2m^2}.
\end{aligned}
\end{equation}

For $V\in T_b\mathcal M$, subtracting and adding
$\mathcal R_b(V,w')w$ yields
\[
(T_w-T_{w'})V
=\mathcal R_b(V,w-w')w+\mathcal R_b(V,w')(w-w').
\]
By \eqref{app:trilinear-bound}, taking the supremum over
$V\in K_b$ yields
\[
\|T_w-T_{w'}\|_{K_b}
\le C_N(\|w\|_{K_b}+\|w'\|_{K_b})\|w-w'\|_{K_b}
\le\frac{12}{5}C_N\|w-w'\|_{K_b}.
\]
Taking $w'=a_0$ in \eqref{app:ray-resolvent} and using
$\|J_m(a_0)\|_{K_b}\le9B_N$ from \eqref{app:ray-initial}, we have
\[
\begin{aligned}
\|J_m(w)\|_{K_b}\le9B_N+
\frac{\|J_m(w)\|_{K_b}(12/5)C_N(10\lambda B_N)(9B_N)}
{\pi^2m^2}=9B_N+\frac{216\Gamma}{d\pi^2m^2}\|J_m(w)\|_{K_b}.
\end{aligned}
\]
Since $216\Gamma/(d\pi^2m^2)<1/10$, we have
$\|J_m(w)\|_{K_b}<9B_N/(1-1/10)=10B_N$.
The same bound holds for $w'$. For the $K_b$-norm, substituting these bounds into
\eqref{app:ray-resolvent} and using $\|q\|_{K_b}\le1$ yields
\[
\|(J_m(w)-J_m(w'))q\|_{K_b}
\le\frac{(10B_N)^2}{\pi^2m^2}\frac{12}{5}C_N\|w-w'\|_{K_b}.
\]

For the dual norm, we need $h_b(w-w')$ on the right.
To pair $w-w'$ with a vector whose $K_b$-norm we can bound,
we use Lemma~\ref{lem:curvature-symmetries}.
For $U,V\in T_b\mathcal M$, interchange the two pairs of
arguments in the first term and use skew-symmetry in both
pairs in the second term. Then
\[
\begin{aligned}
\langle U,\mathcal R_b(V,w-w')w\rangle_b
&=\langle w-w',\mathcal R_b(w,U)V\rangle_b,\\
\langle U,\mathcal R_b(V,w')(w-w')\rangle_b
&=-\langle w-w',\mathcal R_b(V,w')U\rangle_b=\langle w-w',\mathcal R_b(w',V)U\rangle_b.
\end{aligned}
\]
By the definition of $h_b$, normalizing any nonzero $V$ by
$\|V\|_{K_b}$ shows that
$|\langle U,V\rangle_b|\le h_b(U)\|V\|_{K_b}$.
The inequality also holds for $V=0$. Hence
\[
\begin{aligned}
|\langle U,(T_w-T_{w'})V\rangle_b|\le h_b(w-w')
\|\mathcal R_b(w,U)V+\mathcal R_b(w',V)U\|_{K_b}\le\frac{12}{5}C_N h_b(w-w')\|U\|_{K_b}\|V\|_{K_b},
\end{aligned}
\]
where the last line uses \eqref{app:trilinear-bound} and
$\|w\|_{K_b}+\|w'\|_{K_b}\le12/5$.

Since $T_w$ is self-adjoint, so is $J_m(w)$.
For $U\in K_b$, we can thus move $J_m(w)$ to $U$
in the inner product below. By \eqref{app:ray-resolvent},
\[
\begin{aligned}
|\langle U,(J_m(w)-J_m(w'))q\rangle_b|=\frac{|\langle J_m(w)U,(T_w-T_{w'})J_m(w')q\rangle_b|}
{\pi^2m^2}\le\frac{(10B_N)^2}{\pi^2m^2}\frac{12}{5}C_N h_b(w-w'),
\end{aligned}
\]
since $\|J_m(w)U\|_{K_b},\|J_m(w')q\|_{K_b}\le10B_N$.
Taking the supremum over $U\in K_b$ bounds
$h_b((J_m(w)-J_m(w'))q)$ by the same expression.

For either $\nu=\|\cdot\|_{K_b}$ or $\nu=h_b$, substituting
the corresponding bound into the series in Step II yields
\[
\begin{aligned}
\nu\bigl((\psi(T_w)-\psi(T_{w'}))q\bigr)&\le2\sum_{m\ge1}\nu\bigl((J_m(w)-J_m(w'))q\bigr)\le2(10B_N)^2\frac{12}{5}C_N\nu(w-w')
\sum_{m\ge1}\frac{1}{\pi^2m^2}\\
&=80C_NB_N^2\nu(w-w'),
\end{aligned}
\]
where $\sum_{m\ge1}1/(\pi^2m^2)=1/6$ by
Lemma~\ref{lem:cotangent-scalar}.

\emph{Step VI. We show that $a_u$ stays in the neighborhood
and prove \eqref{app:ray-gradient-goal}.}

As long as $\|a_u-a_0\|_{K_b}\le10\lambda B_N$, we may take
$w=a_u$ and $w'=a_0$ in the $K_b$-norm estimate of Step V.
Using $a_u'=-\psi(T_{a_u})q$ and \eqref{app:ray-initial},
we obtain
\[
\begin{aligned}
\|a_u'\|_{K_b}
&\le\|\psi(T_{a_0})q\|_{K_b}
+\|(\psi(T_{a_u})-\psi(T_{a_0}))q\|_{K_b}\\
&\le9B_N+80C_NB_N^2(10\lambda B_N)
=(9+800\Gamma/d)B_N<10B_N.
\end{aligned}
\]
If $\|a_u-a_0\|_{K_b}$ reached $10\lambda B_N$ on $[0,\lambda]$,
continuity would ensure a first such time $u_*>0$. The speed
bound would hold on $[0,u_*]$, so
\[
10\lambda B_N=\|a_{u_*}-a_0\|_{K_b}
\le\int_0^{u_*}\|a_u'\|_{K_b}\ du
<10u_* B_N\le10\lambda B_N,
\]
a contradiction. Thus $\|a_u-a_0\|_{K_b}<10\lambda B_N$
for every $u\in[0,\lambda]$.

Fix any such $u$. Since $a_u(v)\to a_u$ as $v\to0$, the strict
inequality ensures that $a_u(v)$ also lies in the neighborhood
for all sufficiently small $|v|$. Taking $w=a_u(v)$ and $w'=a_u$
in the dual estimate of Step V, we have, for $v\ne0$,
\[
h_b\left(\frac{(\psi(T_{a_u(v)})-\psi(T_{a_u}))q}{v}\right)
\le80C_NB_N^2 h_b\left(\frac{a_u(v)-a_u}{v}\right).
\]
By Step II, the two difference quotients converge to $-n_u'$
and $n_u$, respectively. Since $h_b$ is continuous and even, we have $h_b(n_u')
\le80C_NB_N^2 h_b(n_u)
=\frac{80\Gamma}{d\lambda}h_b(n_u)
\le\frac{h_b(n_u)}{12d\lambda}$, where $80\Gamma<0.08<1/12$.
This proves \eqref{app:ray-gradient-goal}. Substituting it into
the integral estimate in Step I proves
\[
\left|F\bigl(\exp_b(tq)\bigr)-F(b)-t\langle n,q\rangle_b\right|
\le\frac{t}{20d}h_b(n).\qedhere
\]
\end{proof}

\section{Proofs of Lemmas in Appendix \ref{app:proofs_thm}}\label{app:complexity-lemma-proofs}

We use the notation and parameter choices of Appendix~\ref{app:proofs_thm}.

\begin{proof}[Proof of Lemma~\ref{loc:round}]
Fix any inner iteration $j$ reached in outer iteration $k$.
Our goal is to prove $j\le10d^2\log(8C_0)$.
Since $\beta_*=1/(8C_0)$, it suffices to show that
\[
\beta_*^d
\le\frac{\operatorname{vol}(E_{k,j})}
{\operatorname{vol}(E_{k,0})}
\le e^{-j/(10d)}.
\]
Indeed, taking logarithms yields
$-d\log(8C_0)\le-j/(10d)$, or equivalently $j\le10d^2\log(8C_0)$.

\emph{Step I. Upper bounding the volume ratio.}

Each of the preceding $j$ inner iterations ended in a cut,
since passing all the tests would have ended outer iteration
$k$. By Lemmas~\ref{lem:length-cut-ellipsoid}
and~\ref{lem:failed-test-ellipsoid}, either cut reduces the
volume by a factor of at most $e^{-1/(10d)}$. Multiplying the
$j$ ratios, we obtain
\begin{equation}\label{app:query-volume-upper}
\frac{\operatorname{vol}(E_{k,j})}
{\operatorname{vol}(E_{k,0})}
=\prod_{\ell=0}^{j-1}
\frac{\operatorname{vol}(E_{k,\ell+1})}
{\operatorname{vol}(E_{k,\ell})}
\le e^{-j/(10d)}.
\end{equation}
For $j=0$, the empty product equals $1$.

\emph{Step II. Lower bounding the volume ratio.}

Both the base point $x_k$ and the target set $\mathcal L_k$
are fixed throughout the outer iteration. By \eqref{b:state}
and convexity of $E_{k,j}$,
\[
\beta_* A_{k,0}B_2\subseteq
\operatorname{conv}(\log_{x_k}\mathcal L_k)
\subseteq E_{k,j}.
\]
Since $a_{k,0}=0$, we have $E_{k,0}=A_{k,0}B_2$.
Scaling by $\beta_*$ multiplies volume by $\beta_*^d$, so
\[
\operatorname{vol}(E_{k,j})
\ge\operatorname{vol}(\beta_* A_{k,0}B_2)
=\beta_*^d\operatorname{vol}(E_{k,0}).
\]
Dividing by $\operatorname{vol}(E_{k,0})>0$ and applying
\eqref{app:query-volume-upper}, we obtain $\beta_*^d\le e^{-j/(10d)}$.
Taking logarithms gives
\begin{equation}\label{app:query-cut-count}
j\le 10d^2\log\frac1{\beta_*}=10d^2\log(8C_0).
\end{equation}
Since $j$ starts at $0$ and \eqref{app:query-cut-count} holds
for every $j$ reached, the number of inner iterations is at
most $1+10d^2\log(8C_0)$. By the parameter choices in
Theorem~\ref{main:query-complexity},
\begin{equation}\label{app:query-log-scale}
C_0=\frac{32d^{3/2}}{\lambda\sigma}
=32\cdot1024^2d^{75/4}L^{24},\
\log(8C_0)=O(\log(2d)),
\end{equation}
where $L=\lceil\log_2(4d)\rceil$. This proves the uniform
bound $O(d^2\log(2d))$.
\end{proof}

\begin{proof}[Proof of Lemma~\ref{simp:ray-cost}]
We want to show that the bisection reaches
$\rho_+-\rho_-\le\chi\rho_-$ after at most
\[
N_{\mathrm{bis}}
=\left\lceil\log_2\frac{96C_d(8C_0)^{12}}{\chi}\right\rceil
=O(\log(2d))
\]
additional membership tests.

\emph{Step I. Reducing the bisection stopping condition to a lower
bound on $\rho_+$.}
At each bisection step, we perform one membership test at
$y=\exp_{x_k}(\rho u_{k,j,i}^{c})$, where
$\rho=(\rho_-+\rho_+)/2$, and halve the length of the interval.
Thus, after $n$ additional membership tests,
$\rho_+-\rho_-=\lambda 2^{-n}$.
Substituting $\rho_-=\rho_+-\lambda 2^{-n}$ into the
bisection stopping condition, we obtain
\[
\rho_+-\rho_-\le\chi\rho_-
\ \Longleftrightarrow\
(1+\chi)\lambda 2^{-n}\le\chi\rho_+.
\]
Thus, it suffices to establish a uniform lower bound on
$\rho_+$ throughout the bisection.

\emph{Step II. Bounding $\rho_+$ from below.}

The upper endpoint always fails the membership test.
Initially $\rho_+=\lambda$ and $y_{k,j,i}^{c}$ fails, and the
algorithm replaces $\rho_+$ only when the midpoint fails.
Thus, throughout the bisection,
\[
\exp_{x_k}(\rho_+u_{k,j,i}^{c})\notin\mathcal L_k.
\]
To turn this failure into a lower bound on $\rho_+$, we need an
ellipsoid inside $\log_{x_k}\mathcal L_k$. The volume argument
in Lemma~\ref{loc:round} only used an ellipsoid inside its convex
hull. We now apply Lemma~\ref{lem:inner-ellipsoid} to obtain
\begin{equation}\label{app:query-inner-ellipsoid}
\rho_* A_{k,0}B_2\subseteq\log_{x_k}\mathcal L_k,\
\rho_*:=\frac{\beta_*^2}{24C_d}.
\end{equation}

In Lemma \ref{lem:inner-ellipsoid}, set $\mathcal L=\mathcal L_k$, $x=x_k$,
$R=R_0$, $A=A_{k,0}$ and $\beta=\beta_*$. As verified after
\eqref{b:state}, $\mathcal L_k$ is compact and geodesically
convex, and $U=B_g(x_k,\frac{3R_0}{2})$ is a geodesically convex normal
neighborhood containing $\mathcal L_k$ on which $d_g(\cdot,y)^2$
is smooth and strictly geodesically convex for
$y\in\mathcal L_k$.

By \eqref{b:state}, $x_k$ is an interior
point of $\mathcal L_k$. The diameter of $\mathcal L_k$ is at most
$2R_0$ since $\mathcal L_k\subseteq\overline B(x_k,R_0)$.
We have $128R_0\le r$, $R_0\sqrt K\le1/1024$ and, by
Lemma~\ref{lem:ball-separation}(i),
$2R_0<4R_0\le\operatorname{inj}_{\mathcal M}(x_k)$.

Finally, $0<\beta_*=1/(8C_0)\le1$, and \eqref{b:state}
at $j=0$ gives $\det A_{k,0}\ne0$ and $\beta_* A_{k,0}B_2
\subseteq\operatorname{conv}(\log_{x_k}\mathcal L_k)
\subseteq A_{k,0}B_2$ in the fixed orthonormal basis at $x_k$. This verifies all
the hypotheses of Lemma~\ref{lem:inner-ellipsoid} and proves
\eqref{app:query-inner-ellipsoid}.

If $\rho_+u_{k,j,i}^{c}$ belonged to $\rho_*A_{k,0}B_2$, then
by \eqref{app:query-inner-ellipsoid} it would equal
$\log_{x_k}(y)$ for some $y\in\mathcal L_k$. Applying
$\exp_{x_k}$ would contradict the failed membership test.
Hence $\rho_+\|A_{k,0}^{-1}u_{k,j,i}^{c}\|_2>\rho_*$.

By \eqref{b:state}, $0=\log_{x_k}(x_k)\in E_{k,j}$.
Also, by the definition of the trial vectors,
$u_{k,j,i}^{c}=a_{k,j}\pm A_{k,j}e_i/(8d)\in E_{k,j}$.
Subtracting these two vectors cancels the center, so
$u_{k,j,i}^{c}\in A_{k,j}(B_2-B_2)=2A_{k,j}B_2$.
Hence,
\[
\rho_*<\rho_+\|A_{k,0}^{-1}u_{k,j,i}^{c}\|_2
\le2\rho_+\|A_{k,0}^{-1}A_{k,j}\|_2.
\]

It remains to bound the Euclidean operator norm
$\|A_{k,0}^{-1}A_{k,j}\|_2$ from above.
Recall from the proofs of Lemmas~\ref{lem:length-cut-ellipsoid}
and~\ref{lem:failed-test-ellipsoid} that for every
$0\le\ell<j$, both cuts use the shape matrix update in
Lemma~\ref{lem:ellipsoid-cap} with
$\alpha=\alpha_{k,\ell}\ge-1/(4d)$.
Since the two projectors in that update have orthogonal
complementary ranges, we have
\[
\begin{aligned}
\|A_{k,\ell}^{-1}A_{k,\ell+1}\|_2
&=\max\left\{
\frac{d(1-\alpha_{k,\ell})}{d+1},
d\sqrt{\frac{1-\alpha_{k,\ell}^2}{d^2-1}}
\right\}\le(1-d^{-2})^{-1/2}
\le e^{1/d^2},
\end{aligned}
\]
where the first inequality follows from
$\alpha_{k,\ell}\ge-1/d$ and $1-\alpha_{k,\ell}^2\le1$,
and the second follows from
$-\log(1-d^{-2})\le1/(d^2-1)\le2/d^2$.

By submultiplicativity of the operator norm and
\eqref{app:query-cut-count}, we obtain
\[
\|A_{k,0}^{-1}A_{k,j}\|_2
\le\prod_{\ell=0}^{j-1}
\|A_{k,\ell}^{-1}A_{k,\ell+1}\|_2
\le e^{j/d^2}\le\beta_*^{-10}.
\]
For $j=0$, the empty product equals $1$.
Thus, $\rho_*<2\rho_+\beta_*^{-10}$, or equivalently,
$\rho_+>\rho_*\beta_*^{10}/2$ throughout the bisection.

\emph{Step III. Bounding the number of additional membership tests.}

Since $\lambda,\chi\le1$, whenever
$2^{-n}\le\chi\rho_*\beta_*^{10}/4$, we have
\[
(1+\chi)\lambda 2^{-n}
\le\frac{\chi\rho_*\beta_*^{10}}{2}<\chi\rho_+.
\]
By Step I, the number of additional membership tests is therefore at most
\[
\left\lceil\log_2\frac4{\chi\rho_*\beta_*^{10}}\right\rceil
=\left\lceil\log_2\frac{96C_d}{\chi\beta_*^{12}}\right\rceil
=\left\lceil\log_2\frac{96C_d(8C_0)^{12}}{\chi}\right\rceil
=N_{\mathrm{bis}}.
\]
Since $C_d\le432d^3L^3$ and $\chi^{-1}=1024d^2L^2$,
\eqref{app:query-log-scale} implies
$N_{\mathrm{bis}}=O(\log(2d))$.
\end{proof}

\end{document}